\documentclass[a4paper,reqno,11pt]{amsart}
\usepackage{amsmath, amsthm, amssymb}
\usepackage{enumitem,mathrsfs}
\usepackage{appendix}
\usepackage{graphics,color}
\usepackage[latin1]{inputenc}
\usepackage[colorlinks = true,
            linkcolor = blue,
            urlcolor  = blue,
            citecolor = blue,
            anchorcolor = blue]{hyperref}

\newtheorem{theorem}{Theorem}[section]

\makeatletter
\@namedef{subjclassname@2020}{\textup{2020} Mathematics Subject Classification}
\makeatother

\numberwithin{equation}{section}
\newtheorem{lemma}[theorem]{Lemma}
\newtheorem{proposition}[theorem]{Proposition}
\newtheorem{corollary}[theorem]{Corollary}

\newtheorem{remark}[theorem]{Remark}
\usepackage{cite}
\numberwithin{equation}{section}

\allowdisplaybreaks[4]
\begin{document}
	
\title[slightly subcritical weighted biharmonic problem]
{Concentration, nondegeneracy, and local uniqueness for a slightly subcritical weighted biharmonic problem}

\author{Shengbing Deng}
\address{School of Mathematics and Statistics, Southwest University, Chongqing 400715, People's Republic of China.}
\email{shbdeng@swu.edu.cn}

\author{Peng Liao$^*$}
\address{School of Mathematics and Statistics, Southwest University, Chongqing 400715, People's Republic of China.}
\email{liaopeng2022@163.com}

\footnotetext[1]{Corresponding author.}



\begin{abstract}
We consider the weighted Navier problem
\begin{equation*}
\begin{cases}
\Delta\bigl(|x|^\alpha\Delta u\bigr)
=|x|^{-\alpha}u^{p_\alpha-1-\varepsilon}
&\text{in }\Omega,\\
u>0&\text{in }\Omega,\\
u=\Delta u=0&\text{on }\partial\Omega,
\end{cases}
\end{equation*}
where $N\geq5$, $\Omega\subset\mathbb R^N$ is a bounded
$C^{4,\gamma}$ domain containing the origin,
$4-N<\alpha<2$, and
$p_\alpha=\frac{2(N-\alpha)}{N-4+\alpha}$.
For $\alpha\notin\{0,-2,-4,\ldots\}$ and sufficiently small
$\varepsilon>0$, the problem admits a positive one-bubble solution
concentrating at the origin, with concentration scale
$\delta_\varepsilon
=d_0\varepsilon^{\frac1{N-4+\alpha}}(1+o(1))$,
where $d_0>0$ is determined explicitly by the bubble
and the weighted Navier Robin value.
This solution is linearly nondegenerate in the weighted energy
space and locally unique among positive solutions
admitting a modulated one-bubble decomposition.
For resonant values of $\alpha$, positive concentrating
solutions also exist under a symmetry condition
excluding the additional kernel modes.
\end{abstract} 

\maketitle

\section{Introduction and main results}\label{sec:introduction}

In this paper, we study the slightly subcritical weighted
biharmonic Navier problem
\begin{equation}\label{eq:main}
\begin{cases}
L_\alpha u
=|x|^{-\alpha}u^{p_\alpha-1-\varepsilon}
&\text{in }\Omega,\\
u>0&\text{in }\Omega,\\
u=\Delta u=0&\text{on }\partial\Omega,
\end{cases}
\end{equation}
where $N\geq5,~4-N<\alpha<2,~p_\alpha=\frac{2(N-\alpha)}{N-4+\alpha}$, $\Omega\subset\mathbb R^N$  is a bounded
$C^{4,\gamma}$ domain containing the origin,
$\gamma\in(0,1)$, $L_\alpha u=\Delta\bigl(|x|^\alpha\Delta u\bigr)$ and $\varepsilon>0$ is sufficiently small.

Fourth-order elliptic equations arise in the theory of elastic plates.
The classical Germain--Lagrange equation provides a biharmonic model,
while more general operators describe plates with spatially varying
material properties; see \cite{GazzolaGrunauSweers2010}.
They also appear in conformal geometry: the Paneitz operator is
closely related to $Q$-curvature problems; see \cite{Paneitz2008}.
In \eqref{eq:main}, the coefficient $|x|^\alpha$ vanishes at the origin
when $\alpha>0$ and is singular there when $\alpha<0$.

For $\alpha=0$, problem \eqref{eq:main} becomes the slightly
subcritical biharmonic Navier problem
\begin{equation}\label{eq:main-biharmonic}
\begin{cases}
\Delta^2u=u^{p_0-1-\varepsilon}
&\text{in }\Omega,\\
u>0&\text{in }\Omega,\\
u=\Delta u=0&\text{on }\partial\Omega,
\end{cases}
\end{equation}
which has been extensively studied. On bounded domain, Ben Ayed  et al.
\cite{BenAyedElMehdi2006} studied interior concentration for  \eqref{eq:main-biharmonic}. El Mehdi \cite{ElMehdi2006} obtained single blow-up solutions
when $N=5$. Under symmetry and strict convexity assumptions on
$\Omega$, Sato et al. \cite{SatoTakahashi2009} proved uniqueness
and nondegeneracy for sufficiently small $\varepsilon>0$.

Related critical and nearly critical biharmonic problems have also
been studied on bounded domains. Edmunds et al.
\cite{EdmundsFortunatoJannelli1990} investigated critical exponents
and dimensions. Liu constructed multiple peaks for a weighted
nearly critical problem on the unit ball \cite{Liu2013}, studied
peak solutions for a critical problem \cite{Liu2016}, and considered
critical problems with additional perturbations \cite{Liu2026}.
For slightly subcritical Navier problems with variable coefficients,
Alarc\'on  et al. \cite{AlarconFayaRey2025} constructed
boundary-concentrating positive and sign-changing solutions.
Chen et al. \cite{ChenYu2025} obtained two-bubble solutions for a
related biharmonic H\'enon problem.

Concentration and kernel phenomena also arise
in second-order H\'enon equations.
Gladiali et al. \cite{GladialiGrossi2012} constructed
positive solutions concentrating at the origin.
In the whole-space setting, Gladiali et al.
\cite{GladialiGrossiNeves2013} characterized the linearized
kernel and obtained nonradial bifurcation at exceptional
values of the weight exponent.

For the whole-space counterpart of \eqref{eq:main-biharmonic} with
$\varepsilon=0$, Lin \cite{Lin1998} classified its positive solutions.
Lu et al. \cite{LuWei2000} established a remainder estimate for the
critical biharmonic Sobolev inequality. Bartsch et al.
\cite{BartschWethWillem2003} established the nondegeneracy of the
entire-space critical bubble family.

For general $\alpha$, the critical weighted problem associated with
\eqref{eq:main} is
\begin{equation}\label{eq:entire}
\begin{cases}
\Delta\bigl(|x|^\alpha\Delta u\bigr)
=|x|^{-\alpha}u^{p_\alpha-1}
&\text{in }\mathbb{R}^{N},\\
u>0&\text{in }\mathbb{R}^{N},\\
\end{cases}
\end{equation}
Deng et al. \cite{DengTian2023} obtained the explicit positive
radial profile of \eqref{eq:entire} and classified the finite-energy
kernel of its linearization. The kernel contains only the dilation
mode unless
\begin{equation*}
\alpha=-2(k-1)
\quad\text{for some }k\in\mathbb N.
\end{equation*}
At these values, degree-$k$ spherical harmonic modes also occur.  Weighted fourth-order inequalities and embeddings were studied in
\cite{CaldiroliMusina2011,CaldiroliMusina2012,GuoWanWang2020}.
Huang et al. \cite{HuangWang2020} classified radial solutions of
a related weighted biharmonic equation. Further results on weighted
fourth-order equations and inequalities appear in
\cite{DengGrossiTian2023,DengTian2024,DengTian2025,
DengTianCKN2024,DengTianSingular2024,DengTianSteinWeiss2024}.

Motivated by the results on slightly subcritical Navier problems and
weighted critical equations, we study positive solutions of
\eqref{eq:main} concentrating at the origin as
$\varepsilon\downarrow0$. When $\alpha\ne0$, the weights distinguish
the origin from other points of $\Omega$. Indeed, for the more general
critical exponent
\begin{equation*}
p_{\alpha,\ell}
=\frac{2(N+\ell)}{N-4+\alpha},
\end{equation*}
a finite-energy bubble centered at $\xi\ne0$ requires
$p_{\alpha,\ell}=\frac{2N}{N-4}$, or equivalently
$\ell=\frac{N\alpha}{N-4}$. For the matched weight $\ell=-\alpha$,
this condition forces $\alpha=0$.

For nonresonant $\alpha$, we construct a one-bubble solution
concentrating at the origin and prove its linear nondegeneracy and
local uniqueness in the modulated one-bubble class. Before stating
the main results, we fix the function spaces and notation used below. Let $G_\alpha$ be the Navier Green function of $L_\alpha$,
normalized by
\begin{equation*}
\begin{cases}
L_\alpha G_\alpha(\cdot,0)=\delta_0
&\text{in }\Omega,\\
G_\alpha(\cdot,0)=\Delta G_\alpha(\cdot,0)=0
&\text{on }\partial\Omega,
\end{cases}
\end{equation*}
where  $\delta_0$ is the Dirac mass at the origin. At the pole $0$, write
\begin{equation}\label{eq:Green-decomposition-intro}
G_\alpha(x,0)
=\kappa_{N,\alpha}\frac{1}{|x|^{N-4+\alpha}}
-H_\alpha(x,0),
\qquad
\kappa_{N,\alpha}
=\frac{1}
{(N-2)(2-\alpha)(N-4+\alpha)|\mathbb S^{N-1}|}.
\end{equation}
The weighted Navier Robin value at $0$ is
$R_\alpha(0):=H_\alpha(0,0)>0$.
For $u,v\in C^\infty(\overline\Omega)\cap H_0^1(\Omega)$, define
\begin{equation*}
\langle u,v\rangle_\alpha
:=\int_\Omega |x|^\alpha\Delta u\,\Delta v\,dx,
\qquad
\|u\|_\alpha^2:=\langle u,u\rangle_\alpha.
\end{equation*}
Let $\mathcal H_{\alpha,N}(\Omega)$ be the completion of
$C^\infty(\overline\Omega)\cap H_0^1(\Omega)$ under $\|\cdot\|_\alpha$. By Lemma~\ref{lem:weighted-rellich},
\begin{equation*}
\mathcal H_{\alpha,N}(\Omega)
\hookrightarrow H_0^1(\Omega),
\qquad
u|_{\partial\Omega}=0
\quad
\text{for every }u\in\mathcal H_{\alpha,N}(\Omega).
\end{equation*}
 Now, we introduce the bubble $U_\delta(x)$, which is a function defined by
\begin{equation}\label{eq:Udelta}
U_\delta(x)
=\delta^{-\frac{N-4+\alpha}{2}}U(\frac{x}{\delta})=C_{N,\alpha}
\left(
\frac{\delta^{\frac{2-\alpha}{2}}}
{\delta^{2-\alpha}+|x|^{2-\alpha}}
\right)^{\frac{N-4+\alpha}{2-\alpha}},\quad x\in\mathbb{ R}^{N},~\delta>0,
\end{equation}
where $C_{N,\alpha}=\bigl[(N-4+\alpha)(N-2)(N-\alpha)(N+2-2\alpha)\bigr]^{\frac{N-4+\alpha}{4(2-\alpha)}}.$ The family $\{U_\delta:\delta>0\}$ consists of all positive radial
solutions of \eqref{eq:entire} in
$\mathcal D_\alpha^{2,2}(\mathbb R^N)$;
see \cite[Corollary~1.2]{DengTian2023}, where $\mathcal D_\alpha^{2,2}(\mathbb R^N)$ denotes the completion of
$C_c^\infty(\mathbb R^N\setminus\{0\})$ with respect to the norm $
\|v\|_{\mathcal D_\alpha^{2,2}}
=\left(\int_{\mathbb R^N}|x|^\alpha|\Delta v|^2\,dx\right)^{\frac{1}{2}}.$
The bubbles $U_\delta$ provide the leading profiles for
\eqref{eq:main}.

We said that a function $u\in\mathcal H_{\alpha,N}(\Omega)$ is a  weak
solution of \eqref{eq:main} if, for any test function $\phi\in\mathcal H_{\alpha,N}(\Omega) $, the following holds:
\begin{equation*}
\int_\Omega |x|^\alpha\Delta u\,\Delta\phi\,dx
=
\int_\Omega |x|^{-\alpha}
u^{p_\alpha-1-\varepsilon}\phi\,dx.
\end{equation*}
Hence, problem \eqref{eq:main} is the Euler--Lagrange equation for the functional. Let $\mathcal E_\alpha(\Omega)
=\mathcal H_{\alpha,N}(\Omega)\cap
L^{p_\alpha}(\Omega,|x|^{-\alpha}dx)$. For $p_\alpha-\varepsilon>2$, define
\begin{equation*}
J_\varepsilon:\mathcal E_\alpha(\Omega)\to\mathbb R,
\qquad
J_\varepsilon(u)
=\frac12\int_\Omega |x|^\alpha|\Delta u|^2\,dx
-\frac1{p_\alpha-\varepsilon}
\int_\Omega |x|^{-\alpha}(u_+)^{p_\alpha-\varepsilon}\,dx.
\end{equation*}
Then $J_\varepsilon$ is of class $C^2$ on
$\mathcal E_\alpha(\Omega)$, and
\begin{equation*}
J_\varepsilon'(u)[\phi]
=\int_\Omega |x|^\alpha\Delta u\,\Delta\phi\,dx
-\int_\Omega |x|^{-\alpha}
(u_+)^{p_\alpha-1-\varepsilon}\phi\,dx,
\qquad \phi\in\mathcal E_\alpha(\Omega).
\end{equation*}
We denote by $P_\Omega U_\delta$ the projection of $U_\delta$
onto $\mathcal E_\alpha(\Omega)$, defined by
\begin{equation}\label{eq:projection}
\begin{cases}
 L_\alpha P_\Omega U_\delta
=L_\alpha U_\delta
&\text{in }\Omega,\\
P_\Omega U_\delta=\Delta(P_\Omega U_\delta)=0
&\text{on }\partial\Omega.
\end{cases}
\end{equation}
For notational simplicity, we set $
B=\int_{\mathbb R^N}|x|^{-\alpha}U^{p_\alpha}\,dx$ and $M=\int_{\mathbb R^N}|x|^{-\alpha}U^{p_\alpha-1}\,dx.$  The main results are as follows.

\begin{theorem}\label{thm:nonresonant}
Assume $N\geq5$, $4-N<\alpha<2$, and
\begin{equation}\label{eq:nonresonant}
\alpha\notin\{0,-2,-4,\ldots\}.
\end{equation}
There exists $\varepsilon_0>0$ such that, for every
$0<\varepsilon<\varepsilon_0$, problem \eqref{eq:main}
has a positive solution of the form
\begin{equation*}
u_\varepsilon=P_\Omega U_{\delta_\varepsilon}
+\phi_\varepsilon,
\end{equation*}
where
\begin{equation}\label{eq:delta-law-intro}
\delta_\varepsilon
=d_0\varepsilon^{\frac{1}{N-4+\alpha}}(1+o(1)),
\qquad
d_0=
\left(\frac{B}{p_\alpha M^2R_\alpha(0)}
\right)^{\frac{1}{N-4+\alpha}}.
\end{equation}
Moreover, for every $\tau$ satisfying \eqref{eq:tau-choice},
\begin{equation}\label{eq:phi-size-intro}
\|\phi_\varepsilon\|_{*,\delta_\varepsilon}
\leq C_\tau\left[
\varepsilon^{\frac{2(2-\alpha)}{N+4-2\alpha}}
+\varepsilon^{\frac{2(2-\alpha)-\tau}{N-4+\alpha}}
+\varepsilon(1+|\log\varepsilon|)
\right].
\end{equation}
\end{theorem}

\begin{corollary}
\label{cor:nonresonant-asymptotics}
Let $u_\varepsilon$ be the solution in
Theorem~\ref{thm:nonresonant}. As $\varepsilon\downarrow0$,
\begin{align}
\delta_\varepsilon^{\frac{N-4+\alpha}{2}}
u_\varepsilon(\delta_\varepsilon y)
&\longrightarrow U(y)
&&\text{in }C^4_{\mathrm{loc}}
(\mathbb R^N\setminus\{0\}),
\label{eq:inner-limit-intro}\\
\delta_\varepsilon^{-\frac{N-4+\alpha}{2}}
u_\varepsilon(x)
&\longrightarrow M G_\alpha(x,0)
&&\text{in }C^4_{\mathrm{loc}}
(\Omega\setminus\{0\}).
\label{eq:outer-limit-intro}
\end{align}
Furthermore,
\begin{equation}\label{eq:energy-measure-intro}
\int_\Omega |x|^\alpha|\Delta u_\varepsilon|^2\,dx
\longrightarrow B,
\qquad
|x|^{-\alpha}u_\varepsilon^{p_\alpha-\varepsilon}\,dx
\stackrel{*}{\rightharpoonup}B\delta_0
\quad\text{in }\mathcal M(\Omega).
\end{equation}
If $x_\varepsilon$ is any maximum point of $u_\varepsilon$,
then
\begin{equation}\label{eq:height-intro}
\max_\Omega u_\varepsilon
=U(0)d_0^{-\frac{N-4+\alpha}{2}}
\varepsilon^{-\frac{1}{2}}(1+o(1)),
\qquad
\frac{x_\varepsilon}{\delta_\varepsilon}\longrightarrow0.
\end{equation}
\end{corollary}
At the resonant values excluded by \eqref{eq:nonresonant},
the whole-space kernel contains additional angular modes.
The following theorem removes these modes by a symmetry condition.

 \begin{theorem} \label{thm:symmetric-resonance}
Suppose that $\alpha=-2(k-1)$ for an integer $k$ with
$1\leq k<\frac{N-2}{2},\quad k\in\mathbb N$. Let $\mathcal G$ be a closed subgroup of
$O(N)$ such that $\Omega$ is $\mathcal G$-invariant and
\begin{equation}\label{eq:symmetry-kernel-condition}
\mathcal Y_k^{\mathcal G}=\{0\},
\end{equation}
where $\mathcal Y_k$ is the space of degree-$k$ spherical
harmonics. Then, for all sufficiently small $\varepsilon>0$,
problem \eqref{eq:main} has a positive $\mathcal G$-invariant
solution of the form
\begin{equation*}
u_\varepsilon
=P_\Omega U_{\delta_\varepsilon}+\phi_\varepsilon.
\end{equation*}
Moreover, $\delta_\varepsilon$ satisfies
\eqref{eq:delta-law-intro}, and $\phi_\varepsilon$ satisfies
\eqref{eq:phi-size-intro} for every $\tau$ satisfying
\eqref{eq:tau-choice}. The asymptotics
\eqref{eq:inner-limit-intro}--\eqref{eq:height-intro}
hold as well. If
$u_\varepsilon(x_\varepsilon)=\max_\Omega u_\varepsilon$,
then $\frac{x_\varepsilon}{\delta_\varepsilon}\to0$.
\end{theorem}

We now return to the solution constructed in
Theorem~\ref{thm:nonresonant} and consider its linear
nondegeneracy and local uniqueness.

\begin{theorem}
\label{thm:nondeg-local-unique}
Let $u_\varepsilon$ be the solution in
Theorem~\ref{thm:nonresonant}. For all sufficiently small
$\varepsilon>0$, the linearized Navier problem
\begin{equation}\label{eq:bounded-linearized-intro}
\begin{cases}
L_\alpha v
=(p_\alpha-1-\varepsilon)|x|^{-\alpha}
u_\varepsilon^{p_\alpha-2-\varepsilon}v
&\text{in }\Omega,\\
v=\Delta v=0&\text{on }\partial\Omega
\end{cases}
\end{equation}
has no nonzero solution in $\mathcal H_{\alpha,N}(\Omega)$.

Moreover, there exist $\rho,\varepsilon_1>0$ such that, for
$0<\varepsilon<\varepsilon_1$, every positive solution $u$
of \eqref{eq:main} with a decomposition
\begin{equation}\label{eq:one-bubble-neighborhood-intro}
u=P_\Omega U_\delta+\phi,
\qquad
\left|\frac{\delta}{\delta_\varepsilon}-1\right|
+\|\phi\|_{*,\delta}<\rho,
\qquad
\Lambda_\delta(\phi)=0,
\end{equation}
where $\delta>0$ and $\phi\in X_\delta$, satisfies
$u=u_\varepsilon$.
\end{theorem}
\begin{remark}\label{rek:nondeg-local-unique}
For nonresonant $\alpha$, the linearized kernel at $U$ is
$\operatorname{span}\{Z_0\}$ in
$\mathcal D_\alpha^{2,2}(\mathbb R^N)$, whereas the kernel of
\eqref{eq:bounded-linearized-intro} is $\{0\}$ in
$\mathcal H_{\alpha,N}(\Omega)$ for small $\varepsilon$.
We establish local uniqueness among positive solutions satisfying
\eqref{eq:one-bubble-neighborhood-intro}.
\end{remark}

Theorem~\ref{thm:nonresonant} constructs a positive solution
concentrating at the origin, and
Corollary~\ref{cor:nonresonant-asymptotics} gives its inner and
outer profiles, energy concentration, and blow-up height.
Theorem~\ref{thm:symmetric-resonance} extends the construction
to resonant values under \eqref{eq:symmetry-kernel-condition}.
For nonresonant $\alpha$,
Theorem~\ref{thm:nondeg-local-unique} establishes linear
nondegeneracy in $\mathcal H_{\alpha,N}(\Omega)$ and local
uniqueness in the modulated one-bubble class.

We use Lyapunov--Schmidt reduction
\cite{Rey1990,Pistoia2013}. A key step is to estimate the
normalized projection error uniformly across the inner,
transition, and outer regions.
The weighted Navier Green representation gives two upper bounds
that balance at $|x|\asymp\delta^{\frac{2(2-\alpha)}{N+4-2\alpha}}.$
The resulting pointwise projection estimate, together with the
projected inverse and nonlinear estimates, yields
\eqref{eq:phi-size-intro}. Critical-energy, exponent-defect, and
energy-dual estimates give the $C^1$ expansion of the reduced
functional. At resonant values,
\eqref{eq:symmetry-kernel-condition} excludes the additional
angular modes from the $\mathcal G$-invariant kernel.

To prove linear nondegeneracy, the inner and outer limits alone
cannot rule out a nonzero $Z_0$-coefficient or concentration
in the neck. The energy-to-pointwise estimate places energy
solutions of \eqref{eq:bounded-linearized-intro} in
$X_{\delta_\varepsilon}$. Intermediate Green expansions and
local Pohozaev identities force the $Z_0$-coefficient to vanish;
the neck blow-up lemma then completes the global weighted
estimate. {The corresponding argument} for normalized solution
differences yields local uniqueness.

Throughout the paper, for nonnegative quantities $A$ and $B$,
we write $A\asymp B$ if $C^{-1}B\leq A\leq CB$ for some
$C\geq1$ independent of the small parameters.
The letter $C$ denotes a positive constant that may vary
from line to line; subscripts indicate dependence on
additional parameters.
We denote by $\mathcal M(\Omega)$ the space of finite
Radon measures on $\Omega$.

The paper is organized as follows.
Section~\ref{sec:entire-profile} presents the whole-space profile
and preliminary estimates.
Section~\ref{sec:projection} establishes the projection expansions
and residual estimates.
In Section~\ref{sec:linear}, we solve the projected linear problem
and construct the correction term.
Section~\ref{sec:reduced-energy} derives the reduced-energy expansion
and proves the existence results.
Section~\ref{sec:nondegeneracy} establishes linear nondegeneracy
and local uniqueness.
The appendices provide the Green function estimates,
weighted mapping and blow-up estimates, and energy estimates
for the correction term.

\section{The whole-space profile and preliminary estimates}\label{sec:entire-profile}

In this section, we recall the kernel classification of $U$
from \cite{DengTian2023} and establish the whole-space
estimates needed for the bounded-domain analysis.

\begin{proposition}\label{prop:whole-space-profile-kernel}
Let $U=U_1$ be given by \eqref{eq:Udelta}, and set
$\mathcal L_0 Z
:=L_\alpha Z-(p_\alpha-1)|x|^{-\alpha}U^{p_\alpha-2}Z$.
Then the following assertions hold:
\begin{enumerate}[label=\textup{(\roman*)}]
\item The function
\begin{equation*}
Z_0(x)
=\frac{N-4+\alpha}{2}U(x)+x\cdot\nabla U(x)
\end{equation*}
belongs to $\mathcal D_\alpha^{2,2}(\mathbb R^N)$ and satisfies
$\mathcal L_0Z_0=0$.

\item If \eqref{eq:nonresonant} holds, then
\begin{equation*}
\ker_{\mathcal D_\alpha^{2,2}(\mathbb R^N)}\mathcal L_0
=\operatorname{span}\{Z_0\}.
\end{equation*}

\item If $\alpha=-2(k-1)$ for some $k\in\mathbb N$, then
\begin{equation*}
\ker_{\mathcal D_\alpha^{2,2}(\mathbb R^N)}\mathcal L_0
=
\operatorname{span}\{Z_0\}
\oplus
\operatorname{span}\{Z_{k,1},\ldots,Z_{k,d_k}\},
\end{equation*}
where $d_k=\dim\mathcal Y_k$ and $\mathcal Y_k$ is the space of
degree-$k$ spherical harmonics. If
$\{Y_{k,a}\}_{a=1}^{d_k}$ is an orthonormal basis of $\mathcal Y_k$,
the additional kernel functions may be chosen as
\begin{equation*}
Z_{k,a}(r,\theta)
=
c_{N,\alpha,k}
\frac{r^kY_{k,a}(\theta)}
     {(1+r^{2-\alpha})^{\frac{N-2}{2-\alpha}}},
\qquad a=1,\ldots,d_k,
\end{equation*}
where $x=r\theta$ and $c_{N,\alpha,k}\ne0$ is a normalization
constant.
\end{enumerate}
\end{proposition}

\begin{proof}
Differentiating \eqref{eq:Udelta} at $\delta=1$, we obtain
\begin{equation*}
-\left.\partial_\delta U_\delta\right|_{\delta=1}
=
\frac{N-4+\alpha}{2}U+x\cdot\nabla U
=Z_0.
\end{equation*}
Since $U_\delta$ solves \eqref{eq:entire} for every $\delta>0$,
differentiating \eqref{eq:entire} with respect to $\delta$ gives
$\mathcal L_0Z_0=0$. Moreover, \cite[Theorem~1.3]{DengTian2023} shows that
$Z_0\in\mathcal D_\alpha^{2,2}(\mathbb R^N)$ and yields
the stated kernel classifications.
\end{proof}

\begin{lemma}\label{lem:tail-mass}
Let $r=|x|$,  we have, as $r\to\infty$,
\begin{align}
&U(x)=C_{N,\alpha}r^{-(N-4+\alpha)}
\left(
1-\frac{N-4+\alpha}{2-\alpha}r^{-(2-\alpha)}
+O(r^{-2(2-\alpha)})
\right),
\label{eq:U-tail}\\
&\left|
\nabla^j\left(U(x)-C_{N,\alpha}r^{-(N-4+\alpha)}\right)
\right|=
O(r^{-(N-2+j)}),
\qquad
j=1,\ldots,4.
\label{eq:U-derivatives}
\end{align}
Moreover,
\begin{equation}\label{eq:mass-tail-identity}
C_{N,\alpha}
=
\kappa_{N,\alpha}M.
\end{equation}
\end{lemma}
\begin{proof}

Differentiating \eqref{eq:Udelta} yields
\eqref{eq:U-tail}--\eqref{eq:U-derivatives}. Moreover,
\begin{equation*}
|x|^{-\alpha}U^{p_\alpha-1}
=\begin{cases}O(r^{-\alpha}),&r\downarrow0,\\
O(r^{-N-4+2\alpha}),&r\to\infty,\end{cases}
\qquad
r^{N-1}\partial_r(-r^\alpha\Delta U)=O(r^{N-\alpha})\to0
\quad(r\downarrow0).
\end{equation*}
Since $\alpha<2<N$, integratiing \eqref{eq:entire} gives
\begin{equation*}
\begin{aligned}
\int_{B_r}|x|^{-\alpha}U^{p_\alpha-1}\,dx
=-|\mathbb S^{N-1}|r^{N-1}\partial_r(-r^\alpha\Delta U)=\frac{C_{N,\alpha}}{\kappa_{N,\alpha}}
+O(r^{-(2-\alpha)})\longrightarrow M.
\end{aligned}
\end{equation*}
Thus \eqref{eq:mass-tail-identity} holds.

\end{proof}

\begin{lemma}\label{lem:integral-identities}\small
The following identities hold:
\begin{align*}
&\int_{\mathbb R^N}|x|^\alpha|\Delta U|^2\,dx
=
\int_{\mathbb R^N}|x|^{-\alpha}U^{p_\alpha}\,dx
=B,\quad \int_{\mathbb R^N}|x|^\alpha|\Delta Z_0|^2\,dx
=(p_\alpha-1)
\int_{\mathbb R^N}|x|^{-\alpha}
U^{p_\alpha-2}Z_0^2\,dx,\\
&(p_\alpha-1)
\int_{\mathbb R^N}|x|^{-\alpha}U^{p_\alpha-2}Z_0\,dx
=-\frac{N-4+\alpha}{2}M,\quad
\int_{\mathbb R^N}|x|^{-\alpha}U^{p_\alpha-1}Z_0\,dx
=0.
\end{align*}
\end{lemma}

\begin{proof}

We test \eqref{eq:entire} with $U$ and $\mathcal L_0Z_0=0$ with
$Z_0$. Integration by parts proves the identities involving
$|\Delta U|^2$ and $|\Delta Z_0|^2$. The change of variables
$x=\delta y$ gives
\begin{equation*}
\int_{\mathbb R^N}|x|^{-\alpha}U_\delta^{p_\alpha}\,dx=B,
\qquad
\int_{\mathbb R^N}|x|^{-\alpha}U_\delta^{p_\alpha-1}\,dx
=\delta^{\frac{N-4+\alpha}{2}}M.
\end{equation*}
Since $|\delta\partial_\delta U_\delta|\leq CU_\delta$,
Lemma~\ref{lem:tail-mass} justifies differentiation under both
integrals near $\delta=1$. Using
$\left.\partial_\delta U_\delta\right|_{\delta=1}=-Z_0$,
we obtain
\begin{align*}
0
&=\left.\frac{d}{d\delta}
\int_{\mathbb R^N}|x|^{-\alpha}U_\delta^{p_\alpha}\,dx
\right|_{\delta=1}
=-p_\alpha\int_{\mathbb R^N}|x|^{-\alpha}
U^{p_\alpha-1}Z_0\,dx,\\
\frac{N-4+\alpha}{2}M
&=\left.\frac{d}{d\delta}
\int_{\mathbb R^N}|x|^{-\alpha}U_\delta^{p_\alpha-1}\,dx
\right|_{\delta=1}
=-(p_\alpha-1)\int_{\mathbb R^N}|x|^{-\alpha}
U^{p_\alpha-2}Z_0\,dx.
\end{align*}

\end{proof}

\begin{lemma}\label{lem:weighted-rellich}
For every $u\in\mathcal H_{\alpha,N}(\Omega)$,
\begin{equation}\label{eq:weighted-rellich}
\left(
\frac{(N-\alpha)(N-4+\alpha)}{4}
\right)^2
\int_\Omega |x|^{\alpha-4}u^2\,dx
\leq
\int_\Omega |x|^\alpha|\Delta u|^2\,dx.
\end{equation}
Moreover, there exists $C>0$, depending only on
$N$, $\alpha$, and $\Omega$, such that
\begin{equation}\label{eq:H1-control}
\|u\|_{H_0^1(\Omega)}+\|u\|_{L^2(\Omega)}
\leq C\|u\|_\alpha.
\end{equation}
\end{lemma}

\begin{proof}
Take $u\in C^\infty(\overline\Omega)\cap H_0^1(\Omega)$. Since $N-4+\alpha>0$,
\begin{equation*}
\eta^{\alpha-3}\int_{\partial B_\eta}u^2\,dS
=O(\eta^{N-4+\alpha})\to0,
\qquad
\eta^{\alpha-2}\int_{\partial B_\eta}|u\,\partial_r u|\,dS
=O(\eta^{N-3+\alpha})\to0.
\end{equation*}
We may therefore integrate by parts on
$\Omega\setminus\overline{B_\eta}$ and let $\eta\downarrow0$ to obtain

\begin{equation*}
\begin{aligned}
0\leq\int_\Omega |x|^{\alpha-2}
\left|\nabla u+\frac{N-4+\alpha}{2}\frac{x}{|x|^2}u\right|^2dx=\int_\Omega |x|^{\alpha-2}|\nabla u|^2dx
-\frac{(N-4+\alpha)^2}{4}\int_\Omega |x|^{\alpha-4}u^2dx.
\end{aligned}
\end{equation*}
A second integration by parts and Cauchy--Schwarz yield
\begin{equation*}
\begin{aligned}
\frac{(N-\alpha)(N-4+\alpha)}4\int_\Omega |x|^{\alpha-4}u^2dx
&\leq\int_\Omega |x|^{\alpha-2}|\nabla u|^2dx
+\frac{(2-\alpha)(N-4+\alpha)}2\int_\Omega |x|^{\alpha-4}u^2dx\\
&=-\int_\Omega |x|^{\alpha-2}u\Delta u\,dx\\
&\leq\left(\int_\Omega |x|^{\alpha-4}u^2dx\right)^{\frac12}
\|u\|_\alpha.
\end{aligned}
\end{equation*}
This proves \eqref{eq:weighted-rellich}. Since $\Omega$ is
bounded and $\alpha<2$,
\begin{equation*}
\begin{aligned}
\|u\|_{L^2}^2&\leq C_\Omega\int_\Omega |x|^{\alpha-4}u^2dx
\leq C\|u\|_\alpha^2,\\
\|\nabla u\|_{L^2}^2
&=-\int_\Omega u\Delta u\,dx
\leq\left(\int_\Omega |x|^{\alpha-4}u^2dx\right)^{\frac12}
\left(\int_\Omega |x|^{4-\alpha}|\Delta u|^2dx\right)^{\frac12}
\leq C\|u\|_\alpha^2.
\end{aligned}
\end{equation*}
Density proves both assertions on $\mathcal H_{\alpha,N}(\Omega)$.

\end{proof}

\begin{lemma}\label{lem:potential-estimates}
There exists $C>0$, depending only on $N$ and $\alpha$, such that
\begin{equation*}
|x|^{-\alpha}U_\delta^{p_\alpha-2}(x)
\leq C|x|^{\alpha-4},
\qquad
x\in\Omega\setminus\{0\},\quad \delta>0.
\end{equation*}
Moreover, given $C_0>0$, there exists
$C=C(N,\alpha,\Omega,C_0)>0$ such that, whenever
$\delta>0$, $0<\varepsilon<\frac{p_\alpha-2}{2}$, and
$V:\Omega\to[0,\infty)$ is measurable with
$V\leq C_0U_\delta$,
\begin{equation}\label{eq:subcritical-potential-form}
|x|^{-\alpha}V^{p_\alpha-2-\varepsilon}
\leq C|x|^{\alpha-4}
\qquad\text{a.e. in }\Omega.
\end{equation}
\end{lemma}

\begin{proof}

By $(N-4+\alpha)(p_\alpha-2)=4(2-\alpha)$, we have
\begin{equation*}
\frac{|x|^{-\alpha}U_\delta^{p_\alpha-2}}{|x|^{\alpha-4}}
=C_{N,\alpha}^{p_\alpha-2}
\left(\frac{\delta^{2-\alpha}|x|^{2-\alpha}}
{(\delta^{2-\alpha}+|x|^{2-\alpha})^2}\right)^2
\leq\frac{C_{N,\alpha}^{p_\alpha-2}}{16}.
\end{equation*}
For $0<\varepsilon<\frac{p_\alpha-2}{2}$ and $V\leq C_0U_\delta$,  
\begin{equation*}
|x|^{-\alpha}V^{p_\alpha-2-\varepsilon}
\leq C|x|^{-\alpha}(1+U_\delta^{p_\alpha-2})
\leq C|x|^{\alpha-4},
\end{equation*}
here we use that $\Omega$ is bounded and $\alpha<2$.

\end{proof}

\section{Projection and residual estimates}\label{sec:projection}
Let $g(x,y)$ denote the Dirichlet Green function of $-\Delta$ in
$\Omega$, characterized by
\begin{equation}\label{eq:laplace-green}
-\Delta_x g(x,y)=\delta_y
\quad\text{in }\Omega,
\qquad
g(\cdot,y)=0
\quad\text{on }\partial\Omega.
\end{equation}
For $x\neq y$, define
\begin{equation}\label{eq:weighted-green-definition}
G_\alpha(x,y)
:=
\int_\Omega
g(x,z)|z|^{-\alpha}g(z,y)\,dz.
\end{equation}
For $x,y\in\Omega$ with $x\neq y$, the integral in
\eqref{eq:weighted-green-definition} is finite and
$G_\alpha(x,y)=G_\alpha(y,x)>0$; the verification is given in
Appendix~\ref{sec:appendix-green}.
For measurable $f$, define, wherever the integrals converge
absolutely,
\begin{align*}
(\mathcal T f)(x)
&:=\int_\Omega g(x,y)f(y)\,dy,
\\
(\mathcal G_\alpha f)(x)
&:=\int_\Omega G_\alpha(x,y)f(y)\,dy.
\end{align*}

In this section, we derive the asymptotic expansions of
$P_\Omega U_\delta$ and $P_\Omega Z_\delta$ as
$\delta\downarrow0$. These expansions will be used in the error
analysis and the finite-dimensional reduction. For $\delta>0$, let $P_\Omega U_\delta$ denote the unique
weak solution of \eqref{eq:projection}.
Since $U_\delta\in L^\infty(\Omega)$,
$|x|^{-\alpha}U_\delta^{p_\alpha-1}$ satisfies
\eqref{eq:green-data-integrability} and
\eqref{eq:weighted-L2-source-condition}. Thus,
Lemma~\ref{lem:green-factorization} and
Proposition~\ref{prop:weak-formulation} give
\begin{equation}\label{eq:projection-Green}
P_\Omega U_\delta(x)
=
\int_\Omega G_\alpha(x,y)|y|^{-\alpha}
U_\delta(y)^{p_\alpha-1}\,dy
>0,
\qquad x\in\Omega.
\end{equation}
We next expand $P_\Omega U_\delta-U_\delta$ and estimate
the remainder and its $\delta$-derivative.

\begin{proposition}\label{prop:projection-expansion}
There exist $\delta_*\in(0,1)$ and $C>0$ such that, for every
$0<\delta<\delta_*$,
\begin{equation}\label{eq:projection-expansion}
P_\Omega U_\delta(x)
=
U_\delta(x)
-
M\delta^{\frac{N-4+\alpha}{2}}H_\alpha(x,0)
+
R_\delta(x),
\qquad x\in\Omega,
\end{equation}
where
\begin{equation}\label{eq:Rdelta-uniform}
\|R_\delta\|_{L^\infty(\Omega)}
+
\|\delta\partial_\delta R_\delta\|_{L^\infty(\Omega)}
+
\||x|^\alpha\Delta R_\delta\|_{L^\infty(\Omega)}
+
\||x|^\alpha\Delta(\delta\partial_\delta R_\delta)\|_{L^\infty(\Omega)}
\leq C\delta^{\frac{N-\alpha}{2}}.
\end{equation}
Moreover, for every compact set
$K\subset\overline{\Omega}\setminus\{0\}$, there also exists
$C_K>0$ such that
\begin{equation}\label{eq:Rdelta-local}
\|R_\delta\|_{C^4(K)}
+
\|\delta\partial_\delta R_\delta\|_{C^4(K)}
\leq C_K\delta^{\frac{N-\alpha}{2}}.
\end{equation}
\end{proposition}

\begin{proof}

Set $R_\delta=P_\Omega U_\delta-U_\delta+
M\delta^{\frac{N-4+\alpha}{2}}H_\alpha(\cdot,0)$ and
$S_\delta=-|x|^\alpha\Delta R_\delta$.
By \eqref{eq:H-factor-equation}--\eqref{eq:H-boundary-data}
and \eqref{eq:projection}, we have
\begin{equation}\label{eq:R-S-factorized-system}
-\Delta S_\delta=0,\qquad
-\Delta R_\delta=|x|^{-\alpha}S_\delta\quad\text{in }\Omega.
\end{equation}
On $\partial\Omega$, from Lemma~\ref{lem:tail-mass}, we also have
\begin{equation}\label{eq:R-S-boundary-control}
\sum_{j=0}^1\left(
\|(\delta\partial_\delta)^jR_\delta\|_{C^{4,\gamma}(\partial\Omega)}
+\|(\delta\partial_\delta)^jS_\delta\|_{C^{4,\gamma}(\partial\Omega)}
\right)\leq C\delta^{\frac{N-\alpha}{2}}.
\end{equation}
Differentiation of \eqref{eq:projection-Green} on compact
$\delta$-intervals is justified by
$|\delta\partial_\delta U_\delta|\leq CU_\delta$.

Applying $\delta\partial_\delta$ to
\eqref{eq:R-S-factorized-system}, we obtain
\begin{equation}\label{eq:R-S-differentiated-system}
-\Delta(\delta\partial_\delta S_\delta)=0,
\qquad
-\Delta(\delta\partial_\delta R_\delta)
=|x|^{-\alpha}\delta\partial_\delta S_\delta
\quad\text{in }\Omega.
\end{equation}

Since $\alpha<2$,
\begin{equation}\label{eq:R-S-bound}
\sup_{x\in\Omega}\int_\Omega g(x,y)|y|^{-\alpha}dy<\infty,
\qquad
\sum_{j=0}^1\left(
\|(\delta\partial_\delta)^jR_\delta\|_\infty
+\|(\delta\partial_\delta)^jS_\delta\|_\infty\right)
\leq C\delta^{\frac{N-\alpha}{2}}.
\end{equation}
{The second estimate} follows from the maximum principle and
proves \eqref{eq:Rdelta-uniform}.  
By \eqref{eq:R-S-factorized-system}--\eqref{eq:R-S-bound}, and
interior and boundary Schauder estimates on compact subsets of
$\overline\Omega\setminus\{0\}$ imply \eqref{eq:Rdelta-local}.

\end{proof}

 \begin{corollary}\label{cor:projection-asymptotics}
For every fixed $R>0$, as $\delta\downarrow0$,
\begin{equation}\label{eq:projection-inner}
\delta^{\frac{N-4+\alpha}{2}}
P_\Omega U_\delta(\delta y)
=
U(y)
-
MR_\alpha(0)\delta^{N-4+\alpha}
+
O_R\!\left(
\delta^{N-4+\alpha+\min\{1,2-\alpha\}}
\right)
\end{equation}
uniformly for $|y|\leq R$. Moreover,
\begin{equation}\label{eq:projection-outer}
\delta^{-\frac{N-4+\alpha}{2}}P_\Omega U_\delta
\longrightarrow MG_\alpha(\cdot,0)
\quad\text{in }
C^4_{\mathrm{loc}}
\bigl(\overline\Omega\setminus\{0\}\bigr).
\end{equation}
\end{corollary}

\begin{proof}

For fixed $R>0$, Proposition~\ref{prop:green-two-scale} and
\eqref{eq:Rdelta-uniform} give, uniformly on $B_R$,
\begin{equation*}
H_\alpha(\delta y,0)-R_\alpha(0)
=O_R(\delta^{\min\{1,2-\alpha\}}),\qquad
\delta^{\frac{N-4+\alpha}{2}}R_\delta(\delta y)=O(\delta^{N-2}).
\end{equation*}
Since
$N-2\geq N-4+\alpha+\min\{1,2-\alpha\}$, by \eqref{eq:projection-expansion}, we get \eqref{eq:projection-inner}.
For compact $K\subset\overline\Omega\setminus\{0\}$,
\eqref{eq:U-tail}--\eqref{eq:mass-tail-identity} and
\eqref{eq:Rdelta-local} yield
\begin{equation*}
\left\|\delta^{-\frac{N-4+\alpha}{2}}P_\Omega U_\delta
-MG_\alpha(\cdot,0)\right\|_{C^4(K)}
\leq C_K\delta^{2-\alpha}\longrightarrow0.
\end{equation*}

\end{proof}

For $\delta>0$, set
\begin{equation*}
Z_\delta(x)
:=-\delta\partial_\delta U_\delta(x)
=\delta^{-\frac{N-4+\alpha}{2}}
Z_0\left(\frac{x}{\delta}\right).
\end{equation*}
Let $P_\Omega Z_\delta$ be the unique  solution of
\begin{equation}\label{eq:PZ-definition}
\begin{cases}
L_\alpha(P_\Omega Z_\delta)
=
(p_\alpha-1)|x|^{-\alpha}
U_\delta^{p_\alpha-2}Z_\delta
& \text{in }\Omega,\\
P_\Omega Z_\delta
=
\Delta(P_\Omega Z_\delta)
=
0
& \text{on }\partial\Omega.
\end{cases}
\end{equation}
Then, we have the following result.
\begin{lemma}\label{lem:projected-dilation}
For every $\delta>0$, it holds
\begin{equation}\label{eq:PZ-derivative}
P_\Omega Z_\delta
=
-\delta\partial_\delta(P_\Omega U_\delta).
\end{equation}
Moreover, for every $0<\delta<\delta_*$,
\begin{equation}\label{eq:PZ-expansion}
P_\Omega Z_\delta(x)
=
Z_\delta(x)
+
\frac{N-4+\alpha}{2}M
\delta^{\frac{N-4+\alpha}{2}}H_\alpha(x,0)
+
\widetilde R_\delta(x),
\end{equation}
where
$\widetilde R_\delta:=-\delta\partial_\delta R_\delta$
satisfies
\begin{equation}\label{eq:PZ-remainder}
\|\widetilde R_\delta\|_{L^\infty(\Omega)}
+
\||x|^\alpha\Delta\widetilde R_\delta\|_{L^\infty(\Omega)}
\leq
C\delta^{\frac{N-\alpha}{2}}.
\end{equation}
\end{lemma}

\begin{proof}
Differentiating \eqref{eq:projection-Green} and using
$Z_\delta=-\delta\partial_\delta U_\delta$
yields \eqref{eq:PZ-derivative}.
Applying $-\delta\partial_\delta$ to
\eqref{eq:projection-expansion} and using
\eqref{eq:PZ-derivative}, we obtain
\eqref{eq:PZ-expansion} with
$\widetilde R_\delta=-\delta\partial_\delta R_\delta$;
\eqref{eq:Rdelta-uniform} implies \eqref{eq:PZ-remainder}.
Since $|Z_\delta|\leq CU_\delta$,
$\|H_\alpha(\cdot,0)\|_{L^\infty(\Omega)}<\infty$, and
$\delta^{\frac{N-4+\alpha}{2}}\leq C_\Omega U_\delta$
by \eqref{eq:Udelta},
\eqref{eq:PZ-expansion}--\eqref{eq:PZ-remainder} give
\begin{equation}\label{eq:projected-dilation-bound}
|P_\Omega Z_\delta|
\leq C\left(U_\delta+
\delta^{\frac{N-4+\alpha}{2}}\right)
\leq C_\Omega U_\delta.
\end{equation}
 
\end{proof}

Set
\begin{equation}\label{eq:Wdelta}
W_\delta(x)
:=U_\delta(x)+\delta^{\frac{N-4+\alpha}{2}}.
\end{equation}
Since $\Omega$ is bounded, \eqref{eq:Udelta} implies
\begin{equation*}
\inf_{0<\delta\leq1}\inf_{x\in\Omega}
\delta^{-\frac{N-4+\alpha}{2}}U_\delta(x)>0.
\end{equation*}
Therefore,
\begin{equation}\label{eq:W-comparable-U-1}
U_\delta(x)\leq W_\delta(x)\leq C_\Omega U_\delta(x),
\qquad x\in\Omega,\quad 0<\delta\leq1.
\end{equation}

We now introduce the weighted pointwise norms and the
orthogonality condition used below. For $\delta>0$, let
\begin{equation}\label{eq:Qdelta}
Q_\delta(x)
:=
|x|^{-\alpha}U_\delta(x)^{p_\alpha-2}W_\delta(x)
+
\delta^{\frac{N-4+\alpha}{2}},
\qquad x\in\Omega\setminus\{0\},
\end{equation}
where $W_\delta$ is defined in \eqref{eq:Wdelta}. Set
\begin{equation}\label{eq:star-norms}
\|\phi\|_{*,\delta}
:=
\sup_{x\in\Omega}\frac{|\phi(x)|}{W_\delta(x)},
\qquad
\|h\|_{**,\delta}
:=
\operatorname*{ess\,sup}_{x\in\Omega}
\frac{|h(x)|}{Q_\delta(x)},
\end{equation}
and
\begin{equation*}
\begin{aligned}
X_\delta
&:=
\{\phi\in C(\overline\Omega):
\phi=0\text{ on }\partial\Omega\},\\
Y_\delta
&:=
\{h:\Omega\to\mathbb R\text{ measurable}:
\|h\|_{**,\delta}<\infty\}.
\end{aligned}
\end{equation*}
We identify functions in $Y_\delta$ that agree almost
everywhere. Since $W_\delta$ is positive and continuous on
$\overline\Omega$, and $Q_\delta>0$ almost everywhere,
$(X_\delta,\|\cdot\|_{*,\delta})$ and
$(Y_\delta,\|\cdot\|_{**,\delta})$ are Banach spaces.

For $\phi\in X_\delta$, define
\begin{equation*}
\Lambda_\delta(\phi)
:=
\int_\Omega |x|^{-\alpha}
U_\delta^{p_\alpha-2}Z_\delta\phi\,dx.
\end{equation*}
By $|Z_\delta|\leq C U_\delta$ and
$|\phi|\leq\|\phi\|_{*,\delta}W_\delta$,
\begin{equation*}
\begin{aligned}
|\Lambda_\delta(\phi)|
&\leq
C\|\phi\|_{*,\delta}
\left(
\int_\Omega |x|^{-\alpha}U_\delta^{p_\alpha}\,dx
+
\delta^{\frac{N-4+\alpha}{2}}
\int_\Omega |x|^{-\alpha}U_\delta^{p_\alpha-1}\,dx
\right)\\
&\leq
C\left(B+M\delta^{N-4+\alpha}\right)
\|\phi\|_{*,\delta}.
\end{aligned}
\end{equation*}
Thus $\Lambda_\delta\in X_\delta^*$ for every $\delta>0$, and $
\sup_{0<\delta<\delta_*}
\|\Lambda_\delta\|_{X_\delta^*}<\infty.$

For $\phi\in X_\delta\cap\mathcal H_{\alpha,N}(\Omega)$, by \eqref{eq:PZ-definition}
\begin{equation}\label{eq:Lambda-energy-equivalence}
\langle\phi,P_\Omega Z_\delta\rangle_\alpha
=
(p_\alpha-1)\Lambda_\delta(\phi).
\end{equation}
Thus,
\begin{equation*}
\Lambda_\delta(\phi)=0
\quad\Longleftrightarrow\quad
\langle\phi,P_\Omega Z_\delta\rangle_\alpha=0
\end{equation*}
for $\phi\in X_\delta\cap\mathcal H_{\alpha,N}(\Omega)$.

For the estimates below, fix $\tau$ such that
\begin{equation}\label{eq:tau-choice}
0<\tau<\frac14\min\left\{
N-4+\alpha,\;
2-\alpha,\;
1,\;
\frac{2(2-\alpha)(8-3\alpha)}{N+4-2\alpha}
\right\}.
\end{equation}
The next two lemmas control the exponent perturbation and balance
the radial bounds for the projection error. Their proofs follow from
Taylor expansion and radial splitting, respectively, and are omitted.

\begin{lemma}\label{lem:exponent-estimates}
Let $s_0>1$ and $
0<\varepsilon_0<
\min\left\{
s_0-1,\frac{2\tau}{N-4+\alpha}
\right\}$.
There exists $C=C(s_0,\varepsilon_0)>0$ such that, for
$t>0$ and $0<\varepsilon<\frac{\varepsilon_0}{2}$,
\begin{equation}\label{eq:exponent-scalar}
\left|t^{s_0}-t^{s_0-\varepsilon}\right|
\leq
C\varepsilon t^{s_0}(1+|\log t|)
+
C\varepsilon^2t^{s_0-\varepsilon_0}
\mathbf 1_{\{0<t\leq1\}},
\end{equation}
and
\begin{equation}\label{eq:exponent-scalar-derivative}
\left|
\partial_t\bigl(t^{s_0}-t^{s_0-\varepsilon}\bigr)
\right|
\leq
C\varepsilon t^{s_0-1}(1+|\log t|)
+
C\varepsilon^2t^{s_0-1-\varepsilon_0}
\mathbf 1_{\{0<t\leq1\}},
\end{equation}
where   $\mathbf 1_{\{0<t\leq1\}}$ equals $1$ for $0<t\leq1$
and $0$ for $t>1$.
\end{lemma}

\begin{lemma}\label{lem:transition-algebra}
Set $\sigma_*:=\frac{2(2-\alpha)(N-4+\alpha)}{N+4-2\alpha}$. For $0<\delta<1$ and $0<r<1$, it holds
\begin{equation*}
\min\left\{
\bigl(\delta^{2-\alpha}+r^{2-\alpha}\bigr)^{
\frac{N-4+\alpha}{2-\alpha}},
\delta^{2(2-\alpha)}r^{-(8-3\alpha)}
\right\}
\leq C\delta^{\sigma_*}.
\end{equation*}
Moreover, at
$r=\delta^{\frac{2(2-\alpha)}{N+4-2\alpha}}$,
\begin{equation*}
\bigl(\delta^{2-\alpha}+r^{2-\alpha}\bigr)^{
\frac{N-4+\alpha}{2-\alpha}}
\asymp
\delta^{2(2-\alpha)}r^{-(8-3\alpha)}
=
\delta^{\sigma_*}.
\end{equation*}
\end{lemma}

To estimate the error of the projected bubble, define
\begin{equation}\label{eq:residual-definition}
E_{\delta,\varepsilon}
:=
L_\alpha(P_\Omega U_\delta)
-
|x|^{-\alpha}
(P_\Omega U_\delta)^{p_\alpha-1-\varepsilon}=
|x|^{-\alpha}
\left[
U_\delta^{p_\alpha-1}
-
(P_\Omega U_\delta)^{p_\alpha-1-\varepsilon}
\right],
\end{equation}
where the second equality follows from \eqref{eq:projection}.
Set
\begin{equation}\label{eq:eta-definition}
\eta_{\delta,\varepsilon}
:=
\delta^{\sigma_*}
+
\delta^{2(2-\alpha)-\tau}
+
\varepsilon(1+|\log\delta|).
\end{equation}
For convenience, we write $\dot f:=\delta\partial_\delta f$,
with $\varepsilon$ fixed. If $f$ depends on $d$ through
$\delta=d\varepsilon^{{\frac{1}{N-4+\alpha}}}$, then
$\dot f=d\partial_d f$.
 
\begin{lemma}\label{lem:residual-estimate}
Let $I\Subset(0,\infty)$. There exist
$\varepsilon_I\in(0,1)$ and $C_I>0$ such that, for
$d\in I$, $0<\varepsilon<\varepsilon_I$, and
$\delta=d\varepsilon^{\frac{1}{N-4+\alpha} }$,
\begin{equation}\label{eq:residual-starstar}
\|E_{\delta,\varepsilon}\|_{**,\delta}
\leq C_I\eta_{\delta,\varepsilon},
\end{equation}
and
\begin{equation}\label{eq:residual-derivative-starstar}
\|\delta\partial_\delta E_{\delta,\varepsilon}\|_{**,\delta}
\leq
C_I(1+|\log\delta|)\eta_{\delta,\varepsilon}.
\end{equation}
\end{lemma}

\begin{proof}
For $d\in I\Subset(0,\infty)$,
\begin{equation}\label{eq:sup-I-alpha-1}
(\sup I)^{-(N-4+\alpha)}\delta^{N-4+\alpha}
\leq\varepsilon\leq
(\inf I)^{-(N-4+\alpha)}\delta^{N-4+\alpha}.
\end{equation}
Choose $0<\varepsilon_0<\min\{p_\alpha-2,
\frac{2\tau}{N-4+\alpha}\}$ and decrease $\varepsilon_I$
so that $\delta<\delta_*$ and $\varepsilon<\frac{\varepsilon_0}{2}$.
For $h_\delta=U_\delta-P_\Omega U_\delta$ and
$z_\delta=-|x|^\alpha\Delta h_\delta$,
\begin{equation*}
-\Delta z_\delta=0,\qquad-\Delta h_\delta=|x|^{-\alpha}z_\delta,
\qquad
(h_\delta,z_\delta)|_{\partial\Omega}
=(U_\delta,-|x|^\alpha\Delta U_\delta)>0.
\end{equation*}
{The last inequality} follows from \eqref{eq:Udelta}. And  from
the maximum principle and \eqref{eq:projection-Green} , we have
\begin{equation}\label{eq:projection-comparison}
0<P_\Omega U_\delta\leq U_\delta,\qquad h_\delta\geq0.
\end{equation}
Moreover, by \eqref{eq:projection-expansion} and \eqref{eq:PZ-expansion}, one has
\begin{equation}\label{eq:hdelta-bound}
0\leq h_\delta\leq C\delta^{\frac{N-4+\alpha}{2}},
\qquad |\dot h_\delta|\leq C\delta^{\frac{N-4+\alpha}{2}},
\end{equation}
while \eqref{eq:projected-dilation-bound} gives
\begin{equation}\label{eq:parameter-derivative-bounds}
|\dot U_\delta|=|Z_\delta|\leq CU_\delta,
\qquad |\delta\partial_\delta(P_\Omega U_\delta)|=|P_\Omega Z_\delta|\leq CW_\delta.
\end{equation}
Decompose
\begin{equation}\label{eq:residual-decomposition}
\begin{aligned}
E_{\delta,\varepsilon}&=E_\delta^{\mathrm{pr}}
+E_{\delta,\varepsilon}^{\mathrm{exp}},\\
E_\delta^{\mathrm{pr}}&=|x|^{-\alpha}
\bigl[U_\delta^{p_\alpha-1}-(P_\Omega U_\delta)^{p_\alpha-1}\bigr],\\
E_{\delta,\varepsilon}^{\mathrm{exp}}&=|x|^{-\alpha}
\bigl[(P_\Omega U_\delta)^{p_\alpha-1}
-(P_\Omega U_\delta)^{p_\alpha-1-\varepsilon}\bigr].
\end{aligned}
\end{equation}
From   $p_\alpha>2$, and
\eqref{eq:hdelta-bound}--\eqref{eq:parameter-derivative-bounds}, we obtain
\begin{equation}\label{eq:projection-residual-majorant}
|E_\delta^{\mathrm{pr}}|+|\dot E_\delta^{\mathrm{pr}}|
\leq C\delta^{\frac{N-4+\alpha}{2}}|x|^{-\alpha}U_\delta^{p_\alpha-2}.
\end{equation}
For $r=|x|$, \eqref{eq:Qdelta} and Lemma~\ref{lem:transition-algebra} imply
\begin{equation}\label{eq:projection-residual-pointwise}
\begin{aligned}
\frac{|E_\delta^{\mathrm{pr}}|+|\dot E_\delta^{\mathrm{pr}}|}{Q_\delta}
&\leq C\min\left\{
(\delta^{2-\alpha}+r^{2-\alpha})^{\frac{N-4+\alpha}{2-\alpha}},
\delta^{2(2-\alpha)}r^{-(8-3\alpha)}\right\}
\leq C\delta^{\sigma_*}.
\end{aligned}
\end{equation}
For $r\geq1$, {the last bound} follows from
$\sigma_*<2(2-\alpha)$.

Set $\mathcal A_\delta=\{h_\delta\leq\frac12U_\delta\}$ and
$\mathcal B_\delta=\Omega\setminus\mathcal A_\delta$.
Since
\begin{equation*}
\frac{h_\delta}{U_\delta}
\leq C(\delta^{2-\alpha}+|x|^{2-\alpha})^{\frac{N-4+\alpha}{2-\alpha}},
\end{equation*}
there is $r_0>0$, independent of small $\delta$, with
$B_{r_0}\subset\mathcal A_\delta$ and
$\mathcal B_\delta\subset\Omega\setminus B_{r_0}$.
On $\mathcal A_\delta$,
\begin{equation*}
\frac12U_\delta\leq P_\Omega U_\delta\leq U_\delta,
\quad |P_\Omega Z_\delta|\leq CU_\delta,
\quad 1+|\log(P_\Omega U_\delta)|\leq C(1+|\log\delta|).
\end{equation*}
Lemma~\ref{lem:exponent-estimates}, $Q_\delta\geq
|x|^{-\alpha}U_\delta^{p_\alpha-2}W_\delta$, and
$U_\delta\geq c_\Omega\delta^{\frac{N-4+\alpha}{2}}$ give
\begin{equation}\label{eq:exponent-inner-pointwise}
\begin{aligned}
\frac{|E_{\delta,\varepsilon}^{\mathrm{exp}}|
+|\dot E_{\delta,\varepsilon}^{\mathrm{exp}}|}{Q_\delta}
&\leq C\varepsilon(1+|\log\delta|)
+C\varepsilon^2\delta^{-\frac{(N-4+\alpha)\varepsilon_0}{2}}
\leq C_I\varepsilon(1+|\log\delta|).
\end{aligned}
\end{equation}
{The last step} uses \eqref{eq:sup-I-alpha-1} and $\varepsilon_0<2$.
On $\mathcal B_\delta$,
\begin{equation*}
U_\delta+P_\Omega U_\delta+|P_\Omega Z_\delta|
\leq C\delta^{\frac{N-4+\alpha}{2}},
\qquad |x|^{-\alpha}\leq C,
\qquad Q_\delta\geq\delta^{\frac{N-4+\alpha}{2}}.
\end{equation*}
Using $\sup_{0<t\leq A}t^\gamma(1+|\log t|)
\leq C_\gamma A^\gamma(1+|\log A|)$ for $\gamma>0$, we obtain
\begin{equation}\label{eq:exponent-outer-pointwise}
\begin{aligned}
\frac{|E_{\delta,\varepsilon}^{\mathrm{exp}}|
+|\dot E_{\delta,\varepsilon}^{\mathrm{exp}}|}{Q_\delta}
&\leq C\varepsilon\delta^{2(2-\alpha)}(1+|\log\delta|)
+C\varepsilon^2\delta^{2(2-\alpha)-\frac{(N-4+\alpha)\varepsilon_0}{2}}\\
&\leq C_I\bigl[\varepsilon(1+|\log\delta|)
+\delta^{2(2-\alpha)-\tau}\bigr].
\end{aligned}
\end{equation}
Here $(N-4+\alpha)\varepsilon_0<2\tau$.
Since $\Omega=\mathcal A_\delta\cup\mathcal B_\delta$,
\eqref{eq:residual-decomposition},
\eqref{eq:projection-residual-pointwise},
\eqref{eq:exponent-inner-pointwise}, and
\eqref{eq:exponent-outer-pointwise} imply
\eqref{eq:residual-starstar} and
\eqref{eq:residual-derivative-starstar}.
\end{proof}

The next lemma provides the energy estimates needed for the reduced-energy expansion.

\begin{lemma}\label{lem:residual-energy-estimate}
Under the assumptions of Lemma~\ref{lem:residual-estimate},
after decreasing $\varepsilon_I$ if necessary, set
\begin{equation*}
\mathscr R_{\delta,\varepsilon}
:=
\delta^{2(N-4+\alpha)}
+
\delta^{N+4-3\alpha-2\tau}
+
\varepsilon^2\bigl(1+|\log\delta|^2\bigr).
\end{equation*}
Then
\begin{equation}\label{eq:residual-weighted-L2-1}
\int_\Omega |x|^{4-\alpha}
\left(
|E_{\delta,\varepsilon}|^2
+
\frac{|\delta\partial_\delta E_{\delta,\varepsilon}|^2}
{1+|\log\delta|^2}
\right)\,dx
\leq C_I\mathscr R_{\delta,\varepsilon},
\end{equation}
and
\begin{equation}\label{eq:residual-energy-dual-1}
\|E_{\delta,\varepsilon}\|_{\mathcal H_{\alpha,N}(\Omega)^*}
+
\frac{
\|\delta\partial_\delta E_{\delta,\varepsilon}\|
_{\mathcal H_{\alpha,N}(\Omega)^*}
}{1+|\log\delta|}
\leq C_I\mathscr R_{\delta,\varepsilon}^{\frac{1}{2}}.
\end{equation}
\end{lemma}

\begin{proof}
By \eqref{eq:projection-residual-majorant} and $x=\delta y$,
\begin{equation*}
\begin{aligned}
\int_\Omega |x|^{4-\alpha}
(|E_\delta^{\mathrm{pr}}|^2+|\dot E_\delta^{\mathrm{pr}}|^2)dx
&\leq C\delta^{2(N-4+\alpha)}
\left(1+\int_1^{\frac{R_\Omega}{\delta}}r^{N-13+5\alpha}dr\right)\\
&\leq C\left(\delta^{2(N-4+\alpha)}
+\delta^{N+4-3\alpha-2\tau}\right).
\end{aligned}
\end{equation*}
Here $R_\Omega:=\sup_{x\in\Omega}|x|<\infty$; {the last
inequality} uses $N+4-3\alpha>0$ and
$1+|\log\delta|\leq C_\tau\delta^{-2\tau}$
for $0<\delta<1$.

Choose
$0<\varepsilon_0<
\min\left\{\frac{p_\alpha-2}{2},
\frac{2\tau}{N-4+\alpha}\right\}$
and decrease $\varepsilon_I$ so that
$\varepsilon<{\frac{\varepsilon_0}{2}}$. For
$\mu\in\{p_\alpha-1,p_\alpha-1-\varepsilon_0\}$,
we have $\mu>1$. By
\eqref{eq:projection-comparison},
\eqref{eq:projected-dilation-bound}, and
\begin{equation*}
\sup_{0<t\leq A}
t^{2\mu-j}(1+|\log t|^2)
\leq
C A^{2\mu-j}(1+|\log A|^2),
\qquad j=0,2,
\end{equation*}
we obtain
\begin{equation*}
\begin{aligned}
&\int_\Omega |x|^{4-3\alpha}
\left[
(P_\Omega U_\delta)^{2\mu}
+|P_\Omega Z_\delta|^2
(P_\Omega U_\delta)^{2\mu-2}
\right]
(1+|\log(P_\Omega U_\delta)|^2)\,dx\\
&\quad\leq
C\int_\Omega |x|^{4-3\alpha}
U_\delta^{2\mu}(1+|\log U_\delta|^2)\,dx\\
&\quad\leq
C(1+|\log\delta|^2)
\delta^{(N-4+\alpha)(p_\alpha-1-\mu)}
\int_{\mathbb R^N}|y|^{4-3\alpha}U^{2\mu}\,dy\\
&\quad\leq C(1+|\log\delta|^2).
\end{aligned}
\end{equation*}
Here $|\log U_\delta|\leq C(1+|\log\delta|)$ on
$\Omega$, while \eqref{eq:Udelta} and
$\mu\geq {\frac{p_\alpha}{2}}$ imply
\begin{equation*}
\int_{\mathbb R^N}|y|^{4-3\alpha}U^{2\mu}\,dy
\leq C\left(
\int_0^1 r^{N+3-3\alpha}\,dr
+\int_1^\infty
r^{-(N-4+\alpha)-1}\,dr
\right)<\infty.
\end{equation*}
Applying \eqref{eq:exponent-scalar} and
\eqref{eq:exponent-scalar-derivative} with
$s_0=p_\alpha-1$, and using
\eqref{eq:PZ-derivative}, we obtain
\begin{equation*}
\int_\Omega |x|^{4-\alpha}
\left(
|E_{\delta,\varepsilon}^{\mathrm{exp}}|^2
+|\dot E_{\delta,\varepsilon}^{\mathrm{exp}}|^2
\right)\,dx
\leq C\varepsilon^2(1+|\log\delta|^2).
\end{equation*}
{Together with} \eqref{eq:residual-decomposition}, this proves
\eqref{eq:residual-weighted-L2-1}. Finally, \eqref{eq:weighted-source-dual-bound} and
\eqref{eq:residual-weighted-L2-1} imply
\eqref{eq:residual-energy-dual-1}.
\end{proof}

\section{The projected   equation}\label{sec:linear}

In this section, we prove a uniform inverse estimate for the
projected linearized equation. We impose the condition
\begin{equation*}
K_\delta^\perp
:=
\left\{
\phi\in X_\delta:\Lambda_\delta(\phi)=0
\right\}.
\end{equation*}
By \eqref{eq:Lambda-energy-equivalence},
\begin{equation*}
K_\delta^\perp\cap\mathcal H_{\alpha,N}(\Omega)
=
\left\{
\phi\in X_\delta\cap\mathcal H_{\alpha,N}(\Omega):
\langle\phi,P_\Omega Z_\delta\rangle_\alpha=0
\right\}.
\end{equation*}
Set
\begin{equation}\label{eq:chi-definition}
\chi_\delta:=|x|^{-\alpha}U_\delta^{p_\alpha-2}Z_\delta.
\end{equation}
The inner-limit and tightness results used below are proved in Appendix~\ref{sec:appendix-map}. For $h\in Y_\delta$, we consider
$(\phi,c)\in K_\delta^\perp\times\mathbb R$ satisfying
\begin{equation}\label{eq:projected-linear}
\begin{cases}
L_\alpha\phi
-
(p_\alpha-1-\varepsilon)|x|^{-\alpha}
(P_\Omega U_\delta)^{p_\alpha-2-\varepsilon}\phi
=
h+c\chi_\delta
& \text{in }\Omega,\\
\phi=\Delta\phi=0
& \text{on }\partial\Omega.
\end{cases}
\end{equation}
We shall denote the solution operator by
\begin{equation*}
\begin{aligned}
T_{\delta,\varepsilon}&:Y_\delta\longrightarrow
K_\delta^\perp\times\mathbb R,\\
T_{\delta,\varepsilon}h
&=\bigl(T_{\delta,\varepsilon}^{(1)}h,
T_{\delta,\varepsilon}^{(2)}h\bigr)=(\phi,c).
\end{aligned}
\end{equation*}
To study the dependence on $d$, we fix $\varepsilon>0$ and write
$\bar\delta:=\varepsilon^{\frac{1}{N-4+\alpha}}$ and
$\delta=d\bar\delta$. Let
\begin{equation*}
\mathcal I_d\phi
:=
\frac{W_{\bar\delta}}{W_\delta}\phi,
\qquad
\mathcal J_dh
:=
\frac{Q_{\bar\delta}}{Q_\delta}h.
\end{equation*}
Then
\begin{equation*}
\|\mathcal I_d\phi\|_{*,\bar\delta}
=
\|\phi\|_{*,\delta},
\qquad
\|\mathcal J_dh\|_{**,\bar\delta}
=
\|h\|_{**,\delta}.
\end{equation*}
We therefore introduce
\begin{equation*}
\widehat T_{d,\varepsilon}
:=
\bigl(\mathcal I_d\times\operatorname{id}_{\mathbb R}\bigr)
T_{\delta,\varepsilon}\mathcal J_d^{-1}
:
Y_{\bar\delta}
\longrightarrow
X_{\bar\delta}\times\mathbb R.
\end{equation*}
The following proposition establishes the well-definedness and
uniform boundedness of $T_{\delta,\varepsilon}$, together with
the $C^1$ dependence of $\widehat T_{d,\varepsilon}$ on $d$.

\begin{proposition}
\label{prop:linear-invertibility}
Assume \eqref{eq:nonresonant} holds, and let
$I\Subset(0,\infty)$ be an open interval.
There exist $\varepsilon_I\in(0,1)$ and $C_I>0$ such that,
for $0<\varepsilon<\varepsilon_I$, $d\in I$, and
$\delta=d\varepsilon^{\frac{1}{N-4+\alpha}}$, the following hold.

\begin{enumerate}[label=\textup{(\roman*)}]
\item For every $h\in Y_\delta$,
\eqref{eq:projected-linear} has a unique solution
$(\phi,c)\in K_\delta^\perp\times\mathbb R$, with
\begin{equation}\label{eq:linear-estimate}
\|\phi\|_{*,\delta}+|c|
\leq C_I\|h\|_{**,\delta}.
\end{equation}

\item For each fixed $\varepsilon$, the map
$d\mapsto\widehat T_{d,\varepsilon}$ is $C^1$ in operator norm.
If $d\mapsto\mathcal J_dh(d)$ belongs to
$C^1(I;Y_{\bar\delta})$, then
$d\mapsto(\mathcal I_d\phi(d),c(d))$ belongs to
$C^1(I;X_{\bar\delta}\times\mathbb R)$, and
\begin{equation}\label{eq:linear-d-derivative}
\|d\partial_d\phi\|_{*,\delta}
+|d\partial_dc|
\leq
C_I(1+|\log\varepsilon|)\|h\|_{**,\delta}
+C_I\|d\partial_dh\|_{**,\delta}.
\end{equation}
\end{enumerate}
\end{proposition}

\begin{proof}

{Set}
$a_{\delta,\varepsilon}=(p_\alpha-1-\varepsilon)|x|^{-\alpha}
(P_\Omega U_\delta)^{p_\alpha-2-\varepsilon}$ and
$\mathfrak r_{\delta,\varepsilon}
=\frac{a_{\delta,\varepsilon}P_\Omega Z_\delta}{p_\alpha-1}-\chi_\delta$.
Differentiating \eqref{eq:residual-definition} with
$\varepsilon$ fixed and using \eqref{eq:PZ-derivative}, we obtain
\begin{equation*}
\dot E_{\delta,\varepsilon}
=a_{\delta,\varepsilon}P_\Omega Z_\delta
-(p_\alpha-1)\chi_\delta
=(p_\alpha-1)\mathfrak r_{\delta,\varepsilon}.
\end{equation*}
Since $\Omega=\mathcal A_\delta\cup\mathcal B_\delta$,
\eqref{eq:projection-residual-pointwise},
\eqref{eq:exponent-inner-pointwise}, and
\eqref{eq:exponent-outer-pointwise} imply
\begin{equation}\label{eq:projected-kernel-defect-pointwise}
\|\mathfrak r_{\delta,\varepsilon}\|_{**,\delta}
\leq C_I\eta_{\delta,\varepsilon}.
\end{equation}
Let $D_\delta=\frac{\Lambda_\delta(P_\Omega Z_\delta)}{p_\alpha-1}$.
By \eqref{eq:PZ-expansion}, \eqref{eq:projected-dilation-bound},
and dominated convergence,
\begin{equation}\label{eq:projected-kernel-pairing-limit}
D_\delta\longrightarrow\frac1{p_\alpha-1}
\int_{\mathbb R^N}|y|^{-\alpha}U^{p_\alpha-2}Z_0^2dy>0.
\end{equation}
Moreover, $\int_\Omega Q_\delta W_\delta dx\leq C$.
Symmetry of $G_\alpha$ and
$\mathcal G_\alpha\chi_\delta=(p_\alpha-1)^{-1}P_\Omega Z_\delta$
therefore yield
\begin{equation}\label{eq:multiplier-general-estimate}
\begin{aligned}
cD_\delta&=-\int_\Omega\mathfrak r_{\delta,\varepsilon}\phi\,dx
-\Lambda_\delta(\mathcal G_\alpha h),\\
|c|&\leq C_I\eta_{\delta,\varepsilon}\|\phi\|_{*,\delta}
+C_I\|h\|_{**,\delta}.
\end{aligned}
\end{equation}
If \eqref{eq:linear-estimate} fails, then
\eqref{eq:multiplier-general-estimate} gives
$\varepsilon_n\to0$, $d_n\in I$,
$\delta_n=d_n\varepsilon_n^{\frac{1}{N-4+\alpha}}$,
$h_n\in Y_{\delta_n}$, and solutions
$(\phi_n,c_n)$ of \eqref{eq:projected-linear} such that
\begin{equation}\label{eq:linear-normalization}
\|\phi_n\|_{*,\delta_n}=1,\qquad
\|h_n\|_{**,\delta_n}+|c_n|\to0.
\end{equation}
Set $\Omega_n=\delta_n^{-1}\Omega$,
$\widetilde\phi_n=\delta_n^{\frac{N-4+\alpha}{2}}\phi_n(\delta_n\cdot)$,
$F_n=a_{\delta_n,\varepsilon_n}\phi_n+h_n+c_n\chi_{\delta_n}$,
$\widetilde F_n=\delta_n^{\frac{N+4-\alpha}{2}}F_n(\delta_n\cdot)$,
and $\widetilde\psi_n=\delta_n^{\frac{N-\alpha}{2}}
(-|x|^\alpha\Delta\phi_n)(\delta_n\cdot)$.
Then
\begin{equation*}
|\widetilde\phi_n(y)|\leq U(y)+\delta_n^{N-4+\alpha},
\end{equation*}
\begin{equation*}
-\Delta\widetilde\psi_n=\widetilde F_n,\qquad
-\Delta\widetilde\phi_n=|y|^{-\alpha}\widetilde\psi_n.
\end{equation*}
For fixed $R$, by Lemma~\ref{lem:scaled-source-tightness}, we have
\begin{equation*}
\begin{aligned}
|\widetilde F_n(y)|&\leq C_R|y|^{-\max\{\alpha,0\}}
\quad(y\in B_{2R}),\\
\int_{B_{2R}}|\widetilde\psi_n|dy
&\leq C_R\int_{\Omega_n}(1+|z|)^{2-N}|\widetilde F_n(z)|dz\leq C_R.
\end{aligned}
\end{equation*}
Here the lemma applies to $b_n=P_\Omega U_{\delta_n}$,
$z_n=\phi_n$, and separately to $h_n$ and $c_n\chi_{\delta_n}$.
Lemma~\ref{lem:inner-pointwise-compactness} and annular regularity give
\begin{equation*}
\widetilde\phi_n\to\widetilde\phi
\quad\text{in }C_{\mathrm{loc}}(\mathbb R^N)
\cap C^{3,\gamma}_{\mathrm{loc}}(\mathbb R^N\setminus\{0\}),
\quad0<\gamma<1.
\end{equation*}
Morever, by the definition of $a_{\delta,\varepsilon}$ and
\eqref{eq:projection-inner},
\begingroup\small
\begin{equation*}
\begin{aligned}
\delta_n^{4-\alpha}a_{\delta_n,\varepsilon_n}(\delta_n y)
&=(p_\alpha-1-\varepsilon_n)
\delta_n^{{\frac{(N-4+\alpha)\varepsilon_n}{2}}}|y|^{-\alpha}
\left[
\delta_n^{{\frac{N-4+\alpha}{2}}}
P_\Omega U_{\delta_n}(\delta_n y)
\right]^{p_\alpha-2-\varepsilon_n}\\
&\longrightarrow
(p_\alpha-1)|y|^{-\alpha}U(y)^{p_\alpha-2}
\end{aligned}
~\text{in }C_{\mathrm{loc}}(\mathbb R^N\setminus\{0\}).
\end{equation*}
\endgroup
Thus $\mathcal L_0\widetilde\phi=0$ in
$\mathbb R^N\setminus\{0\}$, and
$|\widetilde\phi|\leq CU$. Lemma~\ref{lem:inner-removability} and
Proposition~\ref{prop:whole-space-profile-kernel} yield $\widetilde\phi=aZ_0$.
Then
\begin{equation*}
0=\lim_n\int_{\Omega_n}|y|^{-\alpha}U^{p_\alpha-2}Z_0\widetilde\phi_n dy
=a\int_{\mathbb R^N}|y|^{-\alpha}U^{p_\alpha-2}Z_0^2dy,
\end{equation*}
which imply that $a=0$. Hence,
\begin{equation}\label{eq:inner-zero}
\sup_{|y|\leq R}\frac{|\widetilde\phi_n(y)|}{U(y)+\delta_n^{N-4+\alpha}}
\to0\qquad(R>0\text{ fixed}).
\end{equation}
By \eqref{eq:scaled-source-tightness} and
\eqref{eq:linear-normalization}, we obtain
\begin{equation*}
\int_{\Omega_n}|\widetilde F_n|dy\to0.
\end{equation*}
For fixed $\rho>0$, \eqref{eq:Udelta} and
\eqref{eq:projection-comparison} give
\begin{equation*}
0<P_\Omega U_{\delta_n}(x)\leq U_{\delta_n}(x)
\leq C_\rho\delta_n^{\frac{N-4+\alpha}{2}},
\qquad x\in\Omega\setminus B_\rho.
\end{equation*}
Together with \eqref{eq:linear-normalization} and
\eqref{eq:W-comparable-U-1}, this implies
\begin{equation*}
\|\mathbf1_{\Omega\setminus B_\rho}
a_{\delta_n,\varepsilon_n}\phi_n\|_{**,\delta_n}
\leq C_\rho\delta_n^{2(2-\alpha)-\tau}\to0.
\end{equation*}
Using the boundedness of $G_\alpha(x,y)$ when
$x\notin B_{2\rho}$, $y\in B_\rho$, and Lemma~\ref{lem:green-map}, we get
\begin{equation}\label{eq:outer-zero}
\sup_{\Omega\setminus B_{2\rho}}\frac{|\phi_n|}{W_{\delta_n}}
\leq C_\rho\int_{\Omega_n}|\widetilde F_n|dy
+C\|\mathbf1_{\Omega\setminus B_\rho}F_n\|_{**,\delta_n}\to0.
\end{equation}
For $B_{4\rho_0}\Subset\Omega$ and large $n$,
\begin{equation*}
|x|^{-\alpha}(P_\Omega U_{\delta_n})^{p_\alpha-2-\varepsilon_n}
\leq C|x|^{\alpha-4}
\left(\frac{\delta_n}{|x|}\right)^{2(2-\alpha)-\tau},
\quad\delta_n<|x|<2\rho_0.
\end{equation*}
Together with $\|h_n+c_n\chi_{\delta_n}\|_{**,\delta_n}\to0$,  Lemma~\ref{lem:neck-blowup} yields
\begin{equation}\label{eq:neck-zero}
\lim_{\rho\downarrow0}\lim_{R\to\infty}\limsup_n
\sup_{4R\delta_n<|x|<\frac\rho4}\frac{|\phi_n(x)|}{W_{\delta_n}(x)}=0.
\end{equation}
Hence, equations \eqref{eq:inner-zero}, \eqref{eq:outer-zero},
and \eqref{eq:neck-zero} imply
$\|\phi_n\|_{*,\delta_n}\to0$, contradicting
\eqref{eq:linear-normalization}.

To prove existence, define
\begin{equation*}
\mathcal T_{\delta,\varepsilon}(\phi,c)
=\bigl(\phi-\mathcal G_\alpha(a_{\delta,\varepsilon}\phi+c\chi_\delta),
\Lambda_\delta(\phi)\bigr).
\end{equation*}
Then, the operator $\mathcal T_{0,\delta}(\phi,c)
=(\phi-\frac c{p_\alpha-1}P_\Omega Z_\delta,\Lambda_\delta(\phi))$
is an isomorphism: for  $(\xi,b)$,
$c=\frac{b-\Lambda_\delta(\xi)}{D_\delta}$ and
$\phi=\xi+\frac c{p_\alpha-1}P_\Omega Z_\delta$.
Lemma~\ref{lem:green-map}  yields
$\mathcal T_{\delta,\varepsilon}-\mathcal T_{0,\delta}$ compact.
Estimate~\eqref{eq:linear-estimate} gives injectivity, hence bijectivity by
index zero. Its inverse at $(\mathcal G_\alpha h,0)$ gives
the unique solution of \eqref{eq:projected-linear}. For fixed $\varepsilon$, conjugate the block by
$\mathcal I_d\times\operatorname{id}_{\mathbb R}$ and denote it
by $\widehat{\mathcal T}_{d,\varepsilon}$. Then
\begin{equation*}
\|\dot{\log W_\delta}\|_\infty+\|\dot{\log Q_\delta}\|_\infty\leq C_I,
\qquad |(\delta\partial_\delta)^jP_\Omega U_\delta|
\leq CP_\Omega U_\delta\quad(j=1,2),
\end{equation*}
\begin{equation}\label{eq:parameter-coefficient-bounds}
\|P_\Omega Z_\delta\|_{*,\delta}
+\|\dot\chi_\delta\|_{**,\delta}
+\|\dot a_{\delta,\varepsilon}W_\delta\|_{**,\delta}\leq C_I.
\end{equation}
Moreover,
\begingroup\small
\begin{equation*}
\begin{aligned}
\|(\delta\partial_\delta)^2\log W_\delta\|_\infty
+\|(\delta\partial_\delta)^2\log Q_\delta\|_\infty
+\|(\delta\partial_\delta)^2\chi_\delta\|_{**,\delta}
+\|\bigl[(\delta\partial_\delta)^2
a_{\delta,\varepsilon}\bigr]W_\delta\|_{**,\delta}
\leq C_I.
\end{aligned}
\end{equation*}
\endgroup
Together with \eqref{eq:basic-green-map} and
$\int_\Omega Q_\delta W_\delta\,dx\leq C$, we infer that $d\longmapsto\widehat{\mathcal T}_{d,\varepsilon}\in C^1\bigl(I;\mathcal L(X_{\bar\delta}\times\mathbb R)\bigr),$ and $
d\longmapsto\mathcal I_d\mathcal G_\alpha\mathcal J_d^{-1}\in C^1\bigl(I;\mathcal L(Y_{\bar\delta},X_{\bar\delta})\bigr).
$
Therefore, $
d\partial_d\widehat{\mathcal T}_{d,\varepsilon}^{-1}=-\widehat{\mathcal T}_{d,\varepsilon}^{-1}
(d\partial_d\widehat{\mathcal T}_{d,\varepsilon})
\widehat{\mathcal T}_{d,\varepsilon}^{-1}$ and $
\widehat T_{d,\varepsilon}k=\widehat{\mathcal T}_{d,\varepsilon}^{-1}
(\mathcal I_d\mathcal G_\alpha\mathcal J_d^{-1}k,0).$
 
Differentiating \eqref{eq:projected-linear} and
$\Lambda_\delta(\phi)=0$ with respect to $d$ yields
\begin{equation*}
(L_\alpha-a_{\delta,\varepsilon})\dot\phi
=\dot h+\dot a_{\delta,\varepsilon}\phi
+c\dot\chi_\delta+\dot c\chi_\delta,
\end{equation*}
and
\begin{equation}\label{eq:linear-differentiated-constraint}
\Lambda_\delta(\dot\phi)=-\int_\Omega\dot\chi_\delta\phi\,dx.
\end{equation}
Set $b=\frac{\int_\Omega\dot\chi_\delta\phi\,dx}
{\Lambda_\delta(P_\Omega Z_\delta)}$ and
$\widehat\phi=\dot\phi+bP_\Omega Z_\delta$. Then
$\Lambda_\delta(\widehat\phi)=0$, $|b|\leq C_I\|\phi\|_{*,\delta}$, and
\begin{equation}\label{eq:linear-differentiated-corrected}
(L_\alpha-a_{\delta,\varepsilon})\widehat\phi
=\widehat h+\dot c\chi_\delta,\qquad
\widehat h=\dot h+\dot a_{\delta,\varepsilon}\phi+c\dot\chi_\delta
-(p_\alpha-1)b\mathfrak r_{\delta,\varepsilon}.
\end{equation}
Applying \eqref{eq:linear-estimate} to
$(\widehat\phi,\dot c)$ in
\eqref{eq:linear-differentiated-corrected}
and to $(\phi,c)$ in \eqref{eq:projected-linear}, we obtain
\begin{equation*}
\|\dot\phi\|_{*,\delta}+|\dot c|
\leq C_I\bigl[\|\dot h\|_{**,\delta}
+(1+|\log\delta|)\|h\|_{**,\delta}\bigr].
\end{equation*}
Since $\delta=d\varepsilon^{{\frac{1}{N-4+\alpha}}}$
and $d\in I\Subset(0,\infty)$, we have
$1+|\log\delta|\leq C_I(1+|\log\varepsilon|)$,
which proves \eqref{eq:linear-d-derivative}.

\end{proof}

We seek a solution of \eqref{eq:main} in the form
$u=P_\Omega U_\delta+\phi$, with
$\phi\in K_\delta^\perp$. For $\phi\in X_\delta$, define
\begin{equation}\label{eq:nonlinear-remainder}
N_{\delta,\varepsilon}(\phi)
:=
|x|^{-\alpha}\Bigl[
(P_\Omega U_\delta+\phi)_+^{p_\alpha-1-\varepsilon}
-(P_\Omega U_\delta)^{p_\alpha-1-\varepsilon}
-(p_\alpha-1-\varepsilon)
(P_\Omega U_\delta)^{p_\alpha-2-\varepsilon}\phi
\Bigr].
\end{equation}
The projected equation for
$(\phi,c)\in K_\delta^\perp\times\mathbb R$ is
\begin{equation}\label{eq:nonlinear-projected}
\begin{cases}
L_\alpha\phi
-(p_\alpha-1-\varepsilon)|x|^{-\alpha}
(P_\Omega U_\delta)^{p_\alpha-2-\varepsilon}\phi
=
-E_{\delta,\varepsilon}
+N_{\delta,\varepsilon}(\phi)+c\chi_\delta
&\text{in }\Omega,\\
\phi=\Delta\phi=0
&\text{on }\partial\Omega.
\end{cases}
\end{equation}
By \eqref{eq:residual-definition} and
\eqref{eq:nonlinear-remainder}, the differential equation in
\eqref{eq:nonlinear-projected} can be rewritten as
\begin{equation*}
L_\alpha(P_\Omega U_\delta+\phi)
-|x|^{-\alpha}(P_\Omega U_\delta+\phi)_+^{p_\alpha-1-\varepsilon}
=c\chi_\delta.
\end{equation*}
Thus, if $c=0$ and $P_\Omega U_\delta+\phi>0$ in $\Omega$, then
$u=P_\Omega U_\delta+\phi$ solves \eqref{eq:main}. The next lemma gives
the estimates for $N_{\delta,\varepsilon}$ used in the
contraction argument.

\begin{lemma}\label{lem:nonlinear-estimates}
Let $I\Subset(0,\infty)$ and
$\vartheta:=\min\{1,{\frac{p_\alpha-2}{2}}\}$.
There exist $\varepsilon_I,C_I>0$ such that, whenever
$d\in I$, $0<\varepsilon<\varepsilon_I$,
$\delta=d\varepsilon^{{\frac{1}{N-4+\alpha}}}$, and
$\phi_1,\phi_2\in X_\delta$ satisfy
$\max_{i=1,2}\|\phi_i\|_{*,\delta}\leq1$,
\begin{align}
\|N_{\delta,\varepsilon}(\phi_i)\|_{**,\delta}
&\leq C_I\|\phi_i\|_{*,\delta}^{1+\vartheta},
\qquad i=1,2,
\label{eq:N-bound}\\
\|N_{\delta,\varepsilon}(\phi_1)
-N_{\delta,\varepsilon}(\phi_2)\|_{**,\delta}
&\leq C_I
\bigl(\|\phi_1\|_{*,\delta}^{\vartheta}
+\|\phi_2\|_{*,\delta}^{\vartheta}\bigr)
\|\phi_1-\phi_2\|_{*,\delta}.
\label{eq:N-Lipschitz}
\end{align}
\end{lemma}

\begin{proof}

Taking $\varepsilon_I$ sufficiently small, we have $\delta<1$ and
\begin{equation*}
p_\alpha-2-\varepsilon-\vartheta
\geq\frac{p_\alpha-2-\vartheta}{2}>0.
\end{equation*}
By \eqref{eq:projection-comparison} and
\eqref{eq:W-comparable-U-1},
\begin{equation}\label{eq:V-W-comparison}
0<P_\Omega U_\delta\leq U_\delta\leq W_\delta\leq CU_\delta,
\qquad
U_\delta\geq c_\Omega\delta^{\frac{N-4+\alpha}{2}}.
\end{equation}
Since $\delta=d\varepsilon^{\frac{1}{N-4+\alpha}}$, we obtain
\begin{equation*}
U_\delta^{-\varepsilon}
\leq
C\delta^{-\frac{(N-4+\alpha)\varepsilon}{2}}
=
Cd^{-\frac{(N-4+\alpha)\varepsilon}{2}}
\varepsilon^{-\frac{\varepsilon}{2}}
\leq C_I.
\end{equation*}
Thus, by \eqref{eq:Qdelta},
\begin{equation}\label{eq:nonlinear-weight-bound}
|x|^{-\alpha}U_\delta^{p_\alpha-1-\varepsilon}
\leq
C_I|x|^{-\alpha}U_\delta^{p_\alpha-1}
\leq C_IQ_\delta.
\end{equation}
For $t\in[0,1]$, set $\phi_t:=(1-t)\phi_2+t\phi_1$, then
\begin{equation*}
|\phi_t|
\leq
\left(
\|\phi_1\|_{*,\delta}+\|\phi_2\|_{*,\delta}
\right)W_\delta,
\qquad
P_\Omega U_\delta+|\phi_t|\leq CU_\delta.
\end{equation*}
By the fundamental theorem of calculus, we have

\begingroup\small
\begin{equation*}
\begin{aligned}
N_{\delta,\varepsilon}(\phi_1)
-N_{\delta,\varepsilon}(\phi_2)=
(p_\alpha-1-\varepsilon)|x|^{-\alpha}(\phi_1-\phi_2)
\int_0^1
\left[
(P_\Omega U_\delta+\phi_t)_+^{p_\alpha-2-\varepsilon}
-(P_\Omega U_\delta)^{p_\alpha-2-\varepsilon}
\right]\,dt.
\end{aligned}
\end{equation*}
\endgroup
Using  \eqref{eq:V-W-comparison} and
\eqref{eq:nonlinear-weight-bound}, we obtain
\begin{equation*}
\begin{aligned}
|N_{\delta,\varepsilon}(\phi_1)
-N_{\delta,\varepsilon}(\phi_2)|\leq
C_I\left(
\|\phi_1\|_{*,\delta}^{\vartheta}
+\|\phi_2\|_{*,\delta}^{\vartheta}
\right)
\|\phi_1-\phi_2\|_{*,\delta}Q_\delta.
\end{aligned}
\end{equation*}
By \eqref{eq:star-norms}, we obtain \eqref{eq:N-Lipschitz}.
Since $N_{\delta,\varepsilon}(0)=0$, taking $\phi_2=0$
also proves \eqref{eq:N-bound}.
\end{proof}

\begin{proposition}\label{prop:range-equation}
Assume \eqref{eq:nonresonant}, and let
$I\Subset(0,\infty)$ be an open interval.
Then, there exist $\varepsilon_I,C_I>0$ such that, for
$d\in I$, $0<\varepsilon<\varepsilon_I$, and
$\delta=d\varepsilon^{\frac{1}{N-4+\alpha}}$,
problem \eqref{eq:nonlinear-projected} has a unique solution
$(\phi_{d,\varepsilon},c_{d,\varepsilon})
\in K_\delta^\perp\times\mathbb R$
with $\|\phi_{d,\varepsilon}\|_{*,\delta}
\leq C_I\eta_{\delta,\varepsilon}$.
Moreover, for each fixed $\varepsilon$, the map
$d\mapsto(\mathcal I_d\phi_{d,\varepsilon},c_{d,\varepsilon})$
belongs to $C^1(I;X_{\bar\delta}\times\mathbb R)$, and
\begin{align}
\|\phi_{d,\varepsilon}\|_{*,\delta}
+|c_{d,\varepsilon}|
&\leq C_I\eta_{\delta,\varepsilon},
\label{eq:range-estimate}\\
\|d\partial_d\phi_{d,\varepsilon}\|_{*,\delta}
+|d\partial_dc_{d,\varepsilon}|
&\leq
C_I\bigl(1+|\log\varepsilon|\bigr)
\eta_{\delta,\varepsilon}.
\label{eq:range-derivative}
\end{align}
\end{proposition}

\begin{proof}

Let $\mathcal A(\phi)=T_{\delta,\varepsilon}^{(1)}
(-E_{\delta,\varepsilon}+N_{\delta,\varepsilon}(\phi))$.
Choose $C_I>2C_0$ and decrease $\varepsilon_I$ so that
$C_I\eta_{\delta,\varepsilon}\leq1$ and
$C(C_I\eta_{\delta,\varepsilon})^\vartheta\leq\frac14$
uniformly for $d\in I$.
For $\|\phi\|_{*,\delta},\|\phi_i\|_{*,\delta}
\leq C_I\eta_{\delta,\varepsilon}$, by
\eqref{eq:residual-starstar}, \eqref{eq:N-bound},
\eqref{eq:N-Lipschitz}, and \eqref{eq:linear-estimate}, we obtain
\begin{equation*}
\begin{aligned}
\|\mathcal A(\phi)\|_{*,\delta}
&\leq C_0\eta_{\delta,\varepsilon}
+C(C_I\eta_{\delta,\varepsilon})^{1+\vartheta}
\leq \frac34C_I\eta_{\delta,\varepsilon},\\
\|\mathcal A(\phi_1)-\mathcal A(\phi_2)\|_{*,\delta}
&\leq C(C_I\eta_{\delta,\varepsilon})^\vartheta
\|\phi_1-\phi_2\|_{*,\delta}
\leq \frac12\|\phi_1-\phi_2\|_{*,\delta}.
\end{aligned}
\end{equation*}
Let $\phi_{d,\varepsilon}\in K_\delta^\perp$ be the fixed point, and set $
c_{d,\varepsilon}
=T_{\delta,\varepsilon}^{(2)}
\bigl(-E_{\delta,\varepsilon}
+N_{\delta,\varepsilon}(\phi_{d,\varepsilon})\bigr).$
Then $(\phi_{d,\varepsilon},c_{d,\varepsilon})$ solves
\eqref{eq:nonlinear-projected} and satisfies
\eqref{eq:range-estimate}.

By \eqref{eq:N-Lipschitz}, differentiation of
\eqref{eq:nonlinear-remainder} with $\phi$ fixed, and
$|\delta\partial_\delta(P_\Omega U_\delta)|\leq CP_\Omega U_\delta$,
we obtain
\begin{equation*}
\|D_\phi N_{\delta,\varepsilon}(\phi)\|_{\mathcal L(X_\delta,Y_\delta)}
\leq C_I\|\phi\|_{*,\delta}^{\vartheta}.
\end{equation*}
Moreover,
\begin{equation*}
|\dot N_{\delta,\varepsilon}(\phi)|
\leq C|x|^{-\alpha}|\phi|
(P_\Omega U_\delta+|\phi|)^{p_\alpha-2-\varepsilon}
\leq C_I\|\phi\|_{*,\delta}Q_\delta.
\end{equation*}
Since $p_\alpha-1-\varepsilon>1$, the map $t\mapsto(t_+)^{p_\alpha-1-\varepsilon}$ belongs to $C^1(\mathbb R)$.
On $X_{\bar\delta}$, the conjugated map
$\widehat{\mathcal A}_{d,\varepsilon}
=\mathcal I_d\mathcal A\mathcal I_d^{-1}$ is $C^1$ and $
\|D_\xi\widehat{\mathcal A}_{d,\varepsilon}
(\mathcal I_d\phi_{d,\varepsilon})\|
\leq C_I\eta_{\delta,\varepsilon}^\vartheta<\frac12.$
Hence, by the implicit function theorem and uniqueness of the fixed point,
$d\mapsto\mathcal I_d\phi_{d,\varepsilon}$
belongs to $C^1(I;X_{\bar\delta})$.
Since
$c_{d,\varepsilon}
=T_{\delta,\varepsilon}^{(2)}
\bigl(-E_{\delta,\varepsilon}
+N_{\delta,\varepsilon}(\phi_{d,\varepsilon})\bigr)$,
we also have $d\mapsto c_{d,\varepsilon}\in C^1(I)$.

Set $h=-E_{\delta,\varepsilon}
+N_{\delta,\varepsilon}(\phi_{d,\varepsilon})$. Then
\begin{equation*}
\dot h=-\dot E_{\delta,\varepsilon}
+\dot N_{\delta,\varepsilon}(\phi_{d,\varepsilon})
+D_\phi N_{\delta,\varepsilon}(\phi_{d,\varepsilon})
[\dot\phi_{d,\varepsilon}].
\end{equation*}
Moreover,
\begin{equation*}
\begin{aligned}
\|h\|_{**,\delta}
&\leq C_I\eta_{\delta,\varepsilon},\\
\|\dot h\|_{**,\delta}
&\leq C_I(1+|\log\varepsilon|)\eta_{\delta,\varepsilon}
+C_I\eta_{\delta,\varepsilon}^{\vartheta}
\|\dot\phi_{d,\varepsilon}\|_{*,\delta}.
\end{aligned}
\end{equation*}
Applying \eqref{eq:linear-d-derivative} to
$(\phi_{d,\varepsilon},c_{d,\varepsilon})
=T_{\delta,\varepsilon}h$, we obtain
\begin{equation*}
\|\dot\phi_{d,\varepsilon}\|_{*,\delta}
+|\dot c_{d,\varepsilon}|
\leq C_I(1+|\log\varepsilon|)\eta_{\delta,\varepsilon}
+C_I\eta_{\delta,\varepsilon}^{\vartheta}
\|\dot\phi_{d,\varepsilon}\|_{*,\delta}.
\end{equation*}
Since $\eta_{\delta,\varepsilon}\to0$ uniformly for $d\in I$,
we may decrease $\varepsilon_I$ so that
$C_I\eta_{\delta,\varepsilon}^{\vartheta}\leq\frac12$.
Thus \eqref{eq:range-derivative} follows.

\end{proof}

\section{Reduced energy and existence}\label{sec:reduced-energy}
To expand the reduced energy, we first estimate
$J_\varepsilon(P_\Omega U_\delta+\phi_{d,\varepsilon})
-J_\varepsilon(P_\Omega U_\delta)$
and its derivative with respect to $d$.

\begin{lemma}\label{lem:correction-energy}
Assume that \eqref{eq:nonresonant} holds, and fix an open interval
$I\Subset(0,\infty)$. For $d\in I$, set
$\delta=d\varepsilon^{{\frac{1}{N-4+\alpha}}}$ and let
$\phi_{d,\varepsilon}$ given by
Proposition~\ref{prop:range-equation}. Then, as $\varepsilon\downarrow0$, uniformly for $d\in I$,
\begin{equation*}
\sum_{j=0}^{1}
\left|
(d\partial_d)^j
\left[
J_\varepsilon(P_\Omega U_\delta+\phi_{d,\varepsilon})
-
J_\varepsilon(P_\Omega U_\delta)
\right]
\right|
=
o\bigl(\delta^{N-4+\alpha}+\varepsilon\bigr).
\end{equation*}
\end{lemma}

\begin{proof}
Decrease $\varepsilon_I$ so that
$\frac{p_\alpha+2}{2}<p_\alpha-\varepsilon<p_\alpha$.
For $v\geq0$ and $t\in\mathbb R$, set
\begin{equation*}
\mathcal B_{p_\alpha-\varepsilon}(v,t)
=(v+t)_+^{p_\alpha-\varepsilon}-v^{p_\alpha-\varepsilon}
-(p_\alpha-\varepsilon)v^{p_\alpha-1-\varepsilon}t.
\end{equation*}
Applying Taylor's formula when $|t|\leq {\frac{v}{2}}$ and using
$v\leq2|t|$ when $|t|>{\frac{v}{2}}$, we obtain, uniformly in
$\varepsilon$,
\begin{equation}\label{eq:energy-scalar-remainder}
\begin{aligned}
|\mathcal B_{p_\alpha-\varepsilon}(v,t)|
&\leq C(v+|t|)^{p_\alpha-2-\varepsilon}t^2,\\
v|\partial_v\mathcal B_{p_\alpha-\varepsilon}(v,t)|
&\leq C(v+|t|)^{p_\alpha-2-\varepsilon}t^2,\\
|\partial_t\mathcal B_{p_\alpha-\varepsilon}(v,t)|
&\leq C(v+|t|)^{p_\alpha-2-\varepsilon}|t|.
\end{aligned}
\end{equation}
By \eqref{eq:range-estimate} and
$P_\Omega U_\delta\leq U_\delta$, we have
$P_\Omega U_\delta+|\phi_{d,\varepsilon}|\leq C_IU_\delta$.
Together with \eqref{eq:energy-scalar-remainder},
\eqref{eq:subcritical-potential-form}, and
\eqref{eq:weighted-rellich},  we obtain
\begin{equation*}
\int_\Omega |x|^{-\alpha}
|\mathcal B_{p_\alpha-\varepsilon}(P_\Omega U_\delta,\phi_{d,\varepsilon})|dx
\leq C_I\int_\Omega |x|^{\alpha-4}\phi_{d,\varepsilon}^2dx
\leq C_I\|\phi_{d,\varepsilon}\|_\alpha^2.
\end{equation*}
Since $|d\partial_d(P_\Omega U_\delta)|
\leq CP_\Omega U_\delta$, differentiation also gives
\begin{equation*}
\int_\Omega |x|^{-\alpha}
|d\partial_d\mathcal B_{p_\alpha-\varepsilon}
(P_\Omega U_\delta,\phi_{d,\varepsilon})|dx
\leq C_I\|\phi_{d,\varepsilon}\|_\alpha
\bigl(\|\phi_{d,\varepsilon}\|_\alpha
+\|\dot\phi_{d,\varepsilon}\|_\alpha\bigr).
\end{equation*}
By \eqref{eq:weak-energy-identity} and \eqref{eq:residual-definition}, we have
\begingroup\small
\begin{equation*}
\begin{aligned}
J_\varepsilon(P_\Omega U_\delta+\phi_{d,\varepsilon})
-J_\varepsilon(P_\Omega U_\delta)
={}&\int_\Omega E_{\delta,\varepsilon}\phi_{d,\varepsilon}dx
+\frac12\|\phi_{d,\varepsilon}\|_\alpha^2-\frac1{p_\alpha-\varepsilon}\int_\Omega |x|^{-\alpha}
\mathcal B_{p_\alpha-\varepsilon}(P_\Omega U_\delta,\phi_{d,\varepsilon})dx.
\end{aligned}
\end{equation*}
\endgroup
Hence, \eqref{eq:residual-energy-dual-1} and
\eqref{eq:appendix-energy-correction} imply
\begin{equation*}
\sum_{j=0}^1\left|(d\partial_d)^j
\bigl[J_\varepsilon(P_\Omega U_\delta+\phi_{d,\varepsilon})
-J_\varepsilon(P_\Omega U_\delta)\bigr]\right|
\leq C_I(1+|\log\varepsilon|)\mathscr R_{\delta,\varepsilon}.
\end{equation*}
Finally, by \eqref{eq:tau-choice} and $\delta^{N-4+\alpha}=d^{N-4+\alpha}\varepsilon$, uniformly for $d\in I$,
\begin{equation*}
\frac{(1+|\log\varepsilon|)\mathscr R_{\delta,\varepsilon}}{\varepsilon}
\leq C_I\left[\varepsilon(1+|\log\varepsilon|)^3
+\delta^{4(2-\alpha)-2\tau}(1+|\log\varepsilon|)\right]\to0.
\end{equation*}

\end{proof}

We now derive the $C^1$ expansion of
$J_\varepsilon(P_\Omega U_\delta+\phi_{d,\varepsilon})$ for
$\delta=d\varepsilon^{\frac{1}{N-4+\alpha}}$ and $d$ in a compact
subset of $(0,\infty)$. We use the decomposition
\begin{equation*}
\begin{aligned}
J_\varepsilon(P_\Omega U_\delta+\phi_{d,\varepsilon})
=J_0(P_\Omega U_\delta)
+\bigl[J_\varepsilon(P_\Omega U_\delta)-J_0(P_\Omega U_\delta)\bigr]+\bigl[J_\varepsilon(P_\Omega U_\delta+\phi_{d,\varepsilon})
-J_\varepsilon(P_\Omega U_\delta)\bigr].
\end{aligned}
\end{equation*}
By Lemma~\ref{lem:correction-energy},  the last term is
$o(\varepsilon)$ in $C^1$ with respect to $d$.
We therefore expand the first two terms.

\begin{lemma}\label{lem:critical-energy-expansion}
There exist $\delta_*>0$ and
$r_i\in C^1((0,\delta_*))$, $i=1,2,3$, such that
\begin{align}
&\int_\Omega |x|^\alpha|\Delta P_\Omega U_\delta|^2\,dx
=
B-M^2R_\alpha(0)\delta^{N-4+\alpha}
+r_1(\delta),
\label{eq:quadratic-expansion}\\
&\int_\Omega |x|^{-\alpha}(P_\Omega U_\delta)^{p_\alpha}\,dx
=
B-p_\alpha M^2R_\alpha(0)\delta^{N-4+\alpha}
+r_2(\delta),
\label{eq:critical-nonlinear-expansion}\\
&J_0(P_\Omega U_\delta)
=
\left(\frac12-\frac1{p_\alpha}\right)B
+\frac12M^2R_\alpha(0)\delta^{N-4+\alpha}
+r_3(\delta).
\label{eq:J0-projection-expansion}
\end{align}
Moreover,
\begin{equation*}
\sum_{i=1}^3
\left(|r_i(\delta)|+|\delta r_i'(\delta)|\right)
=o(\delta^{N-4+\alpha})
\qquad\text{as }\delta\downarrow0.
\end{equation*}
\end{lemma}

\begin{proof}

Testing \eqref{eq:projection} with $P_\Omega U_\delta$, one has
\begin{equation}\label{eq:projection-energy-identity}
\|P_\Omega U_\delta\|_\alpha^2
=\int_\Omega |x|^{-\alpha}U_\delta^{p_\alpha-1}P_\Omega U_\delta\,dx.
\end{equation}
From \eqref{eq:Udelta}, \eqref{eq:U-tail}, and $|\delta\partial_\delta U_\delta|\leq CU_\delta$, we obtain
\begin{equation}\label{eq:Up-tail-domain}
\sum_{j=0}^1\left|(\delta\partial_\delta)^j
\left[\int_\Omega |x|^{-\alpha}U_\delta^{p_\alpha}dx-B\right]\right|
\leq C\delta^{N-\alpha}=o(\delta^{N-4+\alpha}).
\end{equation}
By \eqref{eq:projection-expansion},
$h_\delta
=M\delta^{\frac{N-4+\alpha}{2}}H_\alpha(\cdot,0)-R_\delta$.
Using \eqref{eq:Rdelta-uniform} and
$\int_{\mathbb R^N}|x|^{-\alpha}U_\delta^{p_\alpha-1}\,dx
=M\delta^{\frac{N-4+\alpha}{2}}$, we obtain
\begin{equation*}
\sum_{j=0}^1\left|(\delta\partial_\delta)^j
\int_\Omega |x|^{-\alpha}
U_\delta^{p_\alpha-1}R_\delta\,dx\right|
\leq C\delta^{N-2}
=o(\delta^{N-4+\alpha}).
\end{equation*}
Since $\Omega$ is independent of $\delta$, we differentiate
under the integral sign before making the change of variables
$x=\delta y$. Dominated convergence, $|Z_0|\leq CU$, and
Lemma~\ref{lem:integral-identities} then give
\begin{equation*}
\begin{gathered}
\delta^{-\frac{N-4+\alpha}{2}}
\int_\Omega |x|^{-\alpha}U_\delta^{p_\alpha-1}H_\alpha(x,0)dx
\longrightarrow MR_\alpha(0),\\
\delta\partial_\delta\left[
\delta^{-\frac{N-4+\alpha}{2}}
\int_\Omega |x|^{-\alpha}U_\delta^{p_\alpha-1}H_\alpha(x,0)dx\right]\\
\longrightarrow R_\alpha(0)\int_{\mathbb R^N}|y|^{-\alpha}
\left[-(p_\alpha-1)U^{p_\alpha-2}Z_0
-\frac{N-4+\alpha}{2}U^{p_\alpha-1}\right]dy=0.
\end{gathered}
\end{equation*}
Hence,
\begin{equation}\label{eq:projection-cross}
\sum_{j=0}^1\left|(\delta\partial_\delta)^j
\left[\int_\Omega |x|^{-\alpha}U_\delta^{p_\alpha-1}h_\delta dx
-M^2R_\alpha(0)\delta^{N-4+\alpha}\right]\right|
=o(\delta^{N-4+\alpha}).
\end{equation}
Combining \eqref{eq:projection-energy-identity},
\eqref{eq:Up-tail-domain}, and \eqref{eq:projection-cross},
we obtain \eqref{eq:quadratic-expansion}.
From Taylor's formula, \eqref{eq:hdelta-bound}, and
\eqref{eq:parameter-derivative-bounds}, we also have
\begin{equation*}
\begin{aligned}
&\sum_{j=0}^1\left|(\delta\partial_\delta)^j
\int_\Omega |x|^{-\alpha}
\bigl[(P_\Omega U_\delta)^{p_\alpha}-U_\delta^{p_\alpha}
+p_\alpha U_\delta^{p_\alpha-1}h_\delta\bigr]dx\right|\\
&\quad\leq C\delta^{N-4+\alpha}
\int_\Omega |x|^{-\alpha}U_\delta^{p_\alpha-2}dx
\leq C\left[\delta^{2(N-4+\alpha)}(1+|\log\delta|)
+\delta^{N-\alpha}\right]
=o(\delta^{N-4+\alpha}).
\end{aligned}
\end{equation*}
The last estimate follows by radial integration, since
$N-4+\alpha>0$ and $N-\alpha-(N-4+\alpha)=2(2-\alpha)>0$.
Combining the Taylor estimate with \eqref{eq:Up-tail-domain}
and \eqref{eq:projection-cross}, we obtain
\eqref{eq:critical-nonlinear-expansion}.
Substituting \eqref{eq:critical-nonlinear-expansion} and \eqref{eq:quadratic-expansion} into the definition of $J_0$ gives
\eqref{eq:J0-projection-expansion}.
\end{proof}

\begin{lemma}\label{lem:exponent-defect}
Let $I\Subset(0,\infty)$ be an open interval and set $L:=\int_{\mathbb R^N}|x|^{-\alpha}U^{p_\alpha}\log U\,dx.$
For all sufficiently small $\varepsilon>0$ and
$\delta=d\varepsilon^{\frac{1}{N-4+\alpha}}$ with $d\in I$,
\begin{equation}\label{eq:exponent-expansion}
J_\varepsilon(P_\Omega U_\delta)
=
J_0(P_\Omega U_\delta)
+
\varepsilon\left[
\frac{L}{p_\alpha}
-
\frac{B}{p_\alpha^2}
-
\frac{(N-4+\alpha)B}{2p_\alpha}\log\delta
\right]
+
r_\varepsilon(d),
\end{equation}
where $r_\varepsilon\in C^1(I)$ and
\begin{equation*}
\sup_{d\in I}
\left(
|r_\varepsilon(d)|
+
|d\partial_d r_\varepsilon(d)|
\right)
=o(\varepsilon)
\qquad\text{as }\varepsilon\downarrow0.
\end{equation*}
\end{lemma}

\begin{proof}

Choose $0<\varepsilon_0<\min\{p_\alpha-2,2,
\frac{N-\alpha}{N-4+\alpha}\}$ and assume
$\varepsilon<\frac{\varepsilon_0}{2}$.
For fixed $\varepsilon$, \eqref{eq:PZ-derivative} gives
\begin{equation*}
|d\partial_d(P_\Omega U_\delta)|=|P_\Omega Z_\delta|
\leq CP_\Omega U_\delta.
\end{equation*}
Set $\mathcal R_\varepsilon(t)=t^{p_\alpha-\varepsilon}
-t^{p_\alpha}+\varepsilon t^{p_\alpha}\log t$.
Taylor's integral formula yields
\begin{equation*}
|\mathcal R_\varepsilon(t)|+t|\mathcal R_\varepsilon'(t)|
\leq C\varepsilon^2
(t^{p_\alpha-\varepsilon_0}+t^{p_\alpha+\varepsilon_0})
(1+|\log t|^2).
\end{equation*}
For $\mu\in\{p_\alpha-\varepsilon_0,p_\alpha,p_\alpha+\varepsilon_0\}$,
$(N-4+\alpha)\mu>N-\alpha$ and
$\int_{\mathbb R^N}|y|^{-\alpha}U^\mu(1+|\log U|^3)dy<\infty$.
Using $P_\Omega U_\delta\leq U_\delta$,  
$\sup_{0<t\leq A}t^\mu(1+|\log t|^3)
\leq CA^\mu(1+|\log A|^3)$, and $x=\delta y$, we obtain
\begin{equation*}
\begin{aligned}
&\int_\Omega |x|^{-\alpha}
\bigl[(P_\Omega U_\delta)^{p_\alpha-\varepsilon_0}
+(P_\Omega U_\delta)^{p_\alpha+\varepsilon_0}\bigr]
(1+|\log(P_\Omega U_\delta)|^3)dx\\
&\quad\leq C\left(\delta^{\frac{(N-4+\alpha)\varepsilon_0}{2}}
+\delta^{-\frac{(N-4+\alpha)\varepsilon_0}{2}}\right)
(1+|\log\delta|^3).
\end{aligned}
\end{equation*}
Hence, uniformly for $d\in I$,
\begin{equation}\label{eq:integrated-exponent-remainder}
\sum_{j=0}^1\left|(d\partial_d)^j
\int_\Omega |x|^{-\alpha}\mathcal R_\varepsilon(P_\Omega U_\delta)dx\right|
\leq C_I\varepsilon^{2-\frac{\varepsilon_0}{2}}
(1+|\log\varepsilon|^3)=o(\varepsilon).
\end{equation}
For $F(t)=t^{p_\alpha}$ or $t^{p_\alpha}\log t$, the mean-value
formula, $p_\alpha>2$, and \eqref{eq:hdelta-bound} yield
\begin{equation}\label{eq:projection-log-moment-error}
\begin{aligned}
&\sum_{j=0}^1\left|(d\partial_d)^j
\int_\Omega |x|^{-\alpha}[F(P_\Omega U_\delta)-F(U_\delta)]dx\right|\\
&\quad\leq C\delta^{\frac{N-4+\alpha}{2}}
\int_\Omega |x|^{-\alpha}U_\delta^{p_\alpha-1}(1+|\log U_\delta|)dx
\leq C\delta^{N-4+\alpha}(1+|\log\delta|).
\end{aligned}
\end{equation}
By \eqref{eq:Udelta} and \eqref{eq:U-tail}, we obtain
\begin{equation}\label{eq:exterior-log-moment-tail}
\sum_{j=0}^1\left|(d\partial_d)^j
\int_{\mathbb R^N\setminus\Omega}|x|^{-\alpha}F(U_\delta)dx\right|
\leq C\delta^{N-\alpha}(1+|\log\delta|),
\end{equation}
The substitution $x=\delta y$ gives
\begin{equation}\label{eq:log-scaling}
\int_{\mathbb R^N}|x|^{-\alpha}U_\delta^{p_\alpha}dx=B,
\qquad
\int_{\mathbb R^N}|x|^{-\alpha}U_\delta^{p_\alpha}\log U_\delta dx
=L-\frac{(N-4+\alpha)B}{2}\log\delta.
\end{equation}
By the definition of $\mathcal R_\varepsilon$, we have
\begin{equation*}
\begin{aligned}
J_\varepsilon(P_\Omega U_\delta)-J_0(P_\Omega U_\delta)
={}&\frac{\varepsilon}{p_\alpha-\varepsilon}
\int_\Omega |x|^{-\alpha}(P_\Omega U_\delta)^{p_\alpha}
\log(P_\Omega U_\delta)dx\\
&-\frac{\varepsilon}{p_\alpha(p_\alpha-\varepsilon)}
\int_\Omega |x|^{-\alpha}(P_\Omega U_\delta)^{p_\alpha}dx
-\frac1{p_\alpha-\varepsilon}
\int_\Omega |x|^{-\alpha}\mathcal R_\varepsilon(P_\Omega U_\delta)dx.
\end{aligned}
\end{equation*}
Applying \eqref{eq:integrated-exponent-remainder},
\eqref{eq:projection-log-moment-error},
\eqref{eq:exterior-log-moment-tail}, and \eqref{eq:log-scaling},
with $\delta^{N-4+\alpha}=d^{N-4+\alpha}\varepsilon$ and
$(p_\alpha-\varepsilon)^{-1}=p_\alpha^{-1}+O(\varepsilon)$,
we obtain \eqref{eq:exponent-expansion} with
$\sup_{d\in I}(|r_\varepsilon|+|d\partial_dr_\varepsilon|)
\leq C_I\varepsilon^{2-\frac{\varepsilon_0}{2}}(1+|\log\varepsilon|^3)
=o(\varepsilon)$.

\end{proof}

Fix $I\Subset(0,\infty)$. For $d\in I$ and sufficiently small
$\varepsilon>0$, define
\begin{equation}\label{eq:reduced-functional}
\widetilde J_\varepsilon(d)
:=
J_\varepsilon\left(
P_\Omega U_{d\varepsilon^{\frac{1}{N-4+\alpha}}}
+
\phi_{d,\varepsilon}
\right).
\end{equation}
Lemmas~\ref{lem:critical-energy-expansion},
\ref{lem:exponent-defect}, and
\ref{lem:correction-energy} give the following expansion in $C^1(I)$.

\begin{proposition}\label{prop:reduced-expansion}
Let $I\Subset(0,\infty)$ be an open interval. For all sufficiently
small $\varepsilon>0$ and $d\in I$,
\begin{equation}\label{eq:full-reduced}
\widetilde J_\varepsilon(d)
=
\left(\frac12-\frac1{p_\alpha}\right)B
-\frac{B}{2p_\alpha}\varepsilon\log\varepsilon
+\varepsilon\bigl(C_0+\Psi(d)\bigr)
+r_\varepsilon(d),
\end{equation}
where
\begin{equation*}
C_0=\frac{L}{p_\alpha}-\frac{B}{p_\alpha^2},
\qquad
\Psi(d)=
\frac12M^2R_\alpha(0)d^{N-4+\alpha}
-\frac{(N-4+\alpha)B}{2p_\alpha}\log d,
\end{equation*}
and $r_\varepsilon\in C^1(I)$ satisfies
$\sup_{d\in I}(|r_\varepsilon(d)|
+|d\partial_d r_\varepsilon(d)|)=o(\varepsilon)$.
Here $r_\varepsilon$ is redefined as the sum of the remainders in
Lemmas~\ref{lem:correction-energy},
\ref{lem:critical-energy-expansion}, and \ref{lem:exponent-defect}.
Moreover, $\Psi$ has a unique critical point $d_0=\big(\frac{B}{p_\alpha M^2R_\alpha(0)}\big)^{\frac{1}{N-4+\alpha}}>0$, with
\begin{align}
\Psi''(d_0)
&=\frac{(N-4+\alpha)^2B}{2p_\alpha d_0^2}>0.
\label{eq:Psi-second}
\end{align}
\end{proposition}

\begin{proof}
Set $\delta=d\varepsilon^{\frac{1}{N-4+\alpha}}$.
By Lemmas \ref{lem:correction-energy},~\ref{lem:critical-energy-expansion} and \ref{lem:exponent-defect}, 
\begin{equation*}
\begin{aligned}
\widetilde J_\varepsilon(d)
={}&
\left(\frac12-\frac1{p_\alpha}\right)B
+\frac12M^2R_\alpha(0)\delta^{N-4+\alpha}+\varepsilon\left[
\frac{L}{p_\alpha}
-\frac{B}{p_\alpha^2}
-\frac{(N-4+\alpha)B}{2p_\alpha}\log\delta
\right]
+r_\varepsilon(d).
\end{aligned}
\end{equation*}
Since $\delta^{N-4+\alpha}=d^{N-4+\alpha}\varepsilon$
and $d\partial_d=\delta\partial_\delta$ for fixed $\varepsilon$, Lemmas~ \ref{lem:correction-energy}, \ref{lem:critical-energy-expansion} and \ref{lem:exponent-defect} imply $\displaystyle\sup_{d\in I}\big(
|r_\varepsilon(d)|
+
|d\partial_d r_\varepsilon(d)|
\big)
=o(\varepsilon).$
Substituting
$\log\delta
=\log d+\frac{\log\varepsilon}{N-4+\alpha}$
proves \eqref{eq:full-reduced}. Due to $N-4+\alpha>0$, direct differentiation of $\Psi$
shows that $d_0$ is its unique critical point and that
\eqref{eq:Psi-second} holds.
\end{proof}

\begin{lemma}\label{lem:multiplier-equivalence}
Let $I\subset(0,\infty)$ be a compact interval with
$d_0\in\operatorname{int}I$. Then, as $\varepsilon\downarrow0$,
\begin{equation}\label{eq:reduced-derivative-c}
\widetilde J_\varepsilon'(d)
=
-\frac{c_{d,\varepsilon}}{d}
\left[
\int_{\mathbb R^N}
|x|^{-\alpha}U^{p_\alpha-2}Z_0^2\,dx
+o(1)
\right]
\end{equation}
uniformly for $d\in I$. In particular, for all sufficiently
small $\varepsilon>0$,
\begin{equation}\label{eq:critical-multiplier-equivalence}
\widetilde J_\varepsilon'(d)=0
\quad\text{if and only if}\quad
c_{d,\varepsilon}=0,
\qquad d\in I.
\end{equation}
\end{lemma}

\begin{proof}
Fix $\varepsilon>0$ and set
$u_{d,\varepsilon}:=P_\Omega U_\delta+\phi_{d,\varepsilon}$.
By \eqref{eq:nonlinear-projected},
\begin{equation*}
L_\alpha u_{d,\varepsilon}
=|x|^{-\alpha}(u_{d,\varepsilon})_+^{p_\alpha-1-\varepsilon}
+c_{d,\varepsilon}\chi_\delta.
\end{equation*}
Proposition~\ref{prop:range-equation} and
$p_\alpha-1-\varepsilon>1$ give
$d\mapsto L_\alpha u_{d,\varepsilon}\in C^1(I;Y_{\bar\delta})$.
By \eqref{eq:appendix-Y-dual} and
Proposition~\ref{prop:weak-formulation},
$\mathcal G_\alpha\in\mathcal L
(Y_{\bar\delta},\mathcal H_{\alpha,N}(\Omega))$.
Hence $u_{d,\varepsilon}=\mathcal G_\alpha(L_\alpha u_{d,\varepsilon})$
implies
$d\mapsto u_{d,\varepsilon}\in C^1(I;\mathcal H_{\alpha,N}(\Omega))$.
Using \eqref{eq:nonlinear-projected}, we obtain
\begin{equation}\label{eq:Jprime-c}
\langle u_{d,\varepsilon}, \phi\rangle_\alpha
-
\int_\Omega
|x|^{-\alpha}(u_{d,\varepsilon})_+^{p_\alpha-1-\varepsilon}
\phi\,dx
=
c_{d,\varepsilon}\int_\Omega\chi_\delta\phi\,dx,
\qquad
\phi\in\mathcal H_{\alpha,N}(\Omega).
\end{equation}
By \eqref{eq:PZ-derivative}, we have $
\partial_dP_\Omega U_\delta
=
-\frac1dP_\Omega Z_\delta.$ Differentiating $\int_\Omega\chi_\delta\phi_{d,\varepsilon}\,dx=0$  with respect to $d$,
we obtain $
\int_\Omega
\chi_\delta\partial_d\phi_{d,\varepsilon}\,dx
=
-\frac1d
\int_\Omega
(\delta\partial_\delta\chi_\delta)
\phi_{d,\varepsilon}\,dx.$
Using $|\delta\partial_\delta\chi_\delta|
\leq C|x|^{-\alpha}U_\delta^{p_\alpha-1}, W_\delta\leq CU_\delta $
and \eqref{eq:range-estimate}, we obtain
\begin{equation*}
\begin{aligned}
\left|
\int_\Omega
\chi_\delta\partial_d\phi_{d,\varepsilon}\,dx
\right|\leq
\frac{C}{d}
\|\phi_{d,\varepsilon}\|_{*,\delta}
\int_\Omega
|x|^{-\alpha}U_\delta^{p_\alpha}\,dx\leq
\frac{C_I}{d}\eta_{\delta,\varepsilon}.
\end{aligned}
\end{equation*}
Differentiating \eqref{eq:reduced-functional} and using
\eqref{eq:Jprime-c} with
$\phi=\partial_du_{d,\varepsilon}$, we obtain
\begin{equation*}
\widetilde J_\varepsilon'(d)
=
c_{d,\varepsilon}
\int_\Omega
\chi_\delta
\left(
-\frac1dP_\Omega Z_\delta
+\partial_d\phi_{d,\varepsilon}
\right)\,dx
=
-\frac{c_{d,\varepsilon}}d
\left[
\int_\Omega\chi_\delta P_\Omega Z_\delta\,dx
+O(\eta_{\delta,\varepsilon}).
\right].
\end{equation*}
By Lemma~\ref{lem:projected-dilation}, we have
\begin{equation*}
\begin{aligned}
\int_\Omega\chi_\delta P_\Omega Z_\delta\,dx
&=
\int_{\delta^{-1}\Omega}
|y|^{-\alpha}U(y)^{p_\alpha-2}Z_0(y)^2\,dy
+O(\delta^{N-4+\alpha})
\\
&=
\int_{\mathbb R^N}
|y|^{-\alpha}U(y)^{p_\alpha-2}Z_0(y)^2\,dy
+o(1).
\end{aligned}
\end{equation*}
Since $\eta_{\delta,\varepsilon}\to0$ uniformly for $d\in I$,
we obtain \eqref{eq:reduced-derivative-c}. Since $Z_0\not\equiv0$ and $|Z_0|\leq CU$,
\begin{equation*}
0<
\int_{\mathbb R^N}
|y|^{-\alpha}U^{p_\alpha-2}Z_0^2\,dy
\leq CB<\infty.
\end{equation*}
Hence \eqref{eq:reduced-derivative-c} implies
\eqref{eq:critical-multiplier-equivalence} for all sufficiently small
$\varepsilon>0$.
\end{proof}

\begin{proof}[\bf{Proof of Theorem~\ref{thm:nonresonant}
and Corollary~\ref{cor:nonresonant-asymptotics}}]
Choose $0<d_-<d_0<d_+$ and set $I=[d_-,d_+]$.
Applying Proposition~\ref{prop:reduced-expansion} on an open
interval containing $I$, we obtain
\begin{equation*}
\sup_{d\in I}
\left|
\varepsilon^{-1}\widetilde J_\varepsilon'(d)
-\Psi'(d)
\right|
\longrightarrow0.
\end{equation*}
Since $\Psi'(d_-)<0<\Psi'(d_+)$, there exists
$d_\varepsilon\in(d_-,d_+)$ such that
$\widetilde J_\varepsilon'(d_\varepsilon)=0$.
The uniqueness of the zero of $\Psi'$ then gives
\begin{equation}\label{eq:depsilon-limit}
d_\varepsilon\longrightarrow d_0.
\end{equation}
Set
\begin{equation*}
\delta_\varepsilon
=d_\varepsilon\varepsilon^{\frac{1}{N-4+\alpha}},
\qquad
u_\varepsilon
=P_\Omega U_{\delta_\varepsilon}
+\phi_{d_\varepsilon,\varepsilon}.
\end{equation*}
By Lemma~\ref{lem:multiplier-equivalence},
$c_{d_\varepsilon,\varepsilon}=0$.  
Moreover, \eqref{eq:depsilon-limit} proves
\eqref{eq:delta-law-intro}, while
\eqref{eq:eta-definition} and \eqref{eq:range-estimate} give
\begin{equation*}
\|\phi_{d_\varepsilon,\varepsilon}\|_{*,\delta_\varepsilon}
\leq C_\tau\left[
\varepsilon^{\frac{2(2-\alpha)}{N+4-2\alpha}}
+\varepsilon^{\frac{2(2-\alpha)-\tau}{N-4+\alpha}}
+\varepsilon(1+|\log\varepsilon|)
\right].
\end{equation*}
Define
$\widetilde u_\varepsilon(y)
=\delta_\varepsilon^{\frac{N-4+\alpha}{2}}
u_\varepsilon(\delta_\varepsilon y)$
for $y\in\delta_\varepsilon^{-1}\Omega$. By
Proposition~\ref{prop:projection-expansion} and
\eqref{eq:range-estimate},
\begin{equation}\label{eq:global-rescaled-upper}
\sup_{y\in\delta_\varepsilon^{-1}\Omega}
|\widetilde u_\varepsilon(y)-U(y)|
\leq
C\left(
\delta_\varepsilon^{N-4+\alpha}
+\eta_{\delta_\varepsilon,\varepsilon}
\right)
\longrightarrow0.
\end{equation}
In particular, $u_\varepsilon(0)>0$ for small $\varepsilon$.
Since $|u_\varepsilon|\leq C W_{\delta_\varepsilon}$, by
Corollary~\ref{cor:nonlinear-source-energy} and   \eqref{eq:Jprime-c}, with
$c_{d_\varepsilon,\varepsilon}=0$,  we obtain
\begin{equation*}
u_\varepsilon
=
\mathcal G_\alpha\!\left[
|x|^{-\alpha}
(u_\varepsilon)_+^{p_\alpha-1-\varepsilon}
\right]
>0
\quad\text{in }\Omega.
\end{equation*}
Here positivity follows from $u_\varepsilon(0)>0$ and
$G_\alpha(x,y)>0$ for $x\ne y$.
Hence, $u_\varepsilon$ solves \eqref{eq:main};
Thus, by \eqref{eq:Jprime-c}, $u_\varepsilon$ is a positive
weak solution of \eqref{eq:main}.

By \eqref{eq:global-rescaled-upper},
$\widetilde u_\varepsilon\to U$ uniformly on compact subsets
of $\mathbb R^N$. Moreover,
\begin{equation*}
L_\alpha\widetilde u_\varepsilon
=
\delta_\varepsilon^{\frac{(N-4+\alpha)\varepsilon}{2}}
|y|^{-\alpha}
\widetilde u_\varepsilon^{p_\alpha-1-\varepsilon},
\qquad
\delta_\varepsilon^{\frac{(N-4+\alpha)\varepsilon}{2}}
\longrightarrow1.
\end{equation*}
On compact subsets of $\mathbb R^N\setminus\{0\}$,
interior $W^{4,s}$ estimates with $s>N$, followed by
Schauder estimates, yield
\eqref{eq:inner-limit-intro}.

For $K\Subset\Omega\setminus\{0\}$,
\eqref{eq:projection-outer} and
\eqref{eq:range-estimate} imply
\begin{equation*}
\delta_\varepsilon^{-\frac{N-4+\alpha}{2}}
u_\varepsilon
\longrightarrow
MG_\alpha(\cdot,0)
\quad\text{in }C(K).
\end{equation*}
Furthermore,
\begin{equation*}
L_\alpha\left(
\delta_\varepsilon^{-\frac{N-4+\alpha}{2}}u_\varepsilon
\right)
=
\delta_\varepsilon^{
2(2-\alpha)-\frac{(N-4+\alpha)\varepsilon}{2}}
|x|^{-\alpha}
\left(
\delta_\varepsilon^{-\frac{N-4+\alpha}{2}}
u_\varepsilon
\right)^{p_\alpha-1-\varepsilon}.
\end{equation*}
The coefficient on the right tends to zero. Interior
$W^{4,s}$ and Schauder estimates therefore give
\eqref{eq:outer-limit-intro}.

Lemmas~\ref{lem:critical-energy-expansion} and
\ref{lem:correction-energy} yield
$\|u_\varepsilon\|_\alpha^2\to B$.
Testing \eqref{eq:main} with $u_\varepsilon$ gives
\begin{equation*}
\int_\Omega
|x|^{-\alpha}u_\varepsilon^{p_\alpha-\varepsilon}\,dx
=
\|u_\varepsilon\|_\alpha^2
\longrightarrow B.
\end{equation*}
For every fixed
$0<\rho<\operatorname{dist}(0,\partial\Omega)$,
$P_\Omega U_{\delta_\varepsilon}\leq U_{\delta_\varepsilon}$ and
\eqref{eq:range-estimate} imply
$u_\varepsilon\leq C_\rho
\delta_\varepsilon^{\frac{N-4+\alpha}{2}}$
on $\Omega\setminus B_\rho(0)$. Hence
\begin{equation*}
\int_{\Omega\setminus B_\rho(0)}
|x|^{-\alpha}u_\varepsilon^{p_\alpha-\varepsilon}\,dx
\leq
C_\rho\delta_\varepsilon^{
N-\alpha-\frac{(N-4+\alpha)\varepsilon}{2}}
\longrightarrow0.
\end{equation*}
Since
$\int_\Omega |x|^{-\alpha}u_\varepsilon^{p_\alpha-\varepsilon}\,dx
=\|u_\varepsilon\|_\alpha^2\to B$
and
$\int_{\Omega\setminus B_\rho(0)}
|x|^{-\alpha}u_\varepsilon^{p_\alpha-\varepsilon}\,dx\to0$
for every fixed $\rho>0$, we obtain
\eqref{eq:energy-measure-intro}.

Let $x_\varepsilon$ be any maximum point of
$u_\varepsilon$. Since $U$ attains its strict maximum at $0$,
\eqref{eq:global-rescaled-upper} yields
\begin{equation*}
\delta_\varepsilon^{\frac{N-4+\alpha}{2}}
\max_\Omega u_\varepsilon
\longrightarrow U(0),
\qquad
U\!\left(\frac{x_\varepsilon}{\delta_\varepsilon}\right)
\longrightarrow U(0).
\end{equation*}
Thus $\frac{x_\varepsilon}{\delta_\varepsilon}\to0$, and
\eqref{eq:delta-law-intro} yields
\eqref{eq:height-intro}.
\end{proof}

\begin{proof}[\bf{Proof of Theorem~\ref{thm:symmetric-resonance}}]
For any function space $E$, write
\begin{equation*}
E^{\mathcal G}
:=
\{w\in E:w\circ S=w\text{ for every }S\in\mathcal G\}.
\end{equation*}
Since $S\Omega=\Omega$ and $|Sx|=|x|$, we have
\begin{equation*}
\mathcal G_\alpha(f\circ S)
=
(\mathcal G_\alpha f)\circ S,
\qquad S\in\mathcal G.
\end{equation*}
Therefore, $
P_\Omega U_\delta,\ P_\Omega Z_\delta\in X_\delta^{\mathcal G}, 
E_{\delta,\varepsilon}, \chi_\delta
 \in Y_\delta^{\mathcal G}$ and $
N_{\delta,\varepsilon}\bigl(X_\delta^{\mathcal G}\bigr)
\subset Y_\delta^{\mathcal G}.$

By \eqref{eq:symmetry-kernel-condition} and  Proposition~\ref{prop:whole-space-profile-kernel},
\begin{equation*}
\ker_{\left(\mathcal D_\alpha^{2,2}(\mathbb R^N)
\right)^{\mathcal G}}\mathcal L_0
=
\operatorname{span}\{Z_0\}.
\end{equation*}
Fix an open interval $I\Subset(0,\infty)$ containing $d_0$.
Rescaling preserves $\mathcal G$-invariance, and the invariant
kernel is spanned by $Z_0$.
If \eqref{eq:linear-estimate} fails in the invariant spaces,
then, as in the proof of
Proposition~\ref{prop:linear-invertibility}, there exist
invariant solutions of \eqref{eq:projected-linear} with
$\varepsilon_n\to0$,
$\delta_n=d_n\varepsilon_n^{\frac{1}{N-4+\alpha}}$, $d_n\in I$, and
$\|\phi_n\|_{*,\delta_n}=1$ and
$\|h_n\|_{**,\delta_n}\to0$.
By \eqref{eq:multiplier-general-estimate}, $c_n\to0$. After passing to a subsequence,
\begin{equation*}
\begin{aligned}
\delta_n^{\frac{N-4+\alpha}{2}}\phi_n(\delta_n\cdot)
&\longrightarrow aZ_0
&&\text{in }C_{\mathrm{loc}}(\mathbb R^N),\\
0=\lim_{n\to\infty}\Lambda_{\delta_n}(\phi_n)
&=a\int_{\mathbb R^N}|y|^{-\alpha}
U^{p_\alpha-2}Z_0^2\,dy,
\end{aligned}
\end{equation*}
which imply that $a=0$.  
For the invariant sequence, \eqref{eq:inner-zero},
\eqref{eq:outer-zero}, and \eqref{eq:neck-zero}
remain valid. Therefore,
\begin{equation*}
1=\|\phi_n\|_{*,\delta_n}\longrightarrow0,
\end{equation*}
a contradiction.

Hence \eqref{eq:linear-estimate} holds for
$h\in Y_\delta^{\mathcal G}$ and
$\phi\in K_\delta^\perp\cap X_\delta^{\mathcal G}$.
On $X_\delta^{\mathcal G}\times\mathbb R$,
$\mathcal T_{0,\delta}$ is an isomorphism, and
$\mathcal T_{\delta,\varepsilon}-\mathcal T_{0,\delta}$
is compact by Lemma~\ref{lem:green-map}.
Thus \eqref{eq:linear-estimate} and the Fredholm alternative give
a unique invariant solution of \eqref{eq:projected-linear}. From
Proposition~\ref{prop:linear-invertibility}, we get
\eqref{eq:linear-d-derivative} for $h\in Y_\delta^{\mathcal G}$.

We apply the contraction argument in the proof of
Proposition~\ref{prop:range-equation} in the
$\mathcal G$-invariant spaces to obtain
$\phi_{d,\varepsilon}\in K_\delta^\perp\cap X_\delta^{\mathcal G}$.
Lemma~\ref{lem:energy-range-correction} and the arguments of
Proposition~\ref{prop:reduced-expansion} and
Lemma~\ref{lem:multiplier-equivalence} give
\eqref{eq:full-reduced} and \eqref{eq:reduced-derivative-c}
for $d$ near $d_0$.
By \eqref{eq:full-reduced} and \eqref{eq:Psi-second},
for all sufficiently small $\varepsilon>0$, we choose
$d_\varepsilon\to d_0$ such that
$\widetilde J_\varepsilon'(d_\varepsilon)=0$.
Equation~\eqref{eq:reduced-derivative-c} then implies
$c_{d_\varepsilon,\varepsilon}=0$.

Set $
\delta_\varepsilon
=d_\varepsilon\varepsilon^{\frac{1}{N-4+\alpha}}$ and $
u_\varepsilon
=P_\Omega U_{\delta_\varepsilon}
+\phi_{d_\varepsilon,\varepsilon}.$
Then $u_\varepsilon$ is $\mathcal G$-invariant. 
The positivity and asymptotic arguments in the proof of
Theorem~\ref{thm:nonresonant} apply to $u_\varepsilon$.
Thus $u_\varepsilon>0$,
\eqref{eq:delta-law-intro}--\eqref{eq:height-intro} hold, and
$\frac{x_\varepsilon}{\delta_\varepsilon}\to0$
for every maximum point $x_\varepsilon$.
\end{proof}

\section{Nondegeneracy and local uniqueness}\label{sec:nondegeneracy}

In this section, we prove Theorem~\ref{thm:nondeg-local-unique}.
After establishing an energy-to-pointwise estimate, we use
intermediate Green expansions, local Pohozaev identities, and
a neck estimate to rule out nonzero linearized solutions and
normalized differences of solutions satisfying
\eqref{eq:one-bubble-neighborhood-intro}.

\begin{lemma}\label{lem:energy-pointwise-bootstrap}
Let $u_\varepsilon$ solve \eqref{eq:main}. Assume
$\delta=\delta_\varepsilon>0$,
$\delta^{N-4+\alpha}\asymp\varepsilon$ uniformly as
$\varepsilon\downarrow0$, and
$u_\varepsilon\leq C_0W_\delta$ in $\Omega$.
If $v\in\mathcal H_{\alpha,N}(\Omega)$ satisfies
\begin{equation}\label{eq:energy-star-linear}
\langle v,\phi\rangle_\alpha
=
(p_\alpha-1-\varepsilon)
\int_\Omega |x|^{-\alpha}
u_\varepsilon^{p_\alpha-2-\varepsilon}v\phi\,dx
\end{equation}
for every $\phi\in\mathcal H_{\alpha,N}(\Omega)$, then
$v\in X_\delta$ and
\begin{equation}\label{eq:energy-star-estimate}
\|v\|_{*,\delta}\leq C\|v\|_\alpha,
\end{equation}
where $C$ is independent of sufficiently small
$\varepsilon>0$ and of $v$.
\end{lemma}

\begin{proof}
Set
\begin{equation*}
z=-|x|^\alpha\Delta v,
\qquad
v_r(y)=r^{\frac{N-4+\alpha}{2}}v(ry),
\qquad
z_r(y)=r^{\frac{N-\alpha}{2}}z(ry).
\end{equation*}
Write $A_{a,b}=\{y:a<|y|<b\}$. By \eqref{eq:weighted-rellich}  
\begin{equation*}
\int_{r^{-1}\Omega}
\left(
|y|^{\alpha-4}v_r^2
+|y|^\alpha|\Delta v_r|^2
\right)dy
\leq C\|v\|_\alpha^2.
\end{equation*}
If $B_{8r}\Subset\Omega$, we use $x=ry$ in
$z=-|x|^\alpha\Delta v$ and \eqref{eq:energy-star-linear}
to obtain, in $\mathcal D'(A_{\frac{1}{4},8})$,

\begin{equation*}
-\Delta v_r=|y|^{-\alpha}z_r,
\qquad
-\Delta z_r=b_{r,\varepsilon}v_r,
\end{equation*}
where $
b_{r,\varepsilon}(y)
=
(p_\alpha-1-\varepsilon)r^{2(2-\alpha)}
|y|^{-\alpha}
u_\varepsilon(ry)^{p_\alpha-2-\varepsilon}.$
By \eqref{eq:subcritical-potential-form} and  \eqref{eq:W-comparable-U-1} ,
$|b_{r,\varepsilon}|\leq C$ on $A_{\frac{1}{4},8}$.
Since $z_r=-|y|^\alpha\Delta v_r$,
\eqref{eq:weighted-rellich} imply
\begin{equation*}
\|v_r\|_{L^2(A_{\frac{1}{4},8})}
+
\|z_r\|_{L^2(A_{\frac{1}{4},8})}
\leq C\|v\|_\alpha.
\end{equation*}
As $|y|^{-\alpha}+|b_{r,\varepsilon}(y)|\leq C$ on
$A_{\frac{1}{4},8}$, we apply interior $W^{2,s}$ estimates
and Sobolev embeddings successively on nested annuli to obtain
\begin{equation*}
\|v_r\|_{L^\infty(A_{1,2})}
+
\|z_r\|_{L^\infty(A_{1,2})}
\leq C\|v\|_\alpha.
\end{equation*}

We next estimate $v$ across the origin. Set
$\widetilde v=v_\delta$, $\widetilde z=z_\delta$, and
$\alpha_+=\max\{\alpha,0\}$. {
For each fixed $R>0$ and sufficiently small $\varepsilon$,
$B_{2R\delta}(0)\Subset\Omega$. By
\eqref{eq:energy-star-linear} and $z=-|x|^\alpha\Delta v$,
the change of variables $x=\delta y$ gives, in
$\mathcal D'(B_{2R}(0))$,
}
\begin{equation}\label{eq:inner-factorized-bootstrap-system}
-\Delta\widetilde z=a_\varepsilon\widetilde v,
\qquad
-\Delta\widetilde v=|y|^{-\alpha}\widetilde z,
\end{equation}
where
\begin{equation*}
a_\varepsilon(y)
=
(p_\alpha-1-\varepsilon)
\delta^{\frac{(N-4+\alpha)\varepsilon}{2}}
|y|^{-\alpha}
\left[
\delta^{\frac{N-4+\alpha}{2}}
u_\varepsilon(\delta y)
\right]^{p_\alpha-2-\varepsilon},
\qquad
|a_\varepsilon(y)|
\leq C_R|y|^{-\alpha_+}.
\end{equation*}
By scaling and \eqref{eq:weighted-rellich},
\begin{equation*}
\int_{B_{2R}}
\left[
(1+|y|^{-\alpha})\widetilde v^2
+|y|^{-\alpha}\widetilde z^2
\right]dy
\leq C_R\|v\|_\alpha^2.
\end{equation*}
Choose $\chi\in C_c^\infty(B_{2R})$ equal to $1$ on
$B_{\frac{3R}{2}}$, and let $\xi_t$ vanish on $B_t$ and equal $1$
outside $B_{2t}$, with $|\nabla\xi_t|\leq Ct^{-1}$.
By \eqref{eq:weighted-rellich},
\begin{equation*}
\int_{B_{2R}}
\chi^2\widetilde v^2|\nabla\xi_t|^2\,dy
\leq
Ct^{-2}\int_{B_{2t}\setminus B_t}\widetilde v^2\,dy
\leq Ct^{2-\alpha}\|v\|_\alpha^2
\longrightarrow0.
\end{equation*}
Testing the second equation of
\eqref{eq:inner-factorized-bootstrap-system} with
$\chi^2\xi_t^2\widetilde v$, applying Cauchy--Schwarz and
Young's inequalities, and then letting $t\downarrow0$ yields
\begin{equation}\label{eq:inner-caccioppoli}
\|\widetilde v\|_{H^1(B_{\frac{3R}{2}})}
+
\bigl\||y|^{-\frac{\alpha}{2}}\widetilde z
\bigr\|_{L^2(B_{\frac{3R}{2}})}
\leq C_R\|v\|_\alpha.
\end{equation}
Set $r_0=\frac{2N}{N-2}$. By \eqref{eq:inner-caccioppoli},
the Sobolev embedding and Cauchy--Schwarz inequality give
\begin{equation*}
\|\widetilde v\|_{L^{r_0}(B_{\frac{3R}{2}})}
+
\|\widetilde z\|_{L^1(B_{\frac{3R}{2}})}
\leq C_R\|v\|_\alpha.
\end{equation*}
Fix $0<\eta<\frac{2-\alpha_+}{8N}$ and define
$r_{j+1}$ recursively by
\begin{equation*}
\frac1{r_{j+1}}
=
\max\left\{
\frac1{r_j}
-\frac{4-2\alpha_+}{N}+4\eta,\,
\frac{2-\alpha_+}{2N}
\right\}.
\end{equation*}
We iterate on nested concentric balls from
$B_{\frac{3R}{2}}(0)$ to $B_R(0)$.
If $\widetilde v\in L^{r_j}$ on the current ball, then
$|a_\varepsilon(y)|\leq C_R|y|^{-\alpha_+}$ and
H\"older's inequality imply
$a_\varepsilon\widetilde v\in L^{s_j}$ there, where
\begin{equation*}
\frac1{s_j}
=
\frac1{r_j}+\frac{\alpha_+}{N}+\eta.
\end{equation*}
From $-\Delta\widetilde z=a_\varepsilon\widetilde v$,
interior $W^{2,s_j}$ estimates, Sobolev embedding, and
H\"older's inequality imply, on a smaller concentric ball,
$|y|^{-\alpha}\widetilde z\in L^{\ell_j}$, where
\begin{equation*}
\frac1{\ell_j}
=
\max\left\{\frac1{s_j}-\frac2N,0\right\}
+\frac{\alpha_+}{N}+2\eta.
\end{equation*}
{Applying interior $W^{2,\ell_j}$ estimates to $-\Delta\widetilde v=|y|^{-\alpha}\widetilde z$ and Sobolev embedding, we obtain}
$\widetilde v\in L^{r_{j+1}}$, with norm bounded by
$C_{R,j}\|v\|_\alpha$. {Since}
$\frac{4-2\alpha_+}{N}-4\eta>0$, finitely many steps give
\begin{equation*}
\frac1{r_J}=\frac{2-\alpha_+}{2N},
\qquad
\frac1{s_J}
=
\frac{2+\alpha_+}{2N}+\eta
<\frac2N.
\end{equation*}
Thus $s_J>\frac{N}{2}$, and the interior $W^{2,s_J}$ estimate gives
$\widetilde z\in L^\infty$ on a smaller ball.
Choose $t>\frac{N}{2}$ with $\alpha_+t<N$. Applying the
$W^{2,t}$ estimate to the second equation in
\eqref{eq:inner-factorized-bootstrap-system}, we obtain
\begin{equation}\label{eq:inner-Linfty-bootstrap}
\|\widetilde v\|_{L^\infty(B_R)}
+
\|\widetilde z\|_{L^\infty(B_R)}
\leq C_R\|v\|_\alpha.
\end{equation}
{Since $\widetilde z\in L^\infty(B_R)$ and $\alpha_+t<N$, interior $W^{2,t}$ estimates for $-\Delta\widetilde v=|y|^{-\alpha}\widetilde z$ and the Sobolev--Morrey embedding give $\widetilde v\in W^{2,t}_{\mathrm{loc}}(B_R)\hookrightarrow C_{\mathrm{loc}}(B_R)$.}
Since $\operatorname{dist}(0,\partial\Omega)>0$ and
$u_\varepsilon\leq C_0W_\delta$, for every
$0<\rho<\operatorname{dist}(0,\partial\Omega)$,
\begin{equation*}
|x|^{\pm\alpha},\quad
|x|^{-\alpha}u_\varepsilon^{p_\alpha-2-\varepsilon}
\in L^\infty(\Omega\setminus B_\rho(0)).
\end{equation*}
With $z=-|x|^\alpha\Delta v$, \eqref{eq:energy-star-linear} gives
\begin{equation}\label{eq:boundary-bootstrap-system}
-\Delta v=|x|^{-\alpha}z,\qquad
-\Delta z=(p_\alpha-1-\varepsilon)|x|^{-\alpha}
u_\varepsilon^{p_\alpha-2-\varepsilon}v
\quad\text{in }\Omega\setminus\overline{B_\rho(0)}.
\end{equation}
By boundary elliptic regularity for
\eqref{eq:boundary-bootstrap-system} and
\eqref{eq:H1-control}, we obtain
$v\in C(\overline\Omega)$ and $v|_{\partial\Omega}=0$.

Suppose that \eqref{eq:energy-star-estimate} fails.
Then there exist $\varepsilon_n\to0$,
$\delta_n^{N-4+\alpha}\asymp\varepsilon_n$,
and solutions $v_n$ such that
\begin{equation}\label{eq:bootstrap-contradiction-normalization}
\|v_n\|_{*,\delta_n}=1,
\qquad
\|v_n\|_\alpha\longrightarrow0.
\end{equation}
For each fixed $R>0$, \eqref{eq:inner-Linfty-bootstrap}
implies
\begin{equation}\label{eq:bootstrap-inner-decay}
\sup_{|x|\leq R\delta_n}
\frac{|v_n(x)|}{W_{\delta_n}(x)}
\longrightarrow0.
\end{equation}
Set $
F_n
=
(p_\alpha-1-\varepsilon_n)|x|^{-\alpha}
u_{\varepsilon_n}^{p_\alpha-2-\varepsilon_n}v_n.$ By  \eqref{eq:bootstrap-inner-decay}
and Lemma~\ref{lem:scaled-source-tightness},
\begin{equation*}
\delta_n^{-\frac{N-4+\alpha}{2}}
\int_\Omega |F_n|\,dx
\longrightarrow0.
\end{equation*}
Fix $\tau$ satisfying \eqref{eq:tau-choice}.
For every fixed sufficiently small $\rho>0$,
\eqref{eq:Udelta} and $u_{\varepsilon_n}\leq C_0W_{\delta_n}$ yield
\begin{equation*}
\bigl\|\mathbf1_{\Omega\setminus B_\rho}F_n
\bigr\|_{**,\delta_n}
\leq
C_\rho\delta_n^{2(2-\alpha)-\tau}
\longrightarrow0.
\end{equation*}
Using $v_n=\mathcal G_\alpha F_n$ and
Lemma~\ref{lem:green-map}, we obtain
\begin{equation}\label{eq:bootstrap-outer-decay}
\sup_{\Omega\setminus B_{2\rho}}
\frac{|v_n|}{W_{\delta_n}}
\leq
C_\rho\delta_n^{-\frac{N-4+\alpha}{2}}
\int_{B_\rho}|F_n|\,dx
+
C\bigl\|\mathbf1_{\Omega\setminus B_\rho}F_n
\bigr\|_{**,\delta_n}
\longrightarrow0.
\end{equation}
Choose $\rho_0>0$ with $B_{4\rho_0}\Subset\Omega$.
For $\delta_n<|x|<2\rho_0$, we have
\begin{equation*}
(p_\alpha-1-\varepsilon_n)|x|^{-\alpha}
u_{\varepsilon_n}^{p_\alpha-2-\varepsilon_n}
\leq
C|x|^{\alpha-4}
\left(\frac{\delta_n}{|x|}\right)^{
2(2-\alpha)-\tau}.
\end{equation*}
{
We apply Lemma~\ref{lem:neck-blowup} with
$h_n=0$ and $\nu=2(2-\alpha)-\tau>0$ to obtain
\begin{equation}\label{eq:bootstrap-neck-decay}
\lim_{\rho\downarrow0}\lim_{R\to\infty}
\limsup_{n\to\infty}
\sup_{4R\delta_n<|x|<\frac{\rho}{4}}
\frac{|v_n(x)|}{W_{\delta_n}(x)}
=0.
\end{equation}
Combining \eqref{eq:bootstrap-inner-decay},
\eqref{eq:bootstrap-outer-decay}, and
\eqref{eq:bootstrap-neck-decay}, we obtain
$\|v_n\|_{*,\delta_n}\to0$, contrary to
\eqref{eq:bootstrap-contradiction-normalization}.
}
\end{proof}

{
For the local Pohozaev identities, let
$D\Subset\Omega\setminus\{0\}$ be a smooth domain and
$u,v\in C^4(\overline D)$.
Integrating by parts twice, we obtain
}
\begin{equation}\label{eq:bilinear-green}
\int_D\bigl(uL_\alpha v-vL_\alpha u\bigr)\,dx
=
\int_{\partial D}\mathcal B_\alpha(u,v)\,dS,
\end{equation}
where
\begin{equation}\label{eq:boundary-bilinear-form}
\mathcal B_\alpha(u,v)
:=
u\partial_\nu(|x|^\alpha\Delta v)
-|x|^\alpha\Delta v\,\partial_\nu u-v\partial_\nu(|x|^\alpha\Delta u)
+|x|^\alpha\Delta u\,\partial_\nu v,
\end{equation}
and $\nu$ is the outward unit normal to $\partial D$.

Define
\begin{equation*}
\mathcal Z f:=x\cdot\nabla f+\frac{N-4+\alpha}{2}f.
\end{equation*}
If $w=-|x|^\alpha\Delta u$, then
\begin{equation}\label{eq:factorized-scale-field}
-|x|^\alpha\Delta(\mathcal Z u)
=x\cdot\nabla w+\frac{N-\alpha}{2}w.
\end{equation}
\begin{lemma}
\label{lem:pohozaev-identities}
Let $\mathcal O\Subset\Omega$ be open with
$\overline{B_r(0)}\subset\mathcal O$.
Assume $p_\alpha-\varepsilon>2$ and that
$u,w\in L^\infty_{\mathrm{loc}}(\mathcal O)$ satisfy
$u>0$ in $\mathcal O$ and
\begin{equation}\label{eq:local-subequation}
-\Delta w=|x|^{-\alpha}u^{p_\alpha-1-\varepsilon},
\qquad
-\Delta u=|x|^{-\alpha}w
\quad\text{in }\mathcal D'(\mathcal O).
\end{equation}
Then the following identities hold.

\begin{enumerate}[label=\textup{(\roman*)}]
\item In $B_r\setminus\{0\}$,
\begin{equation}\label{eq:commutator}
L_\alpha\mathcal Z u
-(p_\alpha-1-\varepsilon)|x|^{-\alpha}
u^{p_\alpha-2-\varepsilon}\mathcal Z u
=
\frac{(N-4+\alpha)\varepsilon}{2}
|x|^{-\alpha}u^{p_\alpha-1-\varepsilon}.
\end{equation}
Moreover,
\begin{equation}\label{eq:local-Pohozaev}
\begin{aligned}
\int_{\partial B_r}
\mathcal B_\alpha(u,\mathcal Z u)\,dS
&=
\frac{(N-4+\alpha)\varepsilon}{p_\alpha-\varepsilon}
\int_{B_r}|x|^{-\alpha}u^{p_\alpha-\varepsilon}\,dx\\
&\quad+
\frac{p_\alpha-2-\varepsilon}{p_\alpha-\varepsilon}
r^{1-\alpha}
\int_{\partial B_r}u^{p_\alpha-\varepsilon}\,dS.
\end{aligned}
\end{equation}

\item If $(v,\omega)\in L^\infty_{\mathrm{loc}}(\mathcal O)^2$
satisfies
\begin{equation}\label{eq:local-linearized}
-\Delta\omega
=(p_\alpha-1-\varepsilon)|x|^{-\alpha}
u^{p_\alpha-2-\varepsilon}v,
\qquad
-\Delta v=|x|^{-\alpha}\omega
\quad\text{in }\mathcal D'(\mathcal O),
\end{equation}
then
\begin{equation}\label{eq:linearized-Pohozaev}
\begin{aligned}
\int_{\partial B_r}
\bigl[
\mathcal B_\alpha(v,\mathcal Z u)
+\mathcal B_\alpha(u,\mathcal Z v)
\bigr]\,dS
&=
(N-4+\alpha)\varepsilon
\int_{B_r}|x|^{-\alpha}
u^{p_\alpha-1-\varepsilon}v\,dx\\
&\quad+
(p_\alpha-2-\varepsilon)r^{1-\alpha}
\int_{\partial B_r}
u^{p_\alpha-1-\varepsilon}v\,dS.
\end{aligned}
\end{equation}
\end{enumerate}
\end{lemma}

\begin{proof}
By \eqref{eq:local-subequation} and
\eqref{eq:local-linearized}, interior elliptic regularity implies
$u,w,v,\omega\in C^\infty(\mathcal O\setminus\{0\})$.
For $0<\eta<\min\{\frac{r}{8},1\}$ and
$f\in\{u,w,v,\omega\}$, we set $f_\eta(y)=f(\eta y)$ and have
\begin{equation*}
\sum_{f\in\{u,w,v,\omega\}}
|\Delta_y f_\eta(y)|
\leq C\eta^{2-\alpha}|y|^{-\alpha},
\qquad \frac14<|y|<4.
\end{equation*}
Since $\alpha<2$ and $p_\alpha-\varepsilon>2$, we apply
interior $W^{2,t}$ estimates with $t>N$,
Sobolev--Morrey embedding, and Schauder estimates to obtain,
for some $\gamma>0$,
\begin{equation*}
\sup_{0<\eta<\min\{\frac{r}{8},1\}}
\sum_{f\in\{u,w,v,\omega\}}
\|f_\eta\|_{C^{2,\gamma}(\{\frac{1}{2}<|y|<2\})}
<\infty.
\end{equation*}
As $\nabla_y f_\eta(y)=\eta\nabla f(\eta y)$ and
$D_y^2f_\eta(y)=\eta^2D^2f(\eta y)$,
\begin{equation*}
\sup_{|x|=\eta}
\sum_{f\in\{u,w,v,\omega\}}
\bigl(|f|+\eta|\nabla f|+\eta^2|D^2f|\bigr)
\leq C.
\end{equation*}
By \eqref{eq:factorized-scale-field} and \eqref{eq:boundary-bilinear-form}, 
\begingroup\small
\begin{equation}\label{eq:inner-flux-zero}
\begin{aligned}
&\left|
\int_{\partial B_\eta}
\mathcal B_\alpha(u,\mathcal Z u)\,dS
\right|+
\left|
\int_{\partial B_\eta}
\bigl[
\mathcal B_\alpha(v,\mathcal Z u)
+\mathcal B_\alpha(u,\mathcal Z v)
\bigr]\,dS
\right|
\leq C\eta^{N-2}\longrightarrow0.
\end{aligned}
\end{equation}
\endgroup
Moreover,
\begin{equation*}
\eta^{1-\alpha}
\int_{\partial B_\eta}
\bigl(u^{p_\alpha-\varepsilon}
+u^{p_\alpha-1-\varepsilon}|v|\bigr)\,dS
\leq C\eta^{N-\alpha}\longrightarrow0.
\end{equation*}
For smooth $f$ away from $0$, we have
{
\begin{equation}\label{eq:operator-commutator}
L_\alpha(x\cdot\nabla f)
=
x\cdot\nabla(L_\alpha f)+(4-\alpha)L_\alpha f.
\end{equation}
}
Using \eqref{eq:local-subequation} and
$(N-4+\alpha)(p_\alpha-2)=4(2-\alpha)$, we obtain
\eqref{eq:commutator}.

Set $D_\eta=B_r\setminus\overline{B_\eta}$. Applying
\eqref{eq:bilinear-green} to $(u,\mathcal Z u)$ on $D_\eta$  yields
\begin{equation*}
\begin{aligned}
&\int_{\partial B_r}
\mathcal B_\alpha(u,\mathcal Z u)\,dS
-
\int_{\partial B_\eta}
\mathcal B_\alpha(u,\mathcal Z u)\,dS\\
&\quad=
(p_\alpha-2-\varepsilon)
\int_{D_\eta}|x|^{-\alpha}
u^{p_\alpha-1-\varepsilon}\mathcal Z u\,dx
+
\frac{(N-4+\alpha)\varepsilon}{2}
\int_{D_\eta}|x|^{-\alpha}u^{p_\alpha-\varepsilon}\,dx.
\end{aligned}
\end{equation*}
Since
$\frac{(N-4+\alpha)(p_\alpha-\varepsilon)}{2}
=N-\alpha-\frac{(N-4+\alpha)\varepsilon}{2}$, we have
\begin{equation*}
\begin{aligned}
\int_{D_\eta}|x|^{-\alpha}
u^{p_\alpha-1-\varepsilon}\mathcal Z u\,dx
&=
\frac{r^{1-\alpha}}{p_\alpha-\varepsilon}
\int_{\partial B_r}u^{p_\alpha-\varepsilon}\,dS
-
\frac{\eta^{1-\alpha}}{p_\alpha-\varepsilon}
\int_{\partial B_\eta}u^{p_\alpha-\varepsilon}\,dS\\
&\quad-
\frac{(N-4+\alpha)\varepsilon}{2(p_\alpha-\varepsilon)}
\int_{D_\eta}|x|^{-\alpha}u^{p_\alpha-\varepsilon}\,dx.
\end{aligned}
\end{equation*}
Substitution followed by $\eta\downarrow0$, using
\eqref{eq:inner-flux-zero}, proves
\eqref{eq:local-Pohozaev}.

{
By \eqref{eq:operator-commutator},
\eqref{eq:local-subequation}, and
\eqref{eq:local-linearized},
}
\begin{equation*}
\begin{aligned}
&vL_\alpha(\mathcal Z u)
-\mathcal Z u\,L_\alpha v
+uL_\alpha(\mathcal Z v)
-\mathcal Z v\,L_\alpha u\\
&\quad=
(p_\alpha-2-\varepsilon)|x|^{-\alpha}
\left[
x\cdot\nabla\bigl(u^{p_\alpha-1-\varepsilon}v\bigr)
+\frac{(N-4+\alpha)(p_\alpha-\varepsilon)}{2}
u^{p_\alpha-1-\varepsilon}v
\right]\\
&\qquad+
\frac{(N-4+\alpha)\varepsilon(p_\alpha-\varepsilon)}{2}
|x|^{-\alpha}u^{p_\alpha-1-\varepsilon}v.
\end{aligned}
\end{equation*}
Applying \eqref{eq:bilinear-green} to
$(v,\mathcal Z u)$ and $(u,\mathcal Z v)$ on $D_\eta$
and using the divergence theorem, we obtain
\begin{equation*}
\begin{aligned}
\int_{\partial D_\eta}
\bigl[\mathcal B_\alpha(v,\mathcal Z u)
+\mathcal B_\alpha(u,\mathcal Z v)\bigr]\,dS
&=(N-4+\alpha)\varepsilon
\int_{D_\eta}|x|^{-\alpha}u^{p_\alpha-1-\varepsilon}v\,dx\\
&\quad+(p_\alpha-2-\varepsilon)
\int_{\partial D_\eta}|x|^{-\alpha}(x\cdot\nu)
u^{p_\alpha-1-\varepsilon}v\,dS.
\end{aligned}
\end{equation*}
Hence, by \eqref{eq:inner-flux-zero} and
$\eta^{1-\alpha}\int_{\partial B_\eta}
u^{p_\alpha-1-\varepsilon}|v|\,dS=O(\eta^{N-\alpha})$,
letting $\eta\downarrow0$ proves
\eqref{eq:linearized-Pohozaev}.
\end{proof}

To apply \eqref{eq:local-Pohozaev} and
\eqref{eq:linearized-Pohozaev} on shrinking spheres, we first
estimate $u_\varepsilon$ and its derivatives there. Fix
$\beta_0$ such that
\begin{equation}\label{eq:beta-zero-choice}
0<\beta_0<\min\{1,2-\alpha\}.
\end{equation}

\begin{lemma}\label{lem:intermediate-expansion}
Set $ \theta_0:=\frac12\min\big\{
1,\,
\frac{\beta_0}{N-4+\alpha+\beta_0},\,
\frac{2-\alpha}{N-2},\,
\frac{2(2-\alpha)}{N+4-2\alpha},\,
\frac{2(2-\alpha)-\tau}{N-\alpha-\tau}
\big\}$. Let $ u_\varepsilon=P_\Omega U_{\delta_\varepsilon}+\phi_\varepsilon$
solve \eqref{eq:main}, with
$\delta_\varepsilon^{N-4+\alpha}\asymp\varepsilon$ and
$\|\phi_\varepsilon\|_{*,\delta_\varepsilon}
\leq C\eta_{\delta_\varepsilon,\varepsilon}$.
Fix $0<\theta<\theta_0$ and write
$r_\varepsilon:=\delta_\varepsilon^\theta$.
Then, as $\varepsilon\downarrow0$, uniformly for
$x\in\partial B_{r_\varepsilon}$,
\begin{align}
u_\varepsilon(x)
&=M\delta_\varepsilon^{\frac{N-4+\alpha}{2}}
\left(\kappa_{N,\alpha}|x|^{-(N-4+\alpha)}
-R_\alpha(0)\right)
+o\left(\delta_\varepsilon^{\frac{N-4+\alpha}{2}}\right),
\label{eq:intermediate-u-zero}\\
\nabla^j u_\varepsilon(x)
&=M\kappa_{N,\alpha}
\delta_\varepsilon^{\frac{N-4+\alpha}{2}}
\nabla^j\bigl(|x|^{-(N-4+\alpha)}\bigr)
+o\left(\delta_\varepsilon^{\frac{N-4+\alpha}{2}}
r_\varepsilon^{-j}\right),
\qquad j=1,2,3.
\label{eq:intermediate-u-derivatives}
\end{align}
\end{lemma}
\begin{proof}
Set $\delta=\delta_\varepsilon$ and choose $r_0\in(0,1)$ with
$B_{4r_0}\Subset\Omega$. By Lemma~\ref{lem:tail-mass},
\eqref{eq:projection-expansion}, \eqref{eq:Rdelta-uniform},
and interior elliptic estimates for
\eqref{eq:R-S-factorized-system}, we obtain, for
$2\delta<|x|<r_0$ and $0\leq j\leq3$,
\begin{equation}\label{eq:intermediate-projection-proof}
\nabla^jP_\Omega U_\delta(x)
=M\delta^{\frac{N-4+\alpha}{2}}\nabla^jG_\alpha(x,0)
+O\left(\delta^{\frac{N-\alpha}{2}}|x|^{-(N-2)-j}\right).
\end{equation}
By Proposition~\ref{prop:green-two-scale} and
\eqref{eq:beta-zero-choice},
\begin{equation}\label{eq:intermediate-H-expansion}
|\nabla^j(H_\alpha(x,0)-R_\alpha(0))|
\leq C|x|^{\beta_0-j},
\qquad 0<|x|<r_0,\quad 0\leq j\leq3.
\end{equation}
Since $u_\varepsilon\leq CU_\delta$ and
$U_\delta^{-\varepsilon}\leq C$, the mean-value theorem and
\eqref{eq:residual-starstar} imply
$|L_\alpha\phi_\varepsilon|\leq C\eta_{\delta,\varepsilon}Q_\delta$.
Moreover, \eqref{eq:Wdelta} and \eqref{eq:Qdelta} imply
\begin{equation*}
\sup_{\frac t2<|x|<2t}(W_\delta+t^{4-\alpha}Q_\delta)
\leq C\delta^{\frac{N-4+\alpha}{2}}t^{-(N-4+\alpha)},
\qquad 2\delta<t<r_0.
\end{equation*}
Therefore, applying interior $W^{4,p}$ estimates with $p>N$, we have
\begin{equation}\label{eq:intermediate-correction-proof}
|\nabla^j\phi_\varepsilon(x)|
\leq C\eta_{\delta,\varepsilon}\delta^{\frac{N-4+\alpha}{2}}
|x|^{-(N-4+\alpha)-j},
\qquad 2\delta<|x|<r_0,\quad 0\leq j\leq3.
\end{equation}
For $r=r_\varepsilon=\delta^\theta$,
\eqref{eq:eta-definition}, $\varepsilon\asymp\delta^{N-4+\alpha}$,
and $0<\theta<\theta_0$ imply
\begin{equation*}
\delta^{2-\alpha}r^{-(N-2)}+r^{\beta_0}
+\eta_{\delta,\varepsilon}r^{-(N-4+\alpha)}
\longrightarrow0.
\end{equation*}
Combining \eqref{eq:intermediate-projection-proof},
\eqref{eq:intermediate-H-expansion}, and
\eqref{eq:intermediate-correction-proof},
\begin{equation*}
\begin{aligned}
\sup_{|x|=r}\left|\nabla^j\left[u_\varepsilon
-M\delta^{\frac{N-4+\alpha}{2}}
\bigl(\kappa_{N,\alpha}|x|^{-(N-4+\alpha)}-R_\alpha(0)\bigr)
\right]\right|=o\left(\delta^{\frac{N-4+\alpha}{2}}r^{-j}\right),
\qquad 0\leq j\leq3.
\end{aligned}
\end{equation*}
This proves \eqref{eq:intermediate-u-zero} and
\eqref{eq:intermediate-u-derivatives}.
\end{proof}

\begin{lemma}\label{lem:intermediate-green-source}
Let $\delta_n,\varepsilon_n\to0^+$ with
$\varepsilon_n|\log\delta_n|\to0$, and let measurable
$f_n:\Omega\to\mathbb R$ satisfy
\begin{equation}\label{eq:intermediate-source-bound}
|f_n(x)|\leq C|x|^{-\alpha}
U_{\delta_n}(x)^{p_\alpha-2-\varepsilon_n}W_{\delta_n}(x)
\quad\text{a.e. in }\Omega,
\end{equation}
where $C$ is independent of $n$.
Fix $0<\theta<\theta_0$, with $\theta_0$ as in
Lemma~\ref{lem:intermediate-expansion}, and define
\begin{equation*}
\mathfrak m_n:=
\delta_n^{-\frac{N-4+\alpha}{2}}\int_\Omega f_n(x)\,dx,
\qquad r_n:=\delta_n^\theta.
\end{equation*}
Then $\sup_n|\mathfrak m_n|<\infty$ and, for $j=0,1,2,3$,
\begin{equation}\label{eq:intermediate-green-remainder}
\sup_{|x|=r_n}
\left|\nabla_x^j\left[
(\mathcal G_\alpha f_n)(x)
-\mathfrak m_n\delta_n^{\frac{N-4+\alpha}{2}}G_\alpha(x,0)
\right]\right|
=o\left(\delta_n^{\frac{N-4+\alpha}{2}}r_n^{-j}\right).
\end{equation}
\end{lemma}

\begin{proof}
By \eqref{eq:intermediate-source-bound},
\eqref{eq:W-comparable-U-1}, and
$U_{\delta_n}^{-\varepsilon_n}\leq C$, we infer that
$|f_n|\leq C|x|^{-\alpha}U_{\delta_n}^{p_\alpha-1}$.
Using $x=\delta_n z$ and \eqref{eq:Udelta}, we obtain,
for $\gamma=0,\beta_0$,
\begin{equation}\label{eq:intermediate-source-moments}
\begin{aligned}
\int_\Omega |x|^\gamma|f_n(x)|\,dx
&\leq C\delta_n^{\frac{N-4+\alpha}{2}+\gamma}
\int_{\mathbb R^N}|z|^{\gamma-\alpha}U^{p_\alpha-1}\,dz\\
&\leq C\delta_n^{\frac{N-4+\alpha}{2}+\gamma}
\left[
\int_0^1 t^{N-1+\gamma-\alpha}\,dt
+\int_1^\infty t^{-1-2(2-\alpha)+\gamma}\,dt
\right]\\
&\leq C\delta_n^{\frac{N-4+\alpha}{2}+\gamma}.
\end{aligned}
\end{equation}
In particular, $\sup_n|\mathfrak m_n|<\infty$.
For $|y|\geq\delta_n$, \eqref{eq:Udelta} also implies
\begin{equation}\label{eq:intermediate-source-tail-pointwise}
|f_n(y)|\leq
C\delta_n^{\frac{N-4+\alpha}{2}+2(2-\alpha)-\tau}
|y|^{-N-2(2-\alpha)+\tau}.
\end{equation}
By \eqref{eq:weighted-green-definition} and
$g(x,y)\leq C|x-y|^{2-N}$,
\begin{equation}\label{eq:intermediate-green-upper-bound}
0\leq G_\alpha(x,y)\leq C\int_{\mathbb R^N}
|x-z|^{2-N}|z|^{-\alpha}|z-y|^{2-N}\,dz<\infty,
\qquad x\ne y.
\end{equation}
Choose $r_0>0$ with $B_{4r_0}\Subset\Omega$.
For $0<r=|x|<r_0$ and $0\leq j\leq3$,
interior elliptic estimates in $x$ imply
\begin{equation*}
r^{N-4+\alpha+j}
\|\nabla_x^jG_\alpha(x,r\,\cdot)\|_{L^\infty(B_{\frac34})}
+r^{N-2+j}
\|\nabla_x^jg(r\,\cdot,x)\|_{L^\infty(B_{\frac34})}
\leq C,
\end{equation*}
and
\begin{equation*}
-\Delta_z\left[r^{N-4+\alpha+j}\nabla_x^jG_\alpha(x,rz)\right]
=|z|^{-\alpha}r^{N-2+j}\nabla_x^jg(rz,x).
\end{equation*}
Choose $s>1$ with
$\max\{\alpha,0\}<{\frac{N}{s}}<2-\beta_0$.
Interior $W^{2,s}$ estimates and Sobolev--Morrey embedding imply
\begin{equation}\label{eq:green-core-difference}
|\nabla_x^j[G_\alpha(x,y)-G_\alpha(x,0)]|
\leq C|y|^{\beta_0}|x|^{-(N-4+\alpha)-j-\beta_0},
\quad 2|y|<|x|<r_0.
\end{equation}
By \eqref{eq:intermediate-green-upper-bound} and
$-\Delta_xG_\alpha(x,y)=|x|^{-\alpha}g(x,y)$,
interior elliptic estimates also imply
\begin{align}
|\nabla_x^jG_\alpha(x,y)|
&\leq C|x|^{-\alpha}|x-y|^{4-N-j},
\quad \frac{|x|}{2}<|y|<2|x|,\quad x\ne y,
\label{eq:green-local-diagonal}\\
|\nabla_x^j[G_\alpha(x,y)-G_\alpha(x,0)]|
&\leq C|x|^{-(N-4+\alpha)-j},
\quad 2|x|<|y|,\quad |x|<r_0.
\label{eq:green-far-source}
\end{align}
Since $\int_0^{3r}t^{3-j}\,dt={\frac{(3r)^{4-j}}{4-j}}<\infty$,
we use \eqref{eq:intermediate-source-moments},
\eqref{eq:intermediate-source-tail-pointwise}, and
\eqref{eq:green-core-difference}--\eqref{eq:green-far-source}
to integrate over $B_{{\frac{r_n}{2}}}$,
$B_{2r_n}\setminus B_{{\frac{r_n}{2}}}$, and
$\Omega\setminus B_{2r_n}$, obtaining
\begin{equation}\label{eq:intermediate-green-error-bound}
\begin{aligned}
&\sup_{|x|=r_n}\left|\int_\Omega
\nabla_x^j[G_\alpha(x,y)-G_\alpha(x,0)]f_n(y)\,dy\right|\\
&\quad\leq C\delta_n^{\frac{N-4+\alpha}{2}}r_n^{-j}
\left[\delta_n^{\beta_0}r_n^{-(N-4+\alpha)-\beta_0}
+\delta_n^{2(2-\alpha)-\tau}r_n^{-(N-\alpha)+\tau}\right].
\end{aligned}
\end{equation}
For $r_n=\delta_n^\theta$ and $0<\theta<\theta_0$, we have
\begin{equation*}
\delta_n^{\beta_0}r_n^{-(N-4+\alpha)-\beta_0}
=\delta_n^{\beta_0-\theta(N-4+\alpha+\beta_0)}
\longrightarrow0,   
\end{equation*}
and
\begin{equation*}
\delta_n^{2(2-\alpha)-\tau}r_n^{-(N-\alpha)+\tau}
=\delta_n^{2(2-\alpha)-\tau-\theta(N-\alpha-\tau)}
\longrightarrow0.  
\end{equation*}
Hence \eqref{eq:intermediate-green-remainder} follows.
\end{proof}

For the sequences in the following lemma, define
\begin{equation}\label{eq:linear-source-mass-definition}
\begin{aligned}
\widetilde v_n(y)
&:=\delta_n^{\frac{N-4+\alpha}{2}}v_n(\delta_n y),
\qquad y\in\delta_n^{-1}\Omega,\\
F_n(x)
&:=(p_\alpha-1-\varepsilon_n)|x|^{-\alpha}
u_n^{p_\alpha-2-\varepsilon_n}v_n,\\
\mathfrak m_n
&:=\delta_n^{-\frac{N-4+\alpha}{2}}\int_\Omega F_n(x)\,dx.
\end{aligned}
\end{equation}

\begin{lemma}\label{lem:linearized-outer}
Assume \eqref{eq:nonresonant} holds.
Let $u_n>0$, $\delta_n>0$, and $\phi_n\in X_{\delta_n}$
satisfy the assumptions of Lemma~\ref{lem:intermediate-expansion}
with $\varepsilon=\varepsilon_n\to0^+$.
Suppose that $v_n\in X_{\delta_n}\cap\mathcal H_{\alpha,N}(\Omega)$
solves \eqref{eq:bounded-linearized-intro} with
$(\varepsilon,u_\varepsilon)=(\varepsilon_n,u_n)$ and
$\|v_n\|_{*,\delta_n}\leq1$. Then, after passing to a subsequence, there exists $a\in\mathbb R$
such that
\begin{align}
\widetilde v_n
&\longrightarrow aZ_0
\quad\text{in }C_{\mathrm{loc}}^4(\mathbb R^N\setminus\{0\}),
\label{eq:kernel-inner-limit}\\
\mathfrak m_n
&\longrightarrow-\frac{a(N-4+\alpha)M}{2}.
\label{eq:linear-source-mass-limit}
\end{align}
Moreover, for each fixed $0<\theta<\theta_0$ and
$r_n:=\delta_n^\theta$, we have, uniformly on $\partial B_{r_n}$,
\begin{align}
v_n(x)
&=\mathfrak m_n\delta_n^{\frac{N-4+\alpha}{2}}
\bigl(\kappa_{N,\alpha}|x|^{-(N-4+\alpha)}-R_\alpha(0)\bigr)
+o\bigl(\delta_n^{\frac{N-4+\alpha}{2}}\bigr),
\label{eq:kernel-outer-expansion}\\
\nabla^jv_n(x)
&=\mathfrak m_n\kappa_{N,\alpha}
\delta_n^{\frac{N-4+\alpha}{2}}
\nabla^j\bigl(|x|^{-(N-4+\alpha)}\bigr)
+o\bigl(\delta_n^{\frac{N-4+\alpha}{2}}r_n^{-j}\bigr),
\quad j=1,2,3.
\label{eq:kernel-outer-derivatives}
\end{align}
\end{lemma}

\begin{proof}
By the hypotheses and \eqref{eq:V-W-comparison}, we have
$0<u_n\leq CU_{\delta_n}$, $|v_n|\leq W_{\delta_n}$, and
\begin{equation*}
|\widetilde v_n(y)|
\leq U(y)+\delta_n^{N-4+\alpha}\leq CU(y),
\qquad y\in\delta_n^{-1}\Omega.
\end{equation*}
Since $\delta_n^{N-4+\alpha}\asymp\varepsilon_n$, one has
\begin{equation*}
\varepsilon_n|\log\delta_n|\to0,
\qquad
\delta_n^{\frac{(N-4+\alpha)\varepsilon_n}{2}}\to1,
\qquad
U_{\delta_n}^{-\varepsilon_n}\leq C.
\end{equation*}
Using $\|\phi_n\|_{*,\delta_n}\to0$,
\eqref{eq:projection-inner}, and interior elliptic estimates
for \eqref{eq:main}, we obtain
\begin{equation*}
\delta_n^{\frac{N-4+\alpha}{2}}u_n(\delta_n\,\cdot)
\longrightarrow U
\quad\text{in }C_{\mathrm{loc}}(\mathbb R^N)
\cap C_{\mathrm{loc}}^4(\mathbb R^N\setminus\{0\}).
\end{equation*}
With $x=\delta_n y$, \eqref{eq:bounded-linearized-intro} becomes
\begin{equation}\label{eq:linearized-rescaled-equation}
\begin{aligned}
L_\alpha\widetilde v_n(y)
=\delta_n^{\frac{N+4-\alpha}{2}}F_n(\delta_n y)=(p_\alpha-1-\varepsilon_n)
\delta_n^{\frac{(N-4+\alpha)\varepsilon_n}{2}}
|y|^{-\alpha}\times
\left[\delta_n^{\frac{N-4+\alpha}{2}}u_n(\delta_n y)\right]^{
p_\alpha-2-\varepsilon_n}\widetilde v_n(y).
\end{aligned}
\end{equation}
Applying interior elliptic estimates to
\eqref{eq:linearized-rescaled-equation}, followed by
Lemma~\ref{lem:inner-removability} and
Proposition~\ref{prop:whole-space-profile-kernel},
we obtain \eqref{eq:kernel-inner-limit} under
\eqref{eq:nonresonant}.
By \eqref{eq:linear-source-mass-definition},
\begin{equation*}
|F_n(x)|
\leq C|x|^{-\alpha}
U_{\delta_n}^{p_\alpha-2-\varepsilon_n}(x)W_{\delta_n}(x)
\leq C|x|^{-\alpha}U_{\delta_n}^{p_\alpha-1}(x).
\end{equation*}
Hence
\begin{equation}\label{eq:linearized-source-majorant}
\delta_n^{\frac{N+4-\alpha}{2}}|F_n(\delta_n y)|
\leq C|y|^{-\alpha}U(y)^{p_\alpha-1},
\qquad y\in\delta_n^{-1}\Omega.
\end{equation}
Since $|y|^{-\alpha}U^{p_\alpha-1}\in L^1(\mathbb R^N)$,
dominated convergence, \eqref{eq:linearized-rescaled-equation},
\eqref{eq:kernel-inner-limit}, and
Lemma~\ref{lem:integral-identities} imply
\begin{equation*}
\begin{aligned}
\mathfrak m_n
=\int_{\delta_n^{-1}\Omega}
\delta_n^{\frac{N+4-\alpha}{2}}F_n(\delta_n y)\,dy\longrightarrow
(p_\alpha-1)a\int_{\mathbb R^N}
|y|^{-\alpha}U^{p_\alpha-2}Z_0\,dy
=-\frac{a(N-4+\alpha)M}{2},
\end{aligned}
\end{equation*}
which proves \eqref{eq:linear-source-mass-limit}.

By Corollary~\ref{cor:nonlinear-source-energy} and uniqueness
of the weak Navier solution, we infer that $v_n=\mathcal G_\alpha F_n$.
Applying Lemma~\ref{lem:intermediate-green-source}, we obtain
\begin{equation}\label{eq:linearized-green-remainder}
\begin{aligned}
\sup_{|x|=r_n}
\left|\nabla^j\left[
v_n(x)-\mathfrak m_n\delta_n^{\frac{N-4+\alpha}{2}}
G_\alpha(x,0)\right]\right|=o\bigl(\delta_n^{\frac{N-4+\alpha}{2}}r_n^{-j}\bigr),
\qquad 0\leq j\leq3.
\end{aligned}
\end{equation}
Moreover, \eqref{eq:Green-decomposition-intro} and
\eqref{eq:intermediate-H-expansion} yield
\begin{equation}\label{eq:intermediate-kernel-expansion}
\begin{aligned}
G_\alpha(x,0)
&=\kappa_{N,\alpha}|x|^{-(N-4+\alpha)}
-R_\alpha(0)+O(|x|^{\beta_0}),\\
\nabla^jG_\alpha(x,0)
&=\kappa_{N,\alpha}\nabla^j\bigl(|x|^{-(N-4+\alpha)}\bigr)
+O(|x|^{\beta_0-j}),
\qquad j=1,2,3.
\end{aligned}
\end{equation}
Combining \eqref{eq:linearized-green-remainder} and
\eqref{eq:intermediate-kernel-expansion} with
$\sup_n|\mathfrak m_n|<\infty$ and $r_n^{\beta_0}\to0$
proves \eqref{eq:kernel-outer-expansion} and
\eqref{eq:kernel-outer-derivatives}.
\end{proof}

\begin{corollary}\label{cor:neighboring-one-bubble}
Assume \eqref{eq:nonresonant} holds.
There exist $\rho_0,\varepsilon_0,C>0$ such that, if
$0<\varepsilon<\varepsilon_0$ and a positive solution
$u=P_\Omega U_\delta+\phi$ of \eqref{eq:main}, with
$\phi\in X_\delta$, satisfies
\begin{equation*}
\Lambda_\delta(\phi)=0,
\qquad
\left|\frac{\delta}{\delta_\varepsilon}-1\right|
+\|\phi\|_{*,\delta}<\rho_0,
\end{equation*}
then $C^{-1}\varepsilon\leq\delta^{N-4+\alpha}\leq C\varepsilon$
and
\begin{equation}\label{eq:neighboring-range-estimate}
\|\phi\|_{*,\delta}\leq C\eta_{\delta,\varepsilon}.
\end{equation}
Moreover, \eqref{eq:inner-limit-intro},
\eqref{eq:outer-limit-intro}, \eqref{eq:intermediate-u-zero},
and \eqref{eq:intermediate-u-derivatives} hold with
$(u,\delta)$ in place of $(u_\varepsilon,\delta_\varepsilon)$,
uniformly for such $(u,\delta,\phi)$ as $\varepsilon\downarrow0$.
\end{corollary}

\begin{proof}
Choose $\rho_0<\frac12$. By \eqref{eq:delta-law-intro} and
$|{\frac{\delta}{\delta_\varepsilon}}-1|<\rho_0$, we have
\begin{equation}\label{eq:neighboring-scale-control}
C^{-1}\varepsilon\leq\delta^{N-4+\alpha}\leq C\varepsilon,
\qquad
\frac{\delta}{\varepsilon^{\frac1{N-4+\alpha}}}\in I
\end{equation}
for a fixed open interval $I\Subset(0,\infty)$.
Since $u=P_\Omega U_\delta+\phi>0$ and
$\Lambda_\delta(\phi)=0$, $(\phi,0)$ solves
\eqref{eq:nonlinear-projected}.
Using \eqref{eq:linear-estimate}, \eqref{eq:residual-starstar},
and \eqref{eq:N-bound}, we obtain
\begin{equation*}
\begin{aligned}
\|\phi\|_{*,\delta}
&\leq C\eta_{\delta,\varepsilon}
+C\|\phi\|_{*,\delta}^{1+\vartheta}\\
&\leq C\eta_{\delta,\varepsilon}
+C\rho_0^\vartheta\|\phi\|_{*,\delta}.
\end{aligned}
\end{equation*}
Choosing $\rho_0$ so that $C\rho_0^\vartheta\leq\frac12$
proves \eqref{eq:neighboring-range-estimate}.
By \eqref{eq:eta-definition} and
\eqref{eq:neighboring-scale-control},
$\eta_{\delta,\varepsilon}\to0$ uniformly.

For fixed $R>0$ and $K\Subset\Omega\setminus\{0\}$,
\eqref{eq:star-norms} and \eqref{eq:neighboring-range-estimate}
give
\begin{equation}\label{eq:neighboring-correction-local}
\begin{aligned}
\sup_{|y|\leq R}
\delta^{\frac{N-4+\alpha}{2}}|\phi(\delta y)|
&\leq C_R\eta_{\delta,\varepsilon}\longrightarrow0,\\
\sup_{x\in K}
\delta^{-\frac{N-4+\alpha}{2}}|\phi(x)|
&\leq C_K\eta_{\delta,\varepsilon}\longrightarrow0.
\end{aligned}
\end{equation}
Moreover, \eqref{eq:neighboring-scale-control} implies
\begin{equation*}
\delta^{\frac{(N-4+\alpha)\varepsilon}{2}}\longrightarrow1,
\qquad
\delta^{2(2-\alpha)-\frac{(N-4+\alpha)\varepsilon}{2}}
\longrightarrow0
\end{equation*}
uniformly. Applying interior $W^{4,s}$ estimates with $s>N$
and Schauder estimates to \eqref{eq:main}, with the scalings
 $\delta^{\frac{N-4+\alpha}{2}}u(\delta\,\cdot)$ and
$\delta^{-\frac{N-4+\alpha}{2}}u$, and using
\eqref{eq:neighboring-correction-local},
\eqref{eq:projection-inner}, and \eqref{eq:projection-outer},
we obtain \eqref{eq:inner-limit-intro} and
\eqref{eq:outer-limit-intro} uniformly. 

Finally, by \eqref{eq:neighboring-scale-control} and
\eqref{eq:neighboring-range-estimate},
Lemma~\ref{lem:intermediate-expansion} applies to
$(u,\delta,\phi)$ and yields
\eqref{eq:intermediate-u-zero} and
\eqref{eq:intermediate-u-derivatives} uniformly.
\end{proof}

To prove local uniqueness, we next study the normalized
difference of two positive solutions of \eqref{eq:main}.
{
For the sequences in the following lemma, define
}
\begin{equation*}
\rho_n:=\|\widehat u_n-u_n\|_{*,\delta_n}>0,
\qquad
w_n:=\frac{\widehat u_n-u_n}{\rho_n},
\end{equation*}
and
\begin{equation}\label{eq:difference-source-mass-definition}
\begin{aligned}
A_n(x)
&:=(p_\alpha-1-\varepsilon_n)\int_0^1
\bigl(t\widehat u_n(x)+(1-t)u_n(x)\bigr)^{p_\alpha-2-\varepsilon_n}\,dt,\\
\widehat F_n(x)
&:=|x|^{-\alpha}A_n(x)w_n(x),
\quad \text{for a.e. }x\in\Omega.
\qquad
\mathfrak n_n:=
\delta_n^{-\frac{N-4+\alpha}{2}}
\int_\Omega\widehat F_n(x)\,dx.
\end{aligned}
\end{equation}

\begin{lemma}\label{lem:difference-intermediate}
Assume \eqref{eq:nonresonant} holds.
Let $u_n=P_\Omega U_{\delta_n}+\phi_n$ and
$\widehat u_n=P_\Omega U_{\widehat\delta_n}+\widehat\phi_n$
be distinct positive solutions satisfying the assumptions of
Lemma~\ref{lem:intermediate-expansion} for
$\varepsilon=\varepsilon_n\to0^+$, with
${\frac{\widehat\delta_n}{\delta_n}}\to1$.
Then, after passing to a subsequence, there exists $a\in\mathbb R$
such that
\begin{align}
\delta_n^{\frac{N-4+\alpha}{2}}w_n(\delta_n y)
&\longrightarrow aZ_0(y)
\quad\text{in }C_{\mathrm{loc}}^4(\mathbb R^N\setminus\{0\}),
\label{eq:difference-inner-limit}\\
\mathfrak n_n
&\longrightarrow-\frac{a(N-4+\alpha)M}{2}.
\label{eq:difference-source-mass-limit}
\end{align}
Moreover, for each fixed $0<\theta<\theta_0$ and
$r_n:=\delta_n^\theta$, we have, uniformly on $\partial B_{r_n}$,
\begin{align}
w_n(x)
&=\mathfrak n_n\delta_n^{\frac{N-4+\alpha}{2}}
\bigl(\kappa_{N,\alpha}|x|^{-(N-4+\alpha)}-R_\alpha(0)\bigr)
+o\bigl(\delta_n^{\frac{N-4+\alpha}{2}}\bigr),
\label{eq:difference-outer-expansion}\\
\nabla^jw_n(x)
&=\mathfrak n_n\kappa_{N,\alpha}
\delta_n^{\frac{N-4+\alpha}{2}}
\nabla^j\bigl(|x|^{-(N-4+\alpha)}\bigr)
+o\bigl(\delta_n^{\frac{N-4+\alpha}{2}}r_n^{-j}\bigr),
\quad j=1,2,3.
\label{eq:difference-outer-derivatives}
\end{align}
\end{lemma}

\begin{proof}
Subtracting \eqref{eq:main} for $\widehat u_n$ and $u_n$
and using the definition of $\rho_n$, we obtain
$\|w_n\|_{*,\delta_n}=1$ and
\begin{equation*}
\begin{cases}
L_\alpha w_n=|x|^{-\alpha}A_nw_n=\widehat F_n
&\text{in }\Omega,\\
w_n=\Delta w_n=0
&\text{on }\partial\Omega.
\end{cases}
\end{equation*}
By ${\frac{\widehat\delta_n}{\delta_n}}\to1$,
the bounds on $\phi_n,\widehat\phi_n$,
\eqref{eq:projection-inner}, and \eqref{eq:V-W-comparison},
\begin{equation*}
\delta_n^{2(2-\alpha)}A_n(\delta_n y)
\longrightarrow(p_\alpha-1)U(y)^{p_\alpha-2}
\quad\text{locally uniformly in }\mathbb R^N\setminus\{0\},
\end{equation*}
and
\begin{equation}\label{eq:difference-source-bound}
|\widehat F_n(x)|
\leq C|x|^{-\alpha}
U_{\delta_n}(x)^{p_\alpha-2-\varepsilon_n}W_{\delta_n}(x).
\end{equation}
With $(v_n,F_n,\mathfrak m_n)$ replaced by
$(w_n,\widehat F_n,\mathfrak n_n)$,
we follow the proof of Lemma~\ref{lem:linearized-outer}
to obtain \eqref{eq:difference-inner-limit},
\eqref{eq:difference-source-mass-limit},
\eqref{eq:difference-outer-expansion}, and
\eqref{eq:difference-outer-derivatives}.
\end{proof}

\begin{lemma}\label{lem:intermediate-fourth-derivative}
Let $u_\varepsilon$ be as in
Lemma~\ref{lem:intermediate-expansion}
and $v_n,w_n$ be the subsequences selected in
Lemmas~\ref{lem:linearized-outer} and
\ref{lem:difference-intermediate}, respectively.
For a fixed $0<\theta<\theta_0$, set
$r_\varepsilon=\delta_\varepsilon^\theta$ and
$r_n=\delta_n^\theta$. Then
\begin{equation}\label{eq:intermediate-fourth-derivative}
\begin{aligned}
\nabla^4\Bigl[
u_\varepsilon
-M\delta_\varepsilon^{\frac{N-4+\alpha}{2}}
\bigl(
\kappa_{N,\alpha}|x|^{-(N-4+\alpha)}
-R_\alpha(0)
\bigr)
\Bigr]
&=
o\bigl(
\delta_\varepsilon^{\frac{N-4+\alpha}{2}}
r_\varepsilon^{-4}
\bigr),\\
\nabla^4\Bigl[
v_n
-\mathfrak m_n\delta_n^{\frac{N-4+\alpha}{2}}
\bigl(
\kappa_{N,\alpha}|x|^{-(N-4+\alpha)}
-R_\alpha(0)
\bigr)
\Bigr]
&=
o\bigl(
\delta_n^{\frac{N-4+\alpha}{2}}r_n^{-4}
\bigr),\\
\nabla^4\Bigl[
w_n
-\mathfrak n_n\delta_n^{\frac{N-4+\alpha}{2}}
\bigl(
\kappa_{N,\alpha}|x|^{-(N-4+\alpha)}
-R_\alpha(0)
\bigr)
\Bigr]
&=
o\bigl(
\delta_n^{\frac{N-4+\alpha}{2}}r_n^{-4}
\bigr),
\end{aligned}
\end{equation}
uniformly for $x\in\partial B_{r_\varepsilon}$ as
$\varepsilon\downarrow0$   and for
$x\in\partial B_{r_n}$ as $n\to\infty$ .
\end{lemma}

\begin{proof}
Let $(f,c,\delta,r)$ denote any of
\begin{equation*}
(u_\varepsilon,M,\delta_\varepsilon,r_\varepsilon),
\qquad
(v_n,\mathfrak m_n,\delta_n,r_n),
\qquad
(w_n,\mathfrak n_n,\delta_n,r_n),
\end{equation*}
with $\varepsilon=\varepsilon_n$ in the last two cases. 
We set
\begin{equation*}
\mathcal R(\xi)
:=
\delta^{-\frac{N-4+\alpha}{2}}f(r\xi)
-c\left(
\kappa_{N,\alpha}
r^{-(N-4+\alpha)}|\xi|^{-(N-4+\alpha)}
-R_\alpha(0)
\right),
\qquad \frac14<|\xi|<4.
\end{equation*}
Applying \eqref{eq:intermediate-projection-proof},
\eqref{eq:intermediate-H-expansion},
\eqref{eq:intermediate-correction-proof}, and
\eqref{eq:intermediate-green-error-bound} on
$\frac r2\leq|x|\leq2r$, we obtain
\begin{equation}\label{eq:fourth-annular-control}
\|\mathcal R\|_{C^0(\{\frac12\leq|\xi|\leq2\})}=o(1),
\qquad
|f(x)|+r|\nabla f(x)|
\leq C\delta^{\frac{N-4+\alpha}{2}}r^{-(N-4+\alpha)}.
\end{equation}
By \eqref{eq:intermediate-u-zero},
\eqref{eq:intermediate-u-derivatives}, and
${\frac{\widehat\delta_n}{\delta_n}}\to1$, we obtain
\begin{equation*}
\begin{aligned}
u_\varepsilon(x)
&\geq C^{-1}
\delta_\varepsilon^{\frac{N-4+\alpha}{2}}
r_\varepsilon^{-(N-4+\alpha)},\\
u_\varepsilon(x)+r_\varepsilon|\nabla u_\varepsilon(x)|
&\leq C
\delta_\varepsilon^{\frac{N-4+\alpha}{2}}
r_\varepsilon^{-(N-4+\alpha)}
\end{aligned}
\end{equation*}
for $\frac{r_\varepsilon}{2}\leq|x|\leq2r_\varepsilon$, and
\begin{equation*}
\begin{aligned}
&\min\{u_n(x),\widehat u_n(x)\}
\geq C^{-1}
\delta_n^{\frac{N-4+\alpha}{2}}r_n^{-(N-4+\alpha)},\\
&u_n(x)+\widehat u_n(x)
+r_n\bigl(|\nabla u_n(x)|+|\nabla\widehat u_n(x)|\bigr)\leq C
\delta_n^{\frac{N-4+\alpha}{2}}r_n^{-(N-4+\alpha)}
\end{aligned}
\end{equation*}
for $\frac{r_n}{2}\leq|x|\leq2r_n$.

Since
$L_\alpha(|x|^{-(N-4+\alpha)})=L_\alpha(1)=0$
for $x\ne0$,
\begin{equation*}
L_{\alpha,\xi}\mathcal R(\xi)
=\delta^{-\frac{N-4+\alpha}{2}}r^{4-\alpha}
(L_{\alpha,x}f)(r\xi).
\end{equation*}
Fix $0<\gamma<1$. Using \eqref{eq:main},
\eqref{eq:bounded-linearized-intro},
\eqref{eq:difference-source-mass-definition},
\eqref{eq:fourth-annular-control}, and $
(N-4+\alpha)(p_\alpha-2)=4(2-\alpha)$ and $\varepsilon|\log\delta|\longrightarrow0,$
we obtain
\begin{equation*}
\begin{aligned}
\|L_{\alpha,\xi}\mathcal R\|_
{C^{0,\gamma}(\{\frac12\leq|\xi|\leq2\})}
&\leq C\delta^{2(2-\alpha)}r^{-(N-\alpha)}\\
&\leq C\delta^{2(2-\alpha)-\tau}r^{-(N-\alpha-\tau)}\\
&=C\delta^{2(2-\alpha)-\tau-\theta(N-\alpha-\tau)}
\longrightarrow0,
\end{aligned}
\end{equation*}
where $0<\theta<\theta_0$ ensures
$2(2-\alpha)-\tau-\theta(N-\alpha-\tau)>0$.
Interior Schauder estimates and
\eqref{eq:fourth-annular-control} yield
\begin{equation*}
\|\mathcal R\|_
{C^{4,\gamma}(\{\frac34\leq|\xi|\leq\frac32\})}
\leq C\left(
\|\mathcal R\|_{C^0(\{\frac12\leq|\xi|\leq2\})}
+\|L_{\alpha,\xi}\mathcal R\|_
{C^{0,\gamma}(\{\frac12\leq|\xi|\leq2\})}
\right)
=o(1).
\end{equation*}
Thus
\begin{equation*}
\begin{aligned}
&\sup_{|x|=r}
\left|
\nabla_x^4\left[
f(x)-c\delta^{\frac{N-4+\alpha}{2}}
\bigl(\kappa_{N,\alpha}|x|^{-(N-4+\alpha)}-R_\alpha(0)\bigr)
\right]
\right|\\
&\quad=\delta^{\frac{N-4+\alpha}{2}}r^{-4}
\sup_{|\xi|=1}|\nabla_\xi^4\mathcal R(\xi)|
=o\left(\delta^{\frac{N-4+\alpha}{2}}r^{-4}\right),
\end{aligned}
\end{equation*}
which proves \eqref{eq:intermediate-fourth-derivative}.
\end{proof}

We first derive the balance between
$\delta_\varepsilon^{N-4+\alpha}$ and $\varepsilon$
using the inner limit, the intermediate Green expansion,
and the local Pohozaev identity. 
\begin{proposition}\label{prop:scale-balance}
Let $u_\varepsilon\in\mathcal H_{\alpha,N}(\Omega)$ be a
positive weak solution of \eqref{eq:main}.
Assume that $\delta_\varepsilon>0$,
$u_\varepsilon\leq CW_{\delta_\varepsilon}$ in $\Omega$
for some $C$ independent of $\varepsilon$, and
\begin{equation*}
\delta_\varepsilon\longrightarrow0,
\qquad
\delta_\varepsilon^{\frac{N-4+\alpha}{2}}
u_\varepsilon(\delta_\varepsilon\,\cdot)
\longrightarrow U
\quad\text{in }C_{\mathrm{loc}}^4(\mathbb R^N\setminus\{0\})
\end{equation*}
as $\varepsilon\downarrow0$. Then
\begin{gather}
\delta_\varepsilon^{\frac{(N-4+\alpha)\varepsilon}{2}}
\longrightarrow1,
\qquad
\varepsilon|\log\delta_\varepsilon|\longrightarrow0,
\label{eq:small-subcritical-scale}\\
M^2R_\alpha(0)\delta_\varepsilon^{N-4+\alpha}
=\frac{B}{p_\alpha}\varepsilon
+o\bigl(\varepsilon+\delta_\varepsilon^{N-4+\alpha}\bigr).
\label{eq:Pohozaev-balance}
\end{gather}
In particular,
\begin{equation*}
\frac{\delta_\varepsilon^{N-4+\alpha}}{\varepsilon}
\longrightarrow\frac{B}{p_\alpha M^2R_\alpha(0)}.
\end{equation*}
\end{proposition}

\begin{proof}
Set $\widetilde u_\varepsilon(y)
:=\delta_\varepsilon^{\frac{N-4+\alpha}{2}}
u_\varepsilon(\delta_\varepsilon y)$ for
$y\in\delta_\varepsilon^{-1}\Omega$, and
$\widetilde u_\varepsilon(y):=0$ otherwise.
For fixed $y_0\ne0$, we use \eqref{eq:main} and
$\widetilde u_\varepsilon\to U$ in
$C_{\mathrm{loc}}^4(\mathbb R^N\setminus\{0\})$ to obtain
\begin{equation*}
\delta_\varepsilon^{\frac{(N-4+\alpha)\varepsilon}{2}}
=
\frac{L_\alpha\widetilde u_\varepsilon(y_0)}
{|y_0|^{-\alpha}
\widetilde u_\varepsilon(y_0)^{p_\alpha-1-\varepsilon}}
\longrightarrow1.
\end{equation*}
Taking logarithms proves \eqref{eq:small-subcritical-scale}.

Fix $0<\theta<\theta_0$ and define
\begin{equation*}
r_\varepsilon:=\delta_\varepsilon^\theta,
\qquad
\mu_\varepsilon:=
\delta_\varepsilon^{-\frac{N-4+\alpha}{2}}
\int_\Omega |x|^{-\alpha}
u_\varepsilon^{p_\alpha-1-\varepsilon}\,dx.
\end{equation*}
By \eqref{eq:W-comparable-U-1} and
\eqref{eq:small-subcritical-scale},
$u_\varepsilon\leq CU_{\delta_\varepsilon}$ and
$U_{\delta_\varepsilon}^{-\varepsilon}\leq C$. Hence
\begin{equation*}
\delta_\varepsilon^{\frac{(N-4+\alpha)\varepsilon}{2}}
|y|^{-\alpha}\widetilde u_\varepsilon^{p_\alpha-1-\varepsilon}
(1+\widetilde u_\varepsilon)\leq C|y|^{-\alpha}U^{p_\alpha-1}(1+U)
\in L^1(\mathbb R^N).
\end{equation*}
Using $x=\delta_\varepsilon y$,
${\frac{r_\varepsilon}{\delta_\varepsilon}}\to\infty$, and
dominated convergence, we have
\begin{equation}\label{eq:scale-mass-limits}
\mu_\varepsilon\longrightarrow M,
\qquad
\int_{B_{r_\varepsilon}}|x|^{-\alpha}
u_\varepsilon^{p_\alpha-\varepsilon}\,dx
\longrightarrow B.
\end{equation}
By Corollary~\ref{cor:nonlinear-source-energy} and uniqueness
of the weak Navier solution, we infer that $
u_\varepsilon
=\mathcal G_\alpha
\bigl(|x|^{-\alpha}u_\varepsilon^{p_\alpha-1-\varepsilon}\bigr)$ and $
|x|^{-\alpha}u_\varepsilon^{p_\alpha-1-\varepsilon}
\leq C|x|^{-\alpha}
U_{\delta_\varepsilon}^{p_\alpha-2-\varepsilon}
W_{\delta_\varepsilon}.$
Applying Lemma~\ref{lem:intermediate-green-source},
\eqref{eq:intermediate-green-error-bound}, and
\eqref{eq:intermediate-kernel-expansion}, we obtain
\begin{equation}\label{eq:u-outer-for-flux}
\nabla^j\big[
u_\varepsilon
-\mu_\varepsilon\delta_\varepsilon^{\frac{N-4+\alpha}{2}}
\big(\kappa_{N,\alpha}|x|^{-(N-4+\alpha)}
-R_\alpha(0)\big)
\big]=o\big(
\delta_\varepsilon^{\frac{N-4+\alpha}{2}}r_\varepsilon^{-j}
\big),
\qquad 0\leq j\leq3,
\end{equation}
uniformly for ${\frac{r_\varepsilon}{2}}\leq|x|\leq2r_\varepsilon$.
Using \eqref{eq:main}, \eqref{eq:small-subcritical-scale},
and \eqref{eq:u-outer-for-flux} for $j=0,1$, we have,
for fixed $0<\gamma<1$,
\begin{equation*}
\begin{aligned}
\left\|
\delta_\varepsilon^{-\frac{N-4+\alpha}{2}}
r_\varepsilon^{4-\alpha}
(L_\alpha u_\varepsilon)(r_\varepsilon\,\cdot)
\right\|_{C^{0,\gamma}(\{\frac12\leq|\xi|\leq2\})}\leq
C\delta_\varepsilon^{2(2-\alpha)-\theta(N-\alpha)}
\longrightarrow0.
\end{aligned}
\end{equation*}
We therefore apply the annular Schauder argument in the proof of
Lemma~\ref{lem:intermediate-fourth-derivative}, with
$(f,c,\delta,r)=(u_\varepsilon,\mu_\varepsilon,
\delta_\varepsilon,r_\varepsilon)$, to extend
\eqref{eq:u-outer-for-flux} to $j=4$ on
$\partial B_{r_\varepsilon}$.

For $f(r)=ar^{-(N-4+\alpha)}+b$, substitution into
\eqref{eq:boundary-bilinear-form} yields
\begin{equation}\label{eq:radial-flux-computation}
\int_{\partial B_r}\mathcal B_\alpha(f,\mathcal Z f)\,dS
=-(N-4+\alpha)^2(2-\alpha)(N-2)
|\mathbb S^{N-1}|\,ab.
\end{equation}
By \eqref{eq:u-outer-for-flux},
\eqref{eq:radial-flux-computation},
\eqref{eq:scale-mass-limits}, and
$\kappa_{N,\alpha}
=[(N-2)(2-\alpha)(N-4+\alpha)|\mathbb S^{N-1}|]^{-1}$,
\begin{equation}\label{eq:flux-leading}
\begin{aligned}
&\int_{\partial B_{r_\varepsilon}}
\mathcal B_\alpha(u_\varepsilon,\mathcal Z u_\varepsilon)\,dS\\
&\quad=(N-4+\alpha)\mu_\varepsilon^2R_\alpha(0)
\delta_\varepsilon^{N-4+\alpha}
+o(\delta_\varepsilon^{N-4+\alpha})\\
&\quad=(N-4+\alpha)M^2R_\alpha(0)
\delta_\varepsilon^{N-4+\alpha}
+o(\delta_\varepsilon^{N-4+\alpha}).
\end{aligned}
\end{equation}
Moreover, $u_\varepsilon\leq CU_{\delta_\varepsilon}$,
$U_{\delta_\varepsilon}^{-\varepsilon}\leq C$, and
\eqref{eq:Udelta} imply
\begin{equation}\label{eq:scale-boundary-nonlinearity}
\delta_\varepsilon^{-(N-4+\alpha)}r_\varepsilon^{1-\alpha}
\int_{\partial B_{r_\varepsilon}}
u_\varepsilon^{p_\alpha-\varepsilon}\,dS
\leq C\delta_\varepsilon^{2(2-\alpha)-\theta(N-\alpha)}
\longrightarrow0,
\end{equation}
where $2(2-\alpha)-\theta(N-\alpha)>0$ by
$0<\theta<\theta_0$. Since $\alpha<2$, \eqref{eq:green-operator-factorization}
also gives, for each fixed $\varepsilon$,
\begin{equation*}
u_\varepsilon,\ -|x|^\alpha\Delta u_\varepsilon
\in L^\infty_{\mathrm{loc}}(\Omega).
\end{equation*}
Applying \eqref{eq:local-Pohozaev} at $r=r_\varepsilon$
and using \eqref{eq:scale-mass-limits},
\eqref{eq:flux-leading}, and
\eqref{eq:scale-boundary-nonlinearity}, we obtain
\begin{equation*}
M^2R_\alpha(0)\delta_\varepsilon^{N-4+\alpha}
=\frac{B}{p_\alpha}\varepsilon
+o\bigl(\varepsilon+\delta_\varepsilon^{N-4+\alpha}\bigr),
\end{equation*}
which proves \eqref{eq:Pohozaev-balance}.
Since $B,M,R_\alpha(0)>0$, we conclude that $
\frac{\delta_\varepsilon^{N-4+\alpha}}{\varepsilon}
=\frac{B}{p_\alpha M^2R_\alpha(0)}+o(1).$
\end{proof}

\begin{proposition}\label{prop:linear-nondegeneracy}
Assume that \eqref{eq:nonresonant} holds, and let
$u_\varepsilon$ be given by Theorem~\ref{thm:nonresonant}.
For all sufficiently small $\varepsilon>0$,
problem \eqref{eq:bounded-linearized-intro} has only the
zero solution in $\mathcal H_{\alpha,N}(\Omega)$.
\end{proposition}

\begin{proof}
Suppose that nonzero $v_n\in\mathcal H_{\alpha,N}(\Omega)$
solve \eqref{eq:bounded-linearized-intro} at
$u_n:=u_{\varepsilon_n}$ for $\varepsilon_n\downarrow0$.
Set $\delta_n:=\delta_{\varepsilon_n}$.
By Lemma~\ref{lem:energy-pointwise-bootstrap}, we may
normalize $\|v_n\|_{*,\delta_n}=1$.
After passing to a subsequence,
Lemma~\ref{lem:linearized-outer} yields
\eqref{eq:kernel-inner-limit} and
\eqref{eq:linear-source-mass-limit}
for some $a\in\mathbb R$.
By  \eqref{eq:delta-law-intro}, \eqref{eq:range-estimate}, and \eqref{eq:V-W-comparison},
\begin{equation}\label{eq:nondegeneracy-pointwise}
u_n+|v_n|\leq CU_{\delta_n},
\qquad U_{\delta_n}^{-\varepsilon_n}\leq C
\quad\text{in }\Omega.
\end{equation}
Fix $0<\theta<\theta_0$ and set $r_n:=\delta_n^\theta$.
Using \eqref{eq:intermediate-u-zero}--\eqref{eq:intermediate-u-derivatives},
\eqref{eq:kernel-outer-expansion}--\eqref{eq:kernel-outer-derivatives},
and \eqref{eq:intermediate-fourth-derivative},
we polarize \eqref{eq:radial-flux-computation} to get
\begin{equation}\label{eq:linear-flux-leading}
\begin{aligned}
&\int_{\partial B_{r_n}}
\bigl[
\mathcal B_\alpha(v_n,\mathcal Z u_n)
+\mathcal B_\alpha(u_n,\mathcal Z v_n)
\bigr]\,dS\\
&\quad=2(N-4+\alpha)MR_\alpha(0)\mathfrak m_n
\delta_n^{N-4+\alpha}
+o(\delta_n^{N-4+\alpha})\\
&\quad=-a(N-4+\alpha)^2M^2R_\alpha(0)
\delta_n^{N-4+\alpha}
+o(\delta_n^{N-4+\alpha}).
\end{aligned}
\end{equation}
Using $x=\delta_n y$, \eqref{eq:inner-limit-intro} and \eqref{eq:kernel-inner-limit} and \eqref{eq:linearized-source-majorant},
we apply dominated convergence and
Lemma~\ref{lem:integral-identities} to obtain
\begin{equation}\label{eq:linear-pohozaev-volume}
\int_{B_{r_n}}|x|^{-\alpha}
u_n^{p_\alpha-1-\varepsilon_n}v_n\,dx
\longrightarrow
a\int_{\mathbb R^N}|y|^{-\alpha}U^{p_\alpha-1}Z_0\,dy
=0.
\end{equation}
By \eqref{eq:Udelta} and \eqref{eq:nondegeneracy-pointwise},
\begin{equation}\label{eq:linear-pohozaev-boundary}
\delta_n^{-(N-4+\alpha)}r_n^{1-\alpha}
\int_{\partial B_{r_n}}
u_n^{p_\alpha-1-\varepsilon_n}|v_n|\,dS
\leq C\delta_n^{2(2-\alpha)-\theta(N-\alpha)}
\longrightarrow0.
\end{equation}
Substituting \eqref{eq:linear-flux-leading},
\eqref{eq:linear-pohozaev-volume}, and
\eqref{eq:linear-pohozaev-boundary} into
\eqref{eq:linearized-Pohozaev}, we obtain
\begin{equation*}
-a(N-4+\alpha)^2M^2R_\alpha(0)\delta_n^{N-4+\alpha}
=o(\varepsilon_n)+o(\delta_n^{N-4+\alpha}).
\end{equation*}
Dividing by $\delta_n^{N-4+\alpha}$ and using
\eqref{eq:delta-law-intro} and $M^2R_\alpha(0)>0$,
we conclude that $a=0$.

Since $\widetilde v_n\to0$ for $y\ne0$ and
$|\widetilde v_n|\leq CU$, we use
\eqref{eq:energy-star-linear},
\eqref{eq:linearized-source-majorant}, and dominated convergence
to obtain
\begin{equation*}
\|v_n\|_\alpha^2
=\int_\Omega F_nv_n\,dx
\leq C\int_{\delta_n^{-1}\Omega}
|y|^{-\alpha}U^{p_\alpha-1}|\widetilde v_n|\,dy
\longrightarrow0.
\end{equation*}
Then, using \eqref{eq:energy-star-estimate}, we get
$1=\|v_n\|_{*,\delta_n}\leq C\|v_n\|_\alpha\to0$,
a contradiction.
\end{proof}

\begin{proof}[\bf{Proof of Theorem~\ref{thm:nondeg-local-unique}}]
By Proposition~\ref{prop:linear-nondegeneracy},
it remains to prove local uniqueness. If local uniqueness fails, we can choose
$\varepsilon_n\downarrow0$ and positive solutions
$\widehat u_n\ne u_n:=u_{\varepsilon_n}$ satisfying
\eqref{eq:one-bubble-neighborhood-intro} with $\rho={\frac{1}{n}}$. Write $
\widehat u_n
=P_\Omega U_{\widehat\delta_n}+\widehat\phi_n$ and $
\delta_n:=\delta_{\varepsilon_n}.$
By \eqref{eq:delta-law-intro}, one has
\begin{equation}\label{eq:two-scale-ratio}
\frac{\delta_n^{N-4+\alpha}}{\varepsilon_n},
\frac{\widehat\delta_n^{N-4+\alpha}}{\varepsilon_n}
\longrightarrow
\frac{B}{p_\alpha M^2R_\alpha(0)}.
\end{equation}
Set
\begin{equation*}
\rho_n:=\|\widehat u_n-u_n\|_{*,\delta_n}>0,
\qquad
w_n:=\frac{\widehat u_n-u_n}{\rho_n}.
\end{equation*}
Then, by \eqref{eq:PZ-derivative},
\eqref{eq:projected-dilation-bound}, and \eqref{eq:range-estimate},
we infer that
$\|w_n\|_{*,\delta_n}
=\rho_n^{-1}\|\widehat u_n-u_n\|_{*,\delta_n}=1$  and
\begin{equation*}
\rho_n
\leq
C\left|\frac{\widehat\delta_n}{\delta_n}-1\right|
+C\|\widehat\phi_n\|_{*,\widehat\delta_n}
+\|u_n-P_\Omega U_{\delta_n}\|_{*,\delta_n}
\longrightarrow0.
\end{equation*}
Hence, by Corollary~\ref{cor:neighboring-one-bubble} and
Lemma~\ref{lem:difference-intermediate},
\eqref{eq:difference-inner-limit}--\eqref{eq:difference-outer-derivatives}
hold for some $a\in\mathbb R$, after passing to a subsequence.
Moreover, \eqref{eq:V-W-comparison} and
${\frac{\widehat\delta_n}{\delta_n}}\to1$ yield
\begin{equation}\label{eq:uniqueness-pointwise}
u_n+\widehat u_n+|w_n|\leq CU_{\delta_n},
\qquad U_{\delta_n}^{-\varepsilon_n}\leq C
\quad\text{in }\Omega.
\end{equation}
Fix $0<\theta<\theta_0$ and set $r_n:=\delta_n^\theta$.
By  \eqref{eq:intermediate-u-zero}--\eqref{eq:intermediate-u-derivatives},
\eqref{eq:difference-outer-expansion}--\eqref{eq:difference-outer-derivatives},
 \eqref{eq:intermediate-fourth-derivative} and \eqref{eq:radial-flux-computation},
\begin{equation*}
\rho_n\int_{\partial B_{r_n}}
\mathcal B_\alpha(w_n,\mathcal Z w_n)\,dS
=O(\rho_n\delta_n^{N-4+\alpha})
=o(\delta_n^{N-4+\alpha}).
\end{equation*}
Using $\widehat u_n=u_n+\rho_nw_n$ and \eqref{eq:difference-source-mass-limit},
we obtain
\begin{equation}\label{eq:uniqueness-flux-leading}
\frac1{\rho_n}\int_{\partial B_{r_n}}
\bigl[\mathcal B_\alpha(\widehat u_n,\mathcal Z\widehat u_n)
-\mathcal B_\alpha(u_n,\mathcal Z u_n)\bigr]\,dS=-a(N-4+\alpha)^2M^2R_\alpha(0)
\delta_n^{N-4+\alpha}+o(\delta_n^{N-4+\alpha}).
\end{equation}
By \eqref{eq:uniqueness-pointwise},
\eqref{eq:difference-inner-limit}, and
Lemma~\ref{lem:integral-identities},
we apply dominated convergence to obtain
\begin{equation}\label{eq:uniqueness-volume-limit}
\begin{aligned}
&\frac1{\rho_n}\int_{B_{r_n}}|x|^{-\alpha}
\bigl(\widehat u_n^{p_\alpha-\varepsilon_n}
-u_n^{p_\alpha-\varepsilon_n}\bigr)\,dx\\
&\quad=(p_\alpha-\varepsilon_n)\int_0^1\int_{B_{r_n}}
|x|^{-\alpha}
\bigl(t\widehat u_n+(1-t)u_n\bigr)^{p_\alpha-1-\varepsilon_n}
w_n\,dx\,dt\\
&\quad\longrightarrow0.
\end{aligned}
\end{equation}
From the mean-value formula,
\eqref{eq:Udelta}, and \eqref{eq:uniqueness-pointwise},
\begin{equation}\label{eq:uniqueness-boundary-limit}
\begin{aligned}
&\frac{r_n^{1-\alpha}}{\rho_n\delta_n^{N-4+\alpha}}
\int_{\partial B_{r_n}}
\bigl|\widehat u_n^{p_\alpha-\varepsilon_n}
-u_n^{p_\alpha-\varepsilon_n}\bigr|\,dS\leq C\delta_n^{2(2-\alpha)-\theta(N-\alpha)}
\longrightarrow0.
\end{aligned}
\end{equation}
Subtracting \eqref{eq:local-Pohozaev} for $\widehat u_n$
and $u_n$ at $r=r_n$ and dividing by $\rho_n$,
we use \eqref{eq:uniqueness-flux-leading}--\eqref{eq:uniqueness-boundary-limit},
\eqref{eq:two-scale-ratio}, and $M^2R_\alpha(0)>0$
to conclude that $a=0$.

Fix $\rho>0$, by \eqref{eq:difference-inner-limit},
\eqref{eq:difference-source-bound}, and
Lemma~\ref{lem:scaled-source-tightness}, together with
\eqref{eq:Udelta} and \eqref{eq:Qdelta}, we get
\begin{equation}\label{eq:uniqueness-source-decay}
\delta_n^{-\frac{N-4+\alpha}{2}}
\int_\Omega|\widehat F_n|\,dx\longrightarrow0,\quad
\|\mathbf1_{\Omega\setminus B_\rho}\widehat F_n\|_{**,\delta_n}
\longrightarrow0.
\end{equation}
From  Lemma~\ref{lem:inner-pointwise-compactness},
$w_n=\mathcal G_\alpha\widehat F_n$, \eqref{eq:bootstrap-outer-decay} and \eqref{eq:uniqueness-source-decay},
 we have
\begin{equation}\label{eq:uniqueness-inner-outer}
\sup_{B_{R\delta_n}}\frac{|w_n|}{W_{\delta_n}}\longrightarrow0,
\qquad
\sup_{\Omega\setminus B_{2\rho}}
\frac{|w_n|}{W_{\delta_n}}\longrightarrow0
\end{equation}
for every fixed $R>0$ and sufficiently small $\rho>0$.
Finally, using \eqref{eq:Udelta},\eqref{eq:difference-source-mass-definition} and
\eqref{eq:uniqueness-pointwise}, one has
\begin{equation*}
0\leq |x|^{-\alpha}A_n(x)
\leq C|x|^{\alpha-4}
\left(\frac{\delta_n}{|x|}\right)^{2(2-\alpha)-\tau},
\qquad \delta_n<|x|<2\rho_0,
\end{equation*}
where $B_{4\rho_0}\Subset\Omega$.
Then, by lemma~\ref{lem:neck-blowup} and
\eqref{eq:uniqueness-inner-outer}, we obtain
$1=\|w_n\|_{*,\delta_n}\to0$, a contradiction.
\end{proof}

\appendix
\section{Green representation and the regular part}\label{sec:appendix-green}
In this appendix, we establish the Green representation and weak
formulation for $L_\alpha$, and derive the regularity and
asymptotic estimates for $H_\alpha(\cdot,0)$ near the origin. We begin with the integral in \eqref{eq:weighted-green-definition}.
For $x,y\in\Omega\setminus\{0\}$ with $x\neq y$,
\begin{equation*}
0\leq g(x,z)|z|^{-\alpha}g(z,y)
\leq C|z|^{-\alpha}|x-z|^{2-N}|z-y|^{2-N}.
\end{equation*}
Since $\alpha<N$ and the singularities at $0$, $x$, and $y$
are distinct,
\begin{equation*}
\int_\Omega
|z|^{-\alpha}|x-z|^{2-N}|z-y|^{2-N}\,dz<\infty.
\end{equation*}
If $x=0$ and $y\neq0$, choose
$0<\rho<\min\{\operatorname{dist}(0,\partial\Omega),{\frac{|y|}{2}}\}$.
Then $\alpha<2$ gives
\begin{equation*}
\int_{B_\rho}g(0,z)|z|^{-\alpha}g(z,y)\,dz
\leq C\int_0^\rho t^{1-\alpha}\,dt
=\frac{C}{2-\alpha}\rho^{2-\alpha}<\infty.
\end{equation*}
The integral over $\Omega\setminus B_\rho$ is also finite.
By the positivity and symmetry of $g$,
\begin{equation*}
0<G_\alpha(x,y)=G_\alpha(y,x)<\infty,
\qquad x,y\in\Omega,\quad x\neq y.
\end{equation*}

\begin{lemma}\label{lem:green-factorization}
Let $f\in L^1_{\mathrm{loc}}(\Omega)$ satisfy
\begin{equation}\label{eq:green-data-integrability}
\int_\Omega G_\alpha(x,y)|f(y)|\,dy<\infty
\qquad\text{for every }x\in\Omega.
\end{equation}
Then $u:=\mathcal G_\alpha f$ and $v:=\mathcal T f$
belong to $L^1(\Omega)$, with
\begin{equation}\label{eq:green-operator-factorization}
\mathcal G_\alpha f
=\mathcal T\bigl(|x|^{-\alpha}\mathcal T f\bigr),
\end{equation}
and
\begin{equation*}
\begin{cases}
-\Delta v=f,\qquad -\Delta u=|x|^{-\alpha}v
&\text{in }\mathcal D'(\Omega),\\
u=v=0&\text{on }\partial\Omega,
\end{cases}
\end{equation*}
where the boundary conditions are understood in the transposition
sense: for every $\varphi\in C^2(\overline\Omega)$ with
$\varphi|_{\partial\Omega}=0$,
\begin{equation}\label{eq:factorized-transposition}
\int_\Omega v(-\Delta\varphi)\,dx
=\int_\Omega f\varphi\,dx,
\qquad
\int_\Omega u(-\Delta\varphi)\,dx
=\int_\Omega |x|^{-\alpha}v\varphi\,dx.
\end{equation}
In particular,
\begin{equation}\label{eq:weight-factorized-weak-linear}
v=-|x|^\alpha\Delta u
\quad\text{a.e. in }\Omega,
\qquad
L_\alpha u=f
\quad\text{in }\mathcal D'(\Omega).
\end{equation}
\end{lemma}

\begin{proof}
By Tonelli's theorem and \eqref{eq:green-data-integrability}, we have
\begin{equation}\label{eq:green-tonelli-integrability}
\int_\Omega g(x,z)|z|^{-\alpha}(\mathcal T|f|)(z)\,dz
=\int_\Omega G_\alpha(x,y)|f(y)|\,dy<\infty,
\qquad x\in\Omega.
\end{equation}
Since $g(x,z)>0$ for a.e. $z\in\Omega$,
$\mathcal T|f|<\infty$ a.e. in $\Omega$.
Then, Fubini's theorem gives \eqref{eq:green-operator-factorization}.

Fix $x_0\in\Omega\setminus\{0\}$.
By the Hopf boundary lemma and \eqref{eq:weighted-green-definition},
\begin{equation*}
g(x_0,y),\,G_\alpha(x_0,y)
\geq c_{x_0}\operatorname{dist}(y,\partial\Omega),
\qquad y\in\Omega\setminus\{x_0\}.
\end{equation*}
Using \eqref{eq:green-tonelli-integrability}, we obtain
\begin{equation}\label{eq:green-boundary-integrability}
\int_\Omega\operatorname{dist}(y,\partial\Omega)
\bigl[|f(y)|+|y|^{-\alpha}(\mathcal T|f|)(y)\bigr]\,dy
\leq C_{x_0}\int_\Omega G_\alpha(x_0,y)|f(y)|\,dy<\infty.
\end{equation}
Applying the Dirichlet theory in
\cite[Theorem~2.4 and Section~2.4]{Veron2004}
successively to $f$ and $|x|^{-\alpha}v$ gives
$u,v\in L^1(\Omega)$ and \eqref{eq:factorized-transposition}.
Taking $\varphi\in C_c^\infty(\Omega)$ yields
\begin{equation*}
-\Delta v=f,\qquad -\Delta u=|x|^{-\alpha}v
\quad\text{in }\mathcal D'(\Omega).
\end{equation*}
Since \eqref{eq:green-boundary-integrability} implies
$|x|^{-\alpha}v\in L^1_{\mathrm{loc}}(\Omega)$,
\eqref{eq:weight-factorized-weak-linear} follows.
\end{proof}

\begin{proposition}\label{prop:weak-formulation}
Let $f$ and $u$ satisfy the assumptions of
Lemma~\ref{lem:green-factorization}. If
\begin{equation}\label{eq:weighted-L2-source-condition}
|x|^{\frac{4-\alpha}{2}}f\in L^2(\Omega),
\end{equation}
then $f\in\mathcal H_{\alpha,N}(\Omega)^* $ and $u\in\mathcal H_{\alpha,N}(\Omega)$. Moreover,
\begin{equation}\label{eq:weak-energy-identity}
\langle u,\phi\rangle_\alpha
=
\int_\Omega f\phi\,dx,
\qquad
\phi\in\mathcal H_{\alpha,N}(\Omega).
\end{equation}
\end{proposition}

\begin{proof}
By Cauchy--Schwarz and \eqref{eq:weighted-rellich}, we have
\begin{equation}\label{eq:weighted-source-dual-bound}
\left|\int_\Omega f\phi\,dx\right|
\leq\frac{4}{(N-4+\alpha)(N-\alpha)}
\bigl\||x|^{\frac{4-\alpha}{2}}f\bigr\|_{L^2(\Omega)}
\|\phi\|_\alpha,
\qquad \phi\in\mathcal H_{\alpha,N}(\Omega).
\end{equation}
Thus $f\in\mathcal H_{\alpha,N}(\Omega)^*$, and the Riesz
representation theorem gives a unique
$\widetilde u\in\mathcal H_{\alpha,N}(\Omega)$ such that
\begin{equation}\label{eq:Riesz-energy-solution}
\langle\widetilde u,\phi\rangle_\alpha
=\int_\Omega f\phi\,dx,
\qquad \phi\in\mathcal H_{\alpha,N}(\Omega).
\end{equation}
Set $\widetilde v:=-|x|^\alpha\Delta\widetilde u$.
Since $4-N<\alpha<2$,
$|x|^{\alpha-4},|x|^\alpha,|x|^{-\alpha}\in L^1(\Omega)$.
H\"older's inequality yields
\begin{equation*}
\|f\|_{L^1(\Omega)}+\|\widetilde v\|_{L^1(\Omega)}
+\bigl\||x|^{-\alpha}\widetilde v\bigr\|_{L^1(\Omega)}
\leq C\left(
\bigl\||x|^{\frac{4-\alpha}{2}}f\bigr\|_{L^2(\Omega)}
+\|\widetilde u\|_\alpha\right).
\end{equation*}
For $\varphi\in C^2(\overline\Omega)$ with
$\varphi|_{\partial\Omega}=0$, we use
\eqref{eq:Riesz-energy-solution}, \eqref{eq:H1-control},
and integration by parts, justified by density, to obtain
\begin{equation*}
\int_\Omega\widetilde v(-\Delta\varphi)\,dx=\int_\Omega f\varphi\,dx,\quad\int_\Omega\widetilde u(-\Delta\varphi)\,dx
=\int_\Omega |x|^{-\alpha}\widetilde v\varphi\,dx.
\end{equation*}
By uniqueness for the Dirichlet problems
\cite[Theorem~2.4]{Veron2004} and
\eqref{eq:green-operator-factorization}, we get
\begin{equation*}
\widetilde v=\mathcal T f,
\qquad
\widetilde u=\mathcal T\bigl(|x|^{-\alpha}\mathcal T f\bigr)
=\mathcal G_\alpha f=u.
\end{equation*}
Substituting $\widetilde u=u$ into
\eqref{eq:Riesz-energy-solution} proves
\eqref{eq:weak-energy-identity}.
\end{proof}

\begin{corollary}\label{cor:nonlinear-source-energy}
Let $C_0>0$, $0<\delta\leq1$, and
$0<\varepsilon<\frac{p_\alpha-2}{2}$.
Suppose that measurable functions $w,f:\Omega\to\mathbb R$ satisfy
\begin{equation}\label{eq:nonlinear-source-bound}
|w(x)|\leq C_0W_\delta(x),
\qquad
|f(x)|\leq
|x|^{-\alpha}|w(x)|^{p_\alpha-1-\varepsilon}
\end{equation}
for a.e. $x\in\Omega$. Then
\eqref{eq:green-data-integrability} and
\eqref{eq:weighted-L2-source-condition} hold. Moreover,
\begin{equation*}
u:=\mathcal G_\alpha f\in\mathcal H_{\alpha,N}(\Omega),
\qquad
\langle u,\phi\rangle_\alpha
=\int_\Omega f\phi\,dx
\quad
\text{for every }\phi\in\mathcal H_{\alpha,N}(\Omega).
\end{equation*}
\end{corollary}

\begin{proof}
By \eqref{eq:W-comparable-U-1} and
\eqref{eq:nonlinear-source-bound},
$|f(x)|\leq C_\delta|x|^{-\alpha}$ a.e. in $\Omega$.
Since $N+4-3\alpha>0$, we have
\begin{equation*}
\int_\Omega |x|^{4-\alpha}|f|^2\,dx
\leq C_\delta\int_\Omega |x|^{4-3\alpha}\,dx<\infty.
\end{equation*}
Choose $s>\frac N2$ with $\alpha s<N$.
Dirichlet regularity and Sobolev embedding yield
\begin{equation*}
\bigl\|\mathcal T(|\cdot|^{-\alpha})\bigr\|_{L^\infty(\Omega)}
\leq C\bigl\||x|^{-\alpha}\bigr\|_{L^s(\Omega)}<\infty.
\end{equation*}
Using \eqref{eq:weighted-green-definition} and Tonelli's theorem,
we obtain
\begin{equation*}
\int_\Omega G_\alpha(x,y)|f(y)|\,dy
\leq C_\delta
\bigl\|\mathcal T(|\cdot|^{-\alpha})\bigr\|_{L^\infty(\Omega)}^2
<\infty,
\qquad x\in\Omega.
\end{equation*}
Thus \eqref{eq:green-data-integrability} and
\eqref{eq:weighted-L2-source-condition} hold.
Proposition~\ref{prop:weak-formulation} yields
$u\in\mathcal H_{\alpha,N}(\Omega)$ and
\eqref{eq:weak-energy-identity}.

Since $f\in L^s(\Omega)$, Dirichlet regularity,
Sobolev embedding, and \eqref{eq:green-operator-factorization} give
\begin{equation*}
\mathcal T f,u\in W^{2,s}(\Omega)\cap C(\overline\Omega),
\qquad
-\Delta u=|x|^{-\alpha}\mathcal T f,
\qquad
u=\mathcal T f=0\quad\text{on }\partial\Omega.
\end{equation*}
Moreover, $\mathcal T f$ is H\"older continuous on $\overline\Omega$.
Then, from Boundary Schauder estimates for
$-\Delta u=|x|^{-\alpha}\mathcal T f$, we conclude that
$u\in C^2$ near $\partial\Omega$ and
$u=\Delta u=0$ on $\partial\Omega$.
\end{proof}

\begin{lemma}\label{lem:regular-part-equation}
Let $H_\alpha(\cdot,0)$ be defined by
\eqref{eq:Green-decomposition-intro}, and define $h(\cdot,0)$ by
\begin{equation}\label{eq:h-laplace}
g(x,0)=\frac{|x|^{2-N}}{(N-2)|\mathbb S^{N-1}|}-h(x,0).
\end{equation}
Then
\begin{equation}\label{eq:H-factor-equation}
-\Delta h(\cdot,0)=0,
\qquad
-\Delta H_\alpha(\cdot,0)=|x|^{-\alpha}h(\cdot,0)
\quad\text{in }\mathcal D'(\Omega),
\end{equation}
and
\begin{equation}\label{eq:H-boundary-data}
\begin{aligned}
H_\alpha(x,0)
&=\kappa_{N,\alpha}|x|^{-(N-4+\alpha)},\\
-|x|^\alpha\Delta H_\alpha(x,0)
&=h(x,0)=\frac{|x|^{2-N}}{(N-2)|\mathbb S^{N-1}|},
\end{aligned}
\qquad x\in\partial\Omega.
\end{equation}
In particular, $L_\alpha H_\alpha(\cdot,0)=0$ in
$\mathcal D'(\Omega)$.
\end{lemma}
\begin{proof}
Since $\alpha<2$, one has
\begin{equation*}
\int_{\partial B_r}
\left(
|x|^{-(N-4+\alpha)}
+\left|\partial_\nu |x|^{-(N-4+\alpha)}\right|
\right)\,dS
=O(r^{2-\alpha})\longrightarrow0
\qquad\text{as }r\downarrow0.
\end{equation*}
By \eqref{eq:weighted-green-definition}, we obtain
\begin{equation*}
\begin{aligned}
-\Delta\bigl(
\kappa_{N,\alpha}|x|^{-(N-4+\alpha)}
\bigr)=\frac{|x|^{2-N-\alpha}}
{(N-2)|\mathbb S^{N-1}|},\quad
-\Delta G_\alpha(x,0)=|x|^{-\alpha}g(x,0)
\end{aligned}
\quad\text{in }\mathcal D'(\Omega).
\end{equation*}
Together with \eqref{eq:Green-decomposition-intro},  \eqref{eq:laplace-green},and
\eqref{eq:h-laplace}, we get
\eqref{eq:H-factor-equation} and
\begin{equation*}
L_\alpha H_\alpha(\cdot,0)
=-\Delta h(\cdot,0)=0
\quad\text{in }\mathcal D'(\Omega).
\end{equation*}
Finally, 
since $G_\alpha(\cdot,0)=g(\cdot,0)=0$ on $\partial\Omega$,
we obtain \eqref{eq:H-boundary-data} from
\eqref{eq:Green-decomposition-intro},
\eqref{eq:h-laplace}, and \eqref{eq:H-factor-equation}.
\end{proof}

\begin{corollary}\label{cor:robin-regularity}
Under the notation of Lemma~\ref{lem:regular-part-equation},
$H_\alpha(\cdot,0)$ extends continuously across $0$.
For every $0<\beta<\min\{1,2-\alpha\}$, there exist
$C_\beta>0$ and
$0<r_\beta<\operatorname{dist}(0,\partial\Omega)$ such that
\begin{equation}\label{eq:H-holder-estimate}
|H_\alpha(x,0)-H_\alpha(0,0)|
\leq C_\beta|x|^\beta,
\qquad x\in B_{r_\beta}(0).
\end{equation}
Moreover, $R_\alpha(0):=H_\alpha(0,0)>0$.
\end{corollary}

\begin{proof}
By \eqref{eq:H-factor-equation}, \eqref{eq:H-boundary-data},
and the maximum principle, we have
$h(\cdot,0)\in C^\infty(\Omega)$ and $h(\cdot,0)>0$ in $\Omega$.
For $0<\beta<\min\{1,2-\alpha\}$, choose $s>1$ with $
\max\{\alpha,0\}<\frac Ns<2-\beta$and $  B_{2r_\beta}(0)\Subset\Omega.$
Interior regularity for \eqref{eq:H-factor-equation} and
Sobolev embedding yield
\begin{equation*}
|x|^{-\alpha}h(\cdot,0)\in L^s(B_{2r_\beta}(0)),
\qquad
H_\alpha(\cdot,0)\in W^{2,s}(B_{r_\beta}(0))
\hookrightarrow C^{0,\beta}(\overline{B_{r_\beta}(0)}),
\end{equation*}
which proves \eqref{eq:H-holder-estimate}.
Since $-\Delta H_\alpha(\cdot,0)=|x|^{-\alpha}h(\cdot,0)\geq0$,
the minimum principle and \eqref{eq:H-boundary-data}  yield
\begin{equation*}
H_\alpha(x,0)\geq
\kappa_{N,\alpha}\min_{z\in\partial\Omega}
|z|^{-(N-4+\alpha)}>0,
\qquad x\in\Omega.
\end{equation*}
Hence, taking $x=0$, we conclude that $R_\alpha(0)>0$.
\end{proof}

By Corollary~\ref{cor:robin-regularity} and
\eqref{eq:H-factor-equation}, we have
\begin{gather*}
H_\alpha(x,0)=R_\alpha(0)+O(|x|^\beta)
\quad\text{as }x\to0,
\qquad 0<\beta<\min\{1,2-\alpha\},\\
-\Delta H_\alpha(\cdot,0)=|x|^{-\alpha}h(\cdot,0),
\qquad
-\Delta h(\cdot,0)=0
\quad\text{in }\mathcal D'(\Omega).
\end{gather*}
For $x=r\theta$, the degree-$j$ Taylor term of $h(\cdot,0)$
has the form $r^jY_j(\theta)$ with $Y_j\in\mathcal Y_j$.
For $r>0$ and $j\geq0$,
\begin{equation}\label{eq:two-scale-mode-inversion}
\begin{aligned}
-\Delta\bigl(r^jY_j(\theta)\bigr)&=0,\\
-\Delta\left(
-\frac{r^{j+2-\alpha}Y_j(\theta)}
{(2-\alpha)(2j+N-\alpha)}
\right)
&=r^{j-\alpha}Y_j(\theta).
\end{aligned}
\end{equation}
We now establish the expansion in powers $r^j$ and
$r^{j+2-\alpha}$ and estimate its remainder.

\begin{proposition}\label{prop:green-two-scale}
There exist sequences $P_j,Q_j\in\mathcal Y_j$, $j\geq0$, such that
for each integer $J\geq1$, there are constants $C_J,r_J>0$ for which
\begin{equation}\label{eq:H-two-scale-first}
H_\alpha(r\theta,0)
=
\sum_{j=0}^{J}r^jP_j(\theta)
+
\sum_{j=0}^{J-1}r^{j+2-\alpha}Q_j(\theta)
+
\mathcal R_J(r\theta),
\qquad 0<r<r_J,
\end{equation}
and
\begin{equation}\label{eq:H-two-scale-remainder}
|\nabla^\ell\mathcal R_J(x)|
\leq
C_J\left(
|x|^{J+1-\ell}
+
|x|^{J+2-\alpha-\ell}
\right),
\qquad
0\leq\ell\leq J,\quad 0<|x|<r_J,
\end{equation}
where
$P_0=R_\alpha(0)$ and
$Q_0=-\frac{h(0,0)}{(2-\alpha)(N-\alpha)}$.
In particular,
\begin{equation*}
H_\alpha(x,0)
=
R_\alpha(0)
+
|x|P_1\left(\frac{x}{|x|}\right)
-
\frac{h(0,0)}{(2-\alpha)(N-\alpha)}
|x|^{2-\alpha}
+
O\left(|x|^2+|x|^{3-\alpha}\right)
\quad\text{as }x\to0.
\end{equation*}
\end{proposition}

\begin{proof}
Choose $\rho>0$ such that $\overline{B_{2\rho}(0)}\subset\Omega$.
Since $h(\cdot,0)$ is harmonic in $B_{2\rho}(0)$, we write
\begin{equation}\label{eq:h-solid-harmonic-expansion}
h(r\theta,0)
=\sum_{j=0}^{\infty}r^j\mathfrak b_j(\theta),
\qquad \mathfrak b_j\in\mathcal Y_j,
\qquad \mathfrak b_0=h(0,0),
\end{equation}
with convergence in $C^k(\overline{B_\rho(0)})$ for every integer
$k\geq0$. Define
\begin{equation*}
Q_j(\theta)
:=-\frac{\mathfrak b_j(\theta)}{(2-\alpha)(2j+N-\alpha)},
\qquad
\mathcal Q(r\theta)
:=\sum_{j=0}^{\infty}r^{j+2-\alpha}Q_j(\theta).
\end{equation*}
By \eqref{eq:h-solid-harmonic-expansion} and
$(2-\alpha)(2j+N-\alpha)>0$,
\begin{equation}\label{eq:Q-series-tail}
\mathcal Q\in C^\infty(B_\rho(0)\setminus\{0\}),
\qquad
\mathcal Q(x)=O(|x|^{2-\alpha})
\quad\text{as }x\to0,
\end{equation}
and, for every integer $J\geq1$,
\begin{equation}\label{eq:Q-series-remainder}
\left|\nabla^\ell\left[
\mathcal Q(x)-\sum_{j=0}^{J-1}
|x|^{j+2-\alpha}Q_j\left(\frac{x}{|x|}\right)
\right]\right|
\leq C_J|x|^{J+2-\alpha-\ell},
\qquad 0\leq\ell\leq J,\quad 0<|x|<\rho.
\end{equation}
By \eqref{eq:two-scale-mode-inversion}, we obtain
\begin{equation}\label{eq:Q-series-equation}
-\Delta\mathcal Q(x)=|x|^{-\alpha}h(x,0),
\qquad x\in B_\rho(0)\setminus\{0\}.
\end{equation}
Set $\mathcal Q(0)=0$ and $A(x):=H_\alpha(x,0)-\mathcal Q(x)$.
From \eqref{eq:H-factor-equation}, \eqref{eq:Q-series-equation},
\eqref{eq:Q-series-tail}, and Corollary~\ref{cor:robin-regularity}, we have
\begin{equation*}
-\Delta A=0\quad\text{in }B_\rho(0)\setminus\{0\},
\qquad A\in L^\infty(B_\rho(0)).
\end{equation*}
By the removable singularity theorem, $A$ is harmonic in
$B_\rho(0)$. Expanding $A$ at $0$, we obtain a sequence
$P_j\in\mathcal Y_j$, $j\geq0$, such that, for every integer
$J\geq1$ and some $0<r_J<\rho$,
\begin{equation}\label{eq:A-harmonic-expansion}
\left|\nabla^\ell\left[
A(x)-\sum_{j=0}^{J}|x|^jP_j\left(\frac{x}{|x|}\right)
\right]\right|
\leq C_J|x|^{J+1-\ell},
\qquad 0\leq\ell\leq J,\quad 0<|x|<r_J.
\end{equation}
Since $\mathcal Q(0)=0$ and $\mathfrak b_0=h(0,0)$,
\begin{equation*}
P_0=A(0)=H_\alpha(0,0)=R_\alpha(0),
\qquad
Q_0=-\frac{h(0,0)}{(2-\alpha)(N-\alpha)}.
\end{equation*}
Define $\mathcal R_J$ by \eqref{eq:H-two-scale-first}.
Combining $H_\alpha=A+\mathcal Q$ with
\eqref{eq:Q-series-remainder} and \eqref{eq:A-harmonic-expansion},
we obtain \eqref{eq:H-two-scale-remainder}. Hence,
taking $J=1$, we get that the final expansion.
\end{proof}

\section{Weighted mapping and blow-up estimates}\label{sec:appendix-map}This appendix provides the weighted Green estimates,
compactness properties, and neck estimates used in the proofs of
Proposition~\ref{prop:linear-invertibility} and
Theorem~\ref{thm:nondeg-local-unique}.
We begin with the uniform boundedness of
$\mathcal G_\alpha:Y_\delta\to X_\delta$ and the compactness
of $\mathcal K_{\delta,\varepsilon}$ on $X_\delta$.

\begin{lemma}\label{lem:green-map}
There exists $C>0$, independent of $0<\delta<\delta_*$,
such that, for every $h\in Y_\delta$,
$\mathcal G_\alpha h\in X_\delta$ and
\begin{equation}\label{eq:basic-green-map}
\|\mathcal G_\alpha h\|_{*,\delta}
\leq C\|h\|_{**,\delta}.
\end{equation}
Moreover, for each fixed $\delta>0$ and
$0\leq\varepsilon<\frac{p_\alpha-2}{2}$, the operator
\begin{equation*}
\mathcal K_{\delta,\varepsilon}\phi
:=
\mathcal G_\alpha\left[
(p_\alpha-1-\varepsilon)|x|^{-\alpha}
(P_\Omega U_\delta)^{p_\alpha-2-\varepsilon}\phi
\right]
\end{equation*}
is compact from $X_\delta$ to $X_\delta$.
\end{lemma}

\begin{proof}
Since $\alpha<2$, choose $s>\frac N2$ with $\alpha s<N$, so that
$|x|^{-\alpha}\in L^s(\Omega)$.
For $f\in L^s(\Omega)$, Dirichlet regularity, Sobolev embedding,
and \eqref{eq:green-operator-factorization} yield
\begin{equation}\label{eq:appendix-Green-regularity}
\begin{aligned}
\|\mathcal G_\alpha f\|_{W^{2,s}(\Omega)}
+\|\mathcal G_\alpha f\|_{L^\infty(\Omega)}
\leq C\bigl\||x|^{-\alpha}\mathcal T f\bigr\|_{L^s(\Omega)}\leq C\|\mathcal T f\|_{L^\infty(\Omega)}
\leq C\|f\|_{L^s(\Omega)},
\end{aligned}
\end{equation}
with $\mathcal G_\alpha f=0$ on $\partial\Omega$.
Taking $f=1$ gives $\|\mathcal G_\alpha1\|_{L^\infty(\Omega)}\leq C$.

For fixed $\delta>0$, $Q_\delta\in L^s(\Omega)$ and
$|h|\leq\|h\|_{**,\delta}Q_\delta$ imply
$h\in L^s(\Omega)$ and $\mathcal G_\alpha h\in X_\delta$.
By \eqref{eq:Qdelta} and \eqref{eq:W-comparable-U-1},
\begin{equation*}
Q_\delta
\leq C|x|^{-\alpha}U_\delta^{p_\alpha-1}
+\delta^{\frac{N-4+\alpha}{2}},
\qquad 0<\delta<\delta_*,
\end{equation*}
with $C$ independent of $\delta$.
Using the positivity of $G_\alpha$, \eqref{eq:projection-Green} 
and $P_\Omega U_\delta\leq U_\delta$, we obtain
\begin{equation*}
\begin{aligned}
|\mathcal G_\alpha h(x)|
&\leq\|h\|_{**,\delta}
\int_\Omega G_\alpha(x,y)Q_\delta(y)\,dy\\
&\leq C\|h\|_{**,\delta}
\left[P_\Omega U_\delta(x)
+\delta^{\frac{N-4+\alpha}{2}}(\mathcal G_\alpha1)(x)\right]\\
&\leq C\|h\|_{**,\delta}W_\delta(x),
\end{aligned}
\end{equation*}
which proves \eqref{eq:basic-green-map}.

Fix $\delta>0$ and $0\leq\varepsilon<\frac{p_\alpha-2}{2}$.
Let $\{\phi_n\}\subset X_\delta$ satisfy
$\sup_n\|\phi_n\|_{*,\delta}\leq1$, and set
$\psi_n:=\mathcal K_{\delta,\varepsilon}\phi_n$.
Since $|\phi_n|\leq W_\delta$,
$P_\Omega U_\delta,W_\delta\in L^\infty(\Omega)$, and
$p_\alpha-2-\varepsilon>0$, \eqref{eq:appendix-Green-regularity} gives
\begin{equation*}
\|\psi_n\|_{W^{2,s}(\Omega)}
\leq C\left\|
(p_\alpha-1-\varepsilon)|x|^{-\alpha}
(P_\Omega U_\delta)^{p_\alpha-2-\varepsilon}\phi_n
\right\|_{L^s(\Omega)}\leq C_{\delta,\varepsilon}.
\end{equation*}
By the compact embedding $W^{2,s}(\Omega)\Subset C(\overline\Omega)$
and $\psi_n=0$ on $\partial\Omega$, we may pass to a subsequence such that
\begin{equation*}
\psi_n\longrightarrow\psi
\quad\text{in }C(\overline\Omega),
\qquad \psi\in X_\delta.
\end{equation*}
Since $W_\delta\geq\delta^{\frac{N-4+\alpha}{2}}>0$,
\begin{equation*}
\|\psi_n-\psi\|_{*,\delta}
\leq\delta^{-\frac{N-4+\alpha}{2}}
\|\psi_n-\psi\|_{L^\infty(\Omega)}
\longrightarrow0.
\end{equation*}
Hence $\mathcal K_{\delta,\varepsilon}$ is compact on $X_\delta$.
\end{proof}

\begin{lemma}\label{lem:inner-removability}
Let $w$ satisfy
\begin{equation}\label{eqn:L-alpha-1}
L_\alpha w
=
(p_\alpha-1)|x|^{-\alpha}U^{p_\alpha-2}w
\quad\text{in }\mathcal D'(\mathbb R^N\setminus\{0\}),
\end{equation}
and suppose that
\begin{equation}\label{eq:whole-linear-pointwise}
|w(x)|\leq CU(x),
\qquad x\in\mathbb R^N\setminus\{0\}.
\end{equation}
Then $w\in\mathcal D_\alpha^{2,2}(\mathbb R^N)$ and
$\mathcal L_0w=0$ in $\mathcal D'(\mathbb R^N)$.
\end{lemma}

\begin{proof}
Interior elliptic regularity for \eqref{eqn:L-alpha-1}  yields
$w\in C^\infty(\mathbb R^N\setminus\{0\})$.
Set $z=-|x|^\alpha\Delta w$. Then
\begin{equation}\label{eq:removability-poisson-system}
-\Delta z=(p_\alpha-1)|x|^{-\alpha}U^{p_\alpha-2}w,
\qquad
-\Delta w=|x|^{-\alpha}z
\quad\text{in }\mathbb R^N\setminus\{0\}.
\end{equation}
Let $A=\{y:\frac14<|y|<4\}$ and
$A'=\{y:\frac12<|y|<2\}$. For $\lambda>0$, define
\begin{equation*}
w_\lambda(y):=
\begin{cases}
w(\lambda y),&0<\lambda\leq1,\\
\lambda^{N-4+\alpha}w(\lambda y),&\lambda\geq1.
\end{cases}
\end{equation*}
Substituting $x=\lambda y$ in \eqref{eqn:L-alpha-1}, we obtain
\begin{equation*}
\Delta_y\bigl(|y|^\alpha\Delta_y w_\lambda\bigr)
=(p_\alpha-1)\lambda^{2(2-\alpha)}
|y|^{-\alpha}U(\lambda y)^{p_\alpha-2}w_\lambda
\quad\text{in }A.
\end{equation*}
{
By \eqref{eq:Udelta}, \eqref{eq:whole-linear-pointwise}, and
the definition of $w_\lambda$, we obtain
\begin{equation*}
\sup_{\lambda>0}\|w_\lambda\|_{L^\infty(A)}\leq C.
\end{equation*}
Since $\frac14<|y|<4$ for $y\in A$, \eqref{eq:Udelta} also gives
\begin{equation*}
\lambda^{2(2-\alpha)}U(\lambda y)^{p_\alpha-2}
=C_{N,\alpha}^{p_\alpha-2}
\frac{\lambda^{2(2-\alpha)}}
{\bigl(1+\lambda^{2-\alpha}|y|^{2-\alpha}\bigr)^4}
\leq C_A,
\qquad y\in A,\quad\lambda>0.
\end{equation*}
}
Interior $W^{4,p}$ estimates with $p>N$ and Sobolev embedding yield
\begin{equation*}
\sup_{\lambda>0}\|w_\lambda\|_{C^2(\overline{A'})}\leq C.
\end{equation*}
Taking $\lambda=|x|$ and $y={\frac{x}{|x|}}$, we obtain
\begin{equation}\label{eq:removability-derivative-bounds}
|\nabla^j w(x)|\leq C
\begin{cases}
|x|^{-j},&0<|x|\leq1,\\
|x|^{-(N-4+\alpha)-j},&|x|\geq1,
\end{cases}
\qquad j=0,1,2,
\end{equation}
and hence
\begin{equation}\label{eq:z-growth}
|z(x)|\leq C
\begin{cases}
|x|^{-(2-\alpha)},&0<|x|\leq1,\\
|x|^{2-N},&|x|\geq1.
\end{cases}
\end{equation}
By \eqref{eq:Udelta}, \eqref{eq:whole-linear-pointwise}, and
\eqref{eq:z-growth},
\begin{equation*}
\left|(p_\alpha-1)|x|^{-\alpha}U^{p_\alpha-2}w\right|
\leq C|x|^{-\alpha},
\qquad
\bigl||x|^{-\alpha}z\bigr|\leq C|x|^{-2},
\qquad 0<|x|\leq1.
\end{equation*}
Since $\alpha<2<N$, $|x|^{-\alpha},|x|^{-2}\in L^1(B_1(0))$.
For $0<\eta<\frac12$, choose $\chi_\eta\in C^\infty(\mathbb R^N)$
with $0\leq\chi_\eta\leq1$,
$\chi_\eta=0$ on $B_\eta$, $\chi_\eta=1$ outside $B_{2\eta}$,
and $|\nabla^j\chi_\eta|\leq C\eta^{-j}$ for $j=1,2$.
Using \eqref{eq:whole-linear-pointwise} and \eqref{eq:z-growth},
we obtain, for every $\varphi\in C_c^\infty(\mathbb R^N)$,
\begin{equation*}
\begin{aligned}
\left|\int_{\mathbb R^N}
z\,\Delta\bigl((1-\chi_\eta)\varphi\bigr)\,dx\right|
&\leq C_\varphi\eta^{N-4+\alpha},\\
\left|\int_{\mathbb R^N}
w\,\Delta\bigl((1-\chi_\eta)\varphi\bigr)\,dx\right|
&\leq C_\varphi\eta^{N-2}.
\end{aligned}
\end{equation*}
Since $N-4+\alpha>0$, testing \eqref{eq:removability-poisson-system}
with $\chi_\eta\varphi$ and letting $\eta\downarrow0$ gives
\begin{equation*}
-\Delta z=(p_\alpha-1)|x|^{-\alpha}U^{p_\alpha-2}w,
\qquad
-\Delta w=|x|^{-\alpha}z
\quad\text{in }\mathcal D'(\mathbb R^N).
\end{equation*}
Thus $|x|^\alpha\Delta w=-z$ almost everywhere and
$\mathcal L_0w=0$ in $\mathcal D'(\mathbb R^N)$.

For $R>2$, choose
$\chi_{\eta,R}\in C_c^\infty(\mathbb R^N\setminus\{0\})$
with $0\leq\chi_{\eta,R}\leq1$, equal to $1$ for
$2\eta\leq|x|\leq R$ and $0$ for $|x|\leq\eta$ or $|x|\geq2R$,
and satisfying, for $j=1,2$,
\begin{equation*}
|\nabla^j\chi_{\eta,R}(x)|\leq
\begin{cases}
C\eta^{-j},&\eta<|x|<2\eta,\\
CR^{-j},&R<|x|<2R.
\end{cases}
\end{equation*}
Then $\chi_{\eta,R}w\in C_c^\infty(\mathbb R^N\setminus\{0\})$.
By the product rule and \eqref{eq:removability-derivative-bounds},
\begin{equation*}
\begin{aligned}
\int_{\mathbb R^N}|x|^\alpha
\left|\Delta(w-\chi_{\eta,R}w)\right|^2\,dx
&\leq C\left(
\int_0^{2\eta}r^{N-5+\alpha}\,dr
+\int_R^\infty r^{-N+3-\alpha}\,dr
\right)\\
&\leq C\left(
\eta^{N-4+\alpha}+R^{-(N-4+\alpha)}
\right)\longrightarrow0
\end{aligned}
\end{equation*}
as $\eta\downarrow0$ and $R\to\infty$.
Therefore $w\in\mathcal D_\alpha^{2,2}(\mathbb R^N)$.
\end{proof}

\begin{lemma}\label{lem:inner-pointwise-compactness}
Let $R>0$ and $\alpha_+:=\max\{\alpha,0\}$. Suppose that
$\varphi_n$, $\psi_n$, and $F_n$ satisfy
\begin{equation*}
-\Delta\psi_n=F_n,
\qquad
-\Delta\varphi_n=|y|^{-\alpha}\psi_n
\quad\text{in }\mathcal D'(B_{2R}(0)),
\end{equation*}
and
\begin{equation}\label{eq:local-inner-compactness-assumptions}
\sup_n\left(
\|\varphi_n\|_{L^\infty(B_{2R}(0))}
+
\|\psi_n\|_{L^1(B_{2R}(0))}
+
\bigl\||y|^{\alpha_+}F_n\bigr\|_{L^\infty(B_{2R}(0))}
\right)<\infty.
\end{equation}
Then, for every
$0<\beta<\min\{1,2-\alpha\}$,
\begin{equation}\label{eq:local-inner-holder-bound}
\sup_n\|\varphi_n\|_{C^{0,\beta}(\overline{B_R(0)})}<\infty.
\end{equation}
If, in addition,
$\varphi_n\to\varphi$ in
$C_{\mathrm{loc}}(B_{2R}(0)\setminus\{0\})$,
then $\varphi$ extends uniquely to a continuous function on
$\overline{B_R(0)}$ and
\begin{equation*}
\|\varphi_n-\varphi\|_{L^\infty(B_R(0))}\longrightarrow0.
\end{equation*}
\end{lemma}

\begin{proof}
Fix $0<\beta<\min\{1,2-\alpha\}$. Since $\alpha_+<2-\beta$,
choose $s>1$ such that $\frac{N}{2-\beta}<s$ and $ \alpha_+s<N.$
By \eqref{eq:local-inner-compactness-assumptions},
\begin{equation*}
\sup_n\|F_n\|_{L^s(B_{2R}(0))}^s
\leq C\int_0^{2R}r^{N-1-\alpha_+s}\,dr<\infty.
\end{equation*}
Applying interior $W^{2,s}$ estimates to $-\Delta\psi_n=F_n$
and using $s>\frac N2$, we obtain
\begingroup\small
\begin{equation}\label{eq:inner-psi-uniform-bound}
\begin{aligned}
&\sup_n\|\psi_n\|_{L^\infty(B_{\frac{3R}{2}}(0))}
\leq C\sup_n\|\psi_n\|_{W^{2,s}(B_{\frac{3R}{2}}(0))}\leq C_{R,\beta}\sup_n\left(
\|F_n\|_{L^s(B_{2R}(0))}
+\|\psi_n\|_{L^1(B_{2R}(0))}
\right)\leq C_{R,\beta}.
\end{aligned}
\end{equation}
\endgroup
Since $|y|^{-\alpha}\leq C_R|y|^{-\alpha_+}$ on
$B_{\frac{3R}{2}}(0)$, \eqref{eq:inner-psi-uniform-bound} gives
\begin{equation*}
\sup_n\bigl\||y|^{-\alpha}\psi_n\bigr\|_{L^s(B_{\frac{3R}{2}}(0))}
\leq C_{R,\beta}
\bigl\||y|^{-\alpha_+}\bigr\|_{L^s(B_{\frac{3R}{2}}(0))}
\leq C_{R,\beta}.
\end{equation*}
Applying interior $W^{2,s}$ estimates to
$-\Delta\varphi_n=|y|^{-\alpha}\psi_n$ and using
\eqref{eq:local-inner-compactness-assumptions}, we obtain
\begin{equation*}
\begin{aligned}
&\sup_n\|\varphi_n\|_{W^{2,s}(B_R(0))}\\
&\quad\leq C_{R,\beta}\sup_n\left(
\bigl\||y|^{-\alpha}\psi_n\bigr\|_{L^s(B_{\frac{3R}{2}}(0))}
+\|\varphi_n\|_{L^1(B_{\frac{3R}{2}}(0))}
\right)\leq C_{R,\beta}.
\end{aligned}
\end{equation*}
Since $2-\frac Ns>\beta$, Sobolev--Morrey embedding yields
\eqref{eq:local-inner-holder-bound}.

By \eqref{eq:local-inner-holder-bound} and the Arzel\`a--Ascoli theorem,
$\{\varphi_n\}$ is relatively compact in $C(\overline{B_R(0)})$.
If $\varphi_n\to\varphi$ in
$C_{\mathrm{loc}}(B_{2R}(0)\setminus\{0\})$, every subsequential limit
is a continuous extension of $\varphi$ to $\overline{B_R(0)}$.
Such an extension is unique because
$\overline{B_R(0)}\setminus\{0\}$ is dense in $\overline{B_R(0)}$.
We retain the notation $\varphi$ for this extension and conclude that
\begin{equation*}
\|\varphi_n-\varphi\|_{L^\infty(B_R(0))}\longrightarrow0.
\end{equation*}

\end{proof}

We next introduce $f_n$ and $\widetilde f_n$
for the blow-up analysis.
For $0<\delta_n<1$ and $0<\varepsilon_n<\frac{p_\alpha-2}{2}$,
let $b_n:\Omega\to[0,\infty)$ and $z_n:\Omega\to\mathbb R$
be measurable. Set $\Omega_n:=\delta_n^{-1}\Omega$ and define
\begin{equation}\label{eq:scaled-linear-source}
f_n(x):=
|x|^{-\alpha}b_n(x)^{p_\alpha-2-\varepsilon_n}z_n(x),
\qquad
\widetilde f_n(y):=
\delta_n^{\frac{N+4-\alpha}{2}}f_n(\delta_n y),
\quad y\in\Omega_n.
\end{equation}
The following lemma establishes uniform $L^1$ bounds and tightness
for $\widetilde f_n$.

\begin{lemma}\label{lem:scaled-source-tightness}
For $\Omega_n=\delta_n^{-1}\Omega$ and $\widetilde f_n$ defined by
\eqref{eq:scaled-linear-source}, the following assertions hold.
\begin{enumerate}[label=\textup{(\roman*)}]
\item Suppose that $\delta_n,\varepsilon_n\to0$,
$\varepsilon_n|\log\delta_n|\to0$, and
\begin{equation*}
b_n+|z_n|\leq C_0W_{\delta_n}
\quad\text{a.e. in }\Omega,
\end{equation*}
for some $C_0>0$ independent of $n$. Then
\begin{align}
\sup_n\int_{\Omega_n}|\widetilde f_n(y)|\,dy
&<\infty,
\notag\\
\sup_n\int_{\Omega_n}(1+|y|)^{2-N}|\widetilde f_n(y)|\,dy
&<\infty,
\notag\\
\lim_{R\to\infty}\limsup_{n\to\infty}
\int_{\Omega_n\setminus B_R(0)}|\widetilde f_n(y)|\,dy
&=0.
\label{eq:scaled-source-tightness}
\end{align}

\item For $h_n\in Y_{\delta_n}$, define
\begin{equation*}
\widetilde h_n(y):=
\delta_n^{\frac{N+4-\alpha}{2}}h_n(\delta_n y),
\qquad y\in\Omega_n.
\end{equation*}
Then
\begin{equation}\label{eq:scaled-Y-source}
\int_{\Omega_n}\bigl[1+(1+|y|)^{2-N}\bigr]
|\widetilde h_n(y)|\,dy
\leq C\|h_n\|_{**,\delta_n},
\end{equation}
where $C>0$ is independent of $n$ and $h_n$.

\item For $\chi_\delta$ defined by \eqref{eq:chi-definition},
\begin{equation}\label{eq:scaled-kernel-source}
\delta^{\frac{N+4-\alpha}{2}}\chi_\delta(\delta y)
=|y|^{-\alpha}U(y)^{p_\alpha-2}Z_0(y),
\qquad \delta>0,\quad y\ne0.
\end{equation}
Moreover,
\begin{equation*}
|y|^{-\alpha}U^{p_\alpha-2}Z_0
\in L^1(\mathbb R^N)
\cap L^1\bigl(\mathbb R^N,(1+|y|)^{2-N}\,dy\bigr),
\end{equation*}
and
\begin{equation}\label{eq:kernel-source-starstar}
\sup_{0<\delta\leq1}\|\chi_\delta\|_{**,\delta}\leq C.
\end{equation}
\end{enumerate}
\end{lemma}

\begin{proof}
For \textup{(i)}, \eqref{eq:Udelta} and the boundedness of $\Omega$
yield $U_{\delta_n}\geq c_\Omega\delta_n^{\frac{N-4+\alpha}{2}}$.
Since $\varepsilon_n|\log\delta_n|\to0$,  one has
\begin{equation*}
U_{\delta_n}^{-\varepsilon_n}
\leq C\delta_n^{-\frac{(N-4+\alpha)\varepsilon_n}{2}}
\leq C.
\end{equation*}
Using $b_n+|z_n|\leq C_0W_{\delta_n}$,
\eqref{eq:W-comparable-U-1}, and \eqref{eq:scaled-linear-source},
we obtain
\begin{equation*}
|\widetilde f_n(y)|\leq C\delta_n^{\frac{N+4-\alpha}{2}}
|\delta_n y|^{-\alpha}U_{\delta_n}(\delta_n y)^{p_\alpha-1}=C|y|^{-\alpha}U(y)^{p_\alpha-1},
\qquad\text{a.e. }y\in\Omega_n.
\end{equation*}
By the definition of $M$ and Lemma~\ref{lem:tail-mass}, we infer that $\sup_n\int_{\Omega_n}|\widetilde f_n|\,dy\leq CM$ and
\begin{equation*}
\sup_n\int_{\Omega_n\setminus B_R}|\widetilde f_n|\,dy
\leq C\int_R^\infty r^{-1-2(2-\alpha)}\,dr
\leq CR^{-2(2-\alpha)}\longrightarrow0
\quad(R\to\infty).
\end{equation*}
Together with $(1+|y|)^{2-N}\leq1$, this proves \textup{(i)}.

For \textup{(ii)}, \eqref{eq:Qdelta},
\eqref{eq:W-comparable-U-1}, and \eqref{eq:Udelta} imply
\begin{equation*}
\delta_n^{\frac{N+4-\alpha}{2}}Q_{\delta_n}(\delta_n y)
\leq C|y|^{-\alpha}U(y)^{p_\alpha-1}+\delta_n^N.
\end{equation*}
Since $|h_n|\leq\|h_n\|_{**,\delta_n}Q_{\delta_n}$ and
$\delta_n^N|\Omega_n|=|\Omega|$, we have
\begin{equation*}
\begin{aligned}
\int_{\Omega_n}\bigl[1+(1+|y|)^{2-N}\bigr]
|\widetilde h_n(y)|\,dy\leq
2\|h_n\|_{**,\delta_n}\int_{\Omega_n}
\delta_n^{\frac{N+4-\alpha}{2}}Q_{\delta_n}(\delta_n y)\,dy
\leq C(M+|\Omega|)\|h_n\|_{**,\delta_n}.
\end{aligned}
\end{equation*}
This proves \eqref{eq:scaled-Y-source}.

For \textup{(iii)}, substituting \eqref{eq:Udelta} and
$Z_\delta(\delta y)=\delta^{-\frac{N-4+\alpha}{2}}Z_0(y)$
into \eqref{eq:chi-definition} gives
\eqref{eq:scaled-kernel-source}.
Using $|Z_0|\leq CU$ and $|Z_\delta|\leq CU_\delta$, we obtain
\begin{equation*}
\int_{\mathbb R^N}\bigl[1+(1+|y|)^{2-N}\bigr]
|y|^{-\alpha}U^{p_\alpha-2}|Z_0|\,dy
\leq CM
\end{equation*}
and
\begin{equation*}
|\chi_\delta|
\leq C|x|^{-\alpha}U_\delta^{p_\alpha-1}
\leq CQ_\delta,
\qquad 0<\delta\leq1.
\end{equation*}
Hence \eqref{eq:kernel-source-starstar} holds, completing the proof.
\end{proof}

\begin{lemma}\label{lem:neck-blowup}
Assume $N\geq5$ and $4-N<\alpha<2$.
Let $\delta_n\to0^+$ and fix $\nu,\rho_0>0$ with
$B_{4\rho_0}\Subset\Omega$.
Suppose that $\phi_n\in C(\overline\Omega)$,
$h_n\in Y_{\delta_n}$, and measurable functions $a_n$ satisfy
\begin{equation}\label{eq:appendix-neck-equation}
L_\alpha\phi_n=a_n\phi_n+h_n
\quad\text{in }\mathcal D'\bigl(
B_{2\rho_0}\setminus\overline{B_{\delta_n}}\bigr),
\end{equation}
and
\begin{equation*}
\begin{gathered}
\|\phi_n\|_{*,\delta_n}\leq1,
\qquad \|h_n\|_{**,\delta_n}\longrightarrow0,\\
|a_n(x)|\leq C|x|^{\alpha-4}
\left(\frac{\delta_n}{|x|}\right)^\nu
\quad\text{for a.e. }x\in
B_{2\rho_0}\setminus\overline{B_{\delta_n}},
\end{gathered}
\end{equation*}
where $C$ is independent of $n$. If
\begin{align}
\lim_{R\to\infty}\limsup_{n\to\infty}
\sup_{\frac{R\delta_n}{2}<|x|<4R\delta_n}
\frac{|\phi_n(x)|}{W_{\delta_n}(x)}
&=0,
\label{eq:appendix-inner-boundary}\\
\lim_{\rho\downarrow0}\limsup_{n\to\infty}
\sup_{\frac{\rho}{4}<|x|<2\rho}
\frac{|\phi_n(x)|}{W_{\delta_n}(x)}
&=0,
\label{eq:appendix-outer-boundary}
\end{align}
then
\begin{equation}\label{eq:appendix-neck-conclusion}
\lim_{\rho\downarrow0}\lim_{R\to\infty}
\limsup_{n\to\infty}
\sup_{4R\delta_n<|x|<\frac{\rho}{4}}
\frac{|\phi_n(x)|}{W_{\delta_n}(x)}=0.
\end{equation}
\end{lemma}

\begin{proof}
Suppose that \eqref{eq:appendix-neck-conclusion} fails.
By \eqref{eq:appendix-inner-boundary} and
\eqref{eq:appendix-outer-boundary}, after passing to a subsequence,
we can choose $R_n\to\infty$, $\rho_n\downarrow0$, and $x_n$ such that
\begin{equation*}
R_n\delta_n=o(\rho_n),\qquad
4R_n\delta_n<r_n:=|x_n|<\frac{\rho_n}{4},\qquad
\frac{|\phi_n(x_n)|}{W_{\delta_n}(x_n)}\geq\eta_0>0,
\end{equation*}
and
\begin{equation}\label{eq:neck-endpoint-smallness}
\sup_{\frac{R_n\delta_n}{2}<|x|<4R_n\delta_n}
\frac{|\phi_n|}{W_{\delta_n}}
+\sup_{\frac{\rho_n}{4}<|x|<2\rho_n}
\frac{|\phi_n|}{W_{\delta_n}}\longrightarrow0.
\end{equation}
Define
\begin{equation*}
\widehat\phi_n(y):=\frac{\phi_n(r_ny)}{W_{\delta_n}(r_n)},
\qquad
\widehat a_n(y):=r_n^{4-\alpha}a_n(r_ny),
\qquad
\widehat h_n(y):=\frac{r_n^{4-\alpha}h_n(r_ny)}{W_{\delta_n}(r_n)}.
\end{equation*}
By \eqref{eq:appendix-neck-equation},
\begin{equation*}
L_\alpha\widehat\phi_n
=\widehat a_n\widehat\phi_n+\widehat h_n
\quad\text{in }\mathcal D'\bigl(
B_{\frac{2\rho_0}{r_n}}\setminus\overline{B_{\frac{\delta_n}{r_n}}}
\bigr).
\end{equation*}
From \eqref{eq:Udelta}, \eqref{eq:Wdelta}, and
\eqref{eq:Qdelta}  , for $\frac{\delta_n}{r_n}<|y|<\frac{2\rho_0}{r_n}$, we obtain
\begin{align}
|\widehat\phi_n(y)|
&\leq C|y|^{-(N-4+\alpha)},
\label{eq:neck-weight-ratio-global}\\
|\widehat a_n(y)|
&\leq C\left(\frac{\delta_n}{r_n}\right)^\nu
|y|^{\alpha-4-\nu},
\label{eq:neck-rescaled-potential}\\
|\widehat h_n(y)|
&\leq C\|h_n\|_{**,\delta_n}
\left[\left(\frac{\delta_n}{r_n}\right)^{2(2-\alpha)}
|y|^{-N-2(2-\alpha)}+r_n^N\right],
\label{eq:neck-rescaled-source}
\end{align}
with the last two inequalities understood almost everywhere.
Since ${\frac{\delta_n}{r_n}}\to0$ and $r_n\to0$, interior $W^{4,p}$
estimates with $p>N$ give, after passing to a subsequence,
\begin{equation}\label{eq:neck-limit-convergence}
\widehat\phi_n\longrightarrow\widehat\phi
\quad\text{in }C^3_{\mathrm{loc}}(\mathbb R^N\setminus\{0\}),
\qquad \frac{x_n}{r_n}\longrightarrow y_0\in\mathbb S^{N-1}.
\end{equation}
Thus
\begin{equation*}
L_\alpha\widehat\phi=0\quad\text{in }\mathbb R^N\setminus\{0\},
\qquad |\widehat\phi(y)|\leq C|y|^{-(N-4+\alpha)},
\qquad |\widehat\phi(y_0)|\geq\eta_0.
\end{equation*}
For $Y_j\in\mathcal Y_j$, we have
\begin{equation}\label{eq:neck-indicial-polynomial}
\begin{aligned}
L_\alpha(r^\gamma Y_j)
={}&[\gamma(\gamma+N-2)-j(j+N-2)]\\
&\times[(\gamma+\alpha-2)(\gamma+\alpha+N-4)-j(j+N-2)]
r^{\gamma+\alpha-4}Y_j,
\end{aligned}
\end{equation} and the coefficient of $r^{\gamma+\alpha-4}Y_j$ in
\eqref{eq:neck-indicial-polynomial} vanishes precisely when $
\gamma\in
\big\{
j,\ j+2-\alpha,\ 2-N-j,\ -(N-4+\alpha)-j
\big\}.$
By \eqref{eq:neck-indicial-polynomial} and
$|\widehat\phi(y)|\leq C|y|^{-(N-4+\alpha)}$,
the spherical harmonic expansion of $\widehat\phi$ reduces to
\begin{equation}\label{eq:neck-limit-fundamental-mode}
\widehat\phi(y)=c|y|^{-(N-4+\alpha)}.
\end{equation}
Write
\begin{equation*}
\overline f(r):=\frac1{|\mathbb S^{N-1}|}
\int_{\mathbb S^{N-1}}f(r\theta)\,d\theta,
\qquad
\mathcal J_n(r):=r^{N-1}\frac d{dr}
\overline{-|y|^\alpha\Delta\widehat\phi_n}(r).
\end{equation*}
By \eqref{eq:appendix-neck-equation} and
\eqref{eq:neck-weight-ratio-global}--\eqref{eq:neck-rescaled-source},
\begin{equation}\label{eq:neck-flux-variation}
\begin{aligned}
-\mathcal J_n'(r)
&=r^{N-1}\overline{\widehat a_n\widehat\phi_n+\widehat h_n}(r)
\quad\text{for a.e. }r,\\
\int_{\frac{R_n\delta_n}{r_n}}^{\frac{\rho_n}{r_n}}
|\mathcal J_n'(r)|\,dr
&\leq CR_n^{-\nu}
+C\|h_n\|_{**,\delta_n}
\left(R_n^{-2(2-\alpha)}+\rho_n^N\right)
\longrightarrow0.
\end{aligned}
\end{equation}
For $t\in\{R_n\delta_n,\rho_n\}$, set
$\phi_n^{(t)}(y):={\frac{\phi_n(ty)}{W_{\delta_n}(t)}}$.
By \eqref{eq:neck-endpoint-smallness} and
\eqref{eq:Wdelta}, we infer that
$\|\phi_n^{(t)}\|_{L^\infty(A_{\frac12,2})}\to0$.
Applying interior $W^{4,p}$ estimates to
\eqref{eq:appendix-neck-equation} with $x=ty$, one has
\begin{equation*}
\begin{aligned}
\|\phi_n^{(t)}\|_{C^3(\overline{A_{\frac34,\frac32}})}\leq C\|\phi_n^{(t)}\|_{L^\infty(A_{\frac12,2})}+C\|h_n\|_{**,\delta_n}
\left[\left(\frac{\delta_n}{t}\right)^{2(2-\alpha)}+t^N\right]
\longrightarrow0.
\end{aligned}
\end{equation*}
Since $W_{\delta_n}(t)\asymp
\delta_n^{\frac{N-4+\alpha}{2}}t^{-(N-4+\alpha)}$
for $t\in\{R_n\delta_n,r_n,\rho_n\}$,
\begin{equation*}
\left(\frac t{r_n}\right)^{N-4+\alpha}
\frac{W_{\delta_n}(t)}{W_{\delta_n}(r_n)}\leq C,
\qquad t\in\{R_n\delta_n,\rho_n\}.
\end{equation*}
Therefore,
\begin{equation*}
\mathcal J_n\left(\frac t{r_n}\right)
=\left(\frac t{r_n}\right)^{N-4+\alpha}
\frac{W_{\delta_n}(t)}{W_{\delta_n}(r_n)}
\left.\frac d{dr}
\overline{-|y|^\alpha\Delta\phi_n^{(t)}}(r)\right|_{r=1}
\longrightarrow0.
\end{equation*}
As ${\frac{R_n\delta_n}{r_n}}<1<{\frac{\rho_n}{r_n}}$,
\eqref{eq:neck-flux-variation} yields
\begin{equation*}
|\mathcal J_n(1)|
\leq\left|\mathcal J_n\left(\frac{R_n\delta_n}{r_n}\right)\right|
+\int_{\frac{R_n\delta_n}{r_n}}^{\frac{\rho_n}{r_n}}
|\mathcal J_n'(r)|\,dr\longrightarrow0.
\end{equation*}
On the other hand, \eqref{eq:neck-limit-convergence} and
\eqref{eq:neck-limit-fundamental-mode} give
\begin{equation*}
\mathcal J_n(1)\longrightarrow
-(N-2)(N-4+\alpha)(2-\alpha)c.
\end{equation*}
Thus $c=0$, contradicting $|\widehat\phi(y_0)|\geq\eta_0>0$.
\end{proof}

\section{Energy correction}\label{sec:appendix-energy}
In this appendix, we establish uniform bounds for
$\|\phi_{d,\varepsilon}\|_\alpha$ and
$\|d\partial_d\phi_{d,\varepsilon}\|_\alpha$.
These bounds are used in the proof of
Lemma~\ref{lem:correction-energy}.

\begin{lemma}\label{lem:energy-range-correction}
Assume \eqref{eq:nonresonant} holds. For an open interval
$I\Subset(0,\infty)$, let $(\phi_{d,\varepsilon},c_{d,\varepsilon})$
be given by Proposition~\ref{prop:range-equation}, with
$\delta=d\varepsilon^{\frac1{N-4+\alpha}}$.
Then, for $d\in I$ and all sufficiently small $\varepsilon>0$,
\begin{equation*}
\phi_{d,\varepsilon},\ d\partial_d\phi_{d,\varepsilon}
\in\mathcal H_{\alpha,N}(\Omega),
\end{equation*}
and
\begin{equation}\label{eq:appendix-energy-correction}
\|\phi_{d,\varepsilon}\|_\alpha^2
+\frac{\|d\partial_d\phi_{d,\varepsilon}\|_\alpha^2}
{1+|\log\varepsilon|^2}
\leq C_I\mathscr R_{\delta,\varepsilon},
\end{equation}
where $C_I>0$ is independent of $d$ and $\varepsilon$, and
$\mathscr R_{\delta,\varepsilon}$ is defined in
Lemma~\ref{lem:residual-energy-estimate}.
 Moreover, under the assumptions of
Theorem~\ref{thm:symmetric-resonance},
\eqref{eq:appendix-energy-correction} also holds for the solution
\begin{equation*}
(\phi_{d,\varepsilon},c_{d,\varepsilon})
\in
(K_\delta^\perp\cap X_\delta^{\mathcal G})
\times\mathbb R
\end{equation*}
of \eqref{eq:nonlinear-projected} constructed in the proof of
Theorem~\ref{thm:symmetric-resonance}.
\end{lemma}

\begin{proof}
By \eqref{eq:Qdelta} and \eqref{eq:W-comparable-U-1},
the change of variables $x=\delta y$ and
\eqref{eq:weighted-source-dual-bound} yield
\begin{equation}\label{eq:appendix-Y-dual}
\begin{gathered}
\int_\Omega |x|^{4-\alpha}Q_\delta^2\,dx
\leq C\left(1+\int_{\mathbb R^N}
|y|^{4-3\alpha}U^{2(p_\alpha-1)}\,dy\right)\leq C,\\
\|h\|_{\mathcal H_{\alpha,N}(\Omega)^*}\leq C\|h\|_{**,\delta},
\qquad h\in Y_\delta.
\end{gathered}
\end{equation}
Lemma~\ref{lem:green-map} and
Proposition~\ref{prop:weak-formulation} therefore give
$\mathcal G_\alpha h\in\mathcal H_{\alpha,N}(\Omega)$ and
$\|\mathcal G_\alpha h\|_\alpha\leq C\|h\|_{**,\delta}$.
Also, \eqref{eq:kernel-source-starstar} implies
$|\Lambda_\delta(v)|\leq C\|v\|_\alpha$ for $v\in\mathcal H_{\alpha,N}(\Omega)$.

We first prove that every weak solution
$(v,c)\in\mathcal H_{\alpha,N}(\Omega)\times\mathbb R$ of
\begin{equation}\label{eq:energy-augmented-equation}
(L_\alpha-a_{\delta,\varepsilon})v=f+c\chi_\delta
\quad\text{in }\mathcal H_{\alpha,N}(\Omega)^*,
\qquad \Lambda_\delta(v)=0,
\end{equation}
with $f\in\mathcal H_{\alpha,N}(\Omega)^*$ satisfies
\begin{equation}\label{eq:energy-augmented-inverse}
\|v\|_\alpha+|c|\leq C_I\|f\|_{\mathcal H_{\alpha,N}(\Omega)^*}.
\end{equation}
If \eqref{eq:energy-augmented-inverse} fails, there exist
$d_n\in I$, $\varepsilon_n\downarrow0$, and solutions
$(v_n,c_n)$ with
$\delta_n=d_n\varepsilon_n^{\frac1{N-4+\alpha}}$ such that
\begin{equation*}
\|v_n\|_\alpha+|c_n|=1,
\qquad \|f_n\|_{\mathcal H_{\alpha,N}(\Omega)^*}\longrightarrow0.
\end{equation*}
By \eqref{eq:PZ-definition},
\eqref{eq:projected-kernel-pairing-limit},
\eqref{eq:projected-kernel-defect-pointwise}, and
\eqref{eq:appendix-Y-dual},
\begin{equation*}
\begin{gathered}
(L_\alpha-a_{\delta,\varepsilon})P_\Omega Z_\delta
=-\dot E_{\delta,\varepsilon},
\qquad
\|\dot E_{\delta,\varepsilon}\|_{\mathcal H_{\alpha,N}(\Omega)^*}
\leq C_I\eta_{\delta,\varepsilon}\longrightarrow0,\\
\|P_\Omega Z_\delta\|_\alpha^2
=(p_\alpha-1)\Lambda_\delta(P_\Omega Z_\delta)\leq C,
\qquad \Lambda_\delta(P_\Omega Z_\delta)\geq C^{-1}.
\end{gathered}
\end{equation*}
Testing \eqref{eq:energy-augmented-equation} with
$P_\Omega Z_{\delta_n}$ yields
\begin{equation*}
c_n\Lambda_{\delta_n}(P_\Omega Z_{\delta_n})
=-\langle\dot E_{\delta_n,\varepsilon_n},v_n\rangle
-\langle f_n,P_\Omega Z_{\delta_n}\rangle
\longrightarrow0.
\end{equation*}
Hence $c_n\to0$.

Choose a radial $\xi\in C_c^\infty(\Omega)$ equal to $1$
near $0$, extend $\xi v_n$ by zero, and set
\begin{equation*}
\widetilde v_n(y)
:=\delta_n^{\frac{N-4+\alpha}{2}}v_n(\delta_n y).
\end{equation*}
By \eqref{eq:H1-control}  and local compactness,
after passing to a subsequence,
\begin{equation*}
\begin{gathered}
\|\xi(\delta_n\,\cdot)\widetilde v_n\|
_{\mathcal D_\alpha^{2,2}(\mathbb R^N)}\leq C,\\
\xi(\delta_n\,\cdot)\widetilde v_n\rightharpoonup\widetilde v
\quad\text{in }\mathcal D_\alpha^{2,2}(\mathbb R^N),\\
\widetilde v_n\longrightarrow\widetilde v
\quad\text{in }L^2_{\mathrm{loc}}(\mathbb R^N\setminus\{0\}).
\end{gathered}
\end{equation*}
For $0<\eta<1<R$, Cauchy--Schwarz and
\eqref{eq:weighted-rellich} give, for large $n$,
\begin{equation*}
\begin{aligned}
\int_{B_\eta}|y|^{-\alpha}|\widetilde v_n|\,dy
&\leq C\eta^{\frac{N+4-3\alpha}{2}},\\
\int_{(\delta_n^{-1}\Omega)\cap(B_\eta\cup B_R^c)}
|y|^{-\alpha}U^{p_\alpha-2}|Z_0\widetilde v_n|\,dy
&\leq C\left(\eta^{\frac{N+4-3\alpha}{2}}
+R^{-\frac{N+4-3\alpha}{2}}\right).
\end{aligned}
\end{equation*}
For $\zeta\in C_c^\infty(\mathbb R^N)$ and large $n$,
\begin{equation*}
\left\|\delta_n^{-\frac{N-4+\alpha}{2}}
\zeta({\frac{\cdot}{\delta_n}})\right\|_\alpha
=\|\zeta\|_{\mathcal D_\alpha^{2,2}(\mathbb R^N)}.
\end{equation*}
Using \eqref{eq:projection-inner} and
$\delta_n^{\frac{(N-4+\alpha)\varepsilon_n}{2}}\to1$,
we pass to the limit in \eqref{eq:energy-augmented-equation}
and   obtain
\begin{equation*}
\mathcal L_0\widetilde v=0\quad\text{in }\mathcal D'(\mathbb R^N),
\qquad
\int_{\mathbb R^N}|y|^{-\alpha}U^{p_\alpha-2}Z_0\widetilde v\,dy=0.
\end{equation*}
Thus \eqref{eq:nonresonant} and
Proposition~\ref{prop:whole-space-profile-kernel} imply $\widetilde v=0$. By \eqref{eq:Udelta}, \eqref{eq:projection-comparison}, and
$U_{\delta_n}^{-\varepsilon_n}\leq C$, for $R>1$,
\begin{equation*}
0\leq a_{\delta_n,\varepsilon_n}(x)
\leq C|x|^{\alpha-4}
\left(\frac{\delta_n}{|x|}\right)^{2(2-\alpha)-\tau},
\qquad x\in\Omega\setminus B_{R\delta_n}.
\end{equation*}
On $B_{\eta\delta_n}$, we also have
$a_{\delta_n,\varepsilon_n}(x)
\leq C\eta^{2(2-\alpha)}|x|^{\alpha-4}$.
Splitting the integral over $B_{\eta\delta_n}$,
$B_{R\delta_n}\setminus B_{\eta\delta_n}$, and
$\Omega\setminus B_{R\delta_n}$, we obtain
\begin{equation*}
\begin{aligned}
\int_\Omega a_{\delta_n,\varepsilon_n}v_n^2\,dx
&\leq C\eta^{2(2-\alpha)}
+C_{\eta,R}\|\widetilde v_n\|_{L^2(B_R\setminus B_\eta)}^2
+CR^{-[2(2-\alpha)-\tau]},\\
\limsup_{n\to\infty}\int_\Omega a_{\delta_n,\varepsilon_n}v_n^2\,dx
&\leq C\eta^{2(2-\alpha)}+CR^{-[2(2-\alpha)-\tau]}
\longrightarrow0
\quad(\eta\downarrow0,\ R\to\infty).
\end{aligned}
\end{equation*}
Testing \eqref{eq:energy-augmented-equation} with $v_n$  yields
\begin{equation*}
\|v_n\|_\alpha^2
=\int_\Omega a_{\delta_n,\varepsilon_n}v_n^2\,dx
+\langle f_n,v_n\rangle\longrightarrow0,
\end{equation*}
contradicting $\|v_n\|_\alpha+|c_n|=1$.

For arbitrary $(v,c)\in\mathcal H_{\alpha,N}(\Omega)\times\mathbb R$,
applying \eqref{eq:energy-augmented-inverse} to
$v-\frac{\Lambda_\delta(v)}
{\Lambda_\delta(P_\Omega Z_\delta)}P_\Omega Z_\delta$,
whose $\Lambda_\delta$ vanishes, and using
\eqref{eq:projected-kernel-pairing-limit} and
$(L_\alpha-a_{\delta,\varepsilon})P_\Omega Z_\delta
=-\dot E_{\delta,\varepsilon}$, we obtain
\begin{equation}\label{eq:energy-inverse-with-constraint}
\|v\|_\alpha+|c|
\leq C_I\Bigl(
\|(L_\alpha-a_{\delta,\varepsilon})v-c\chi_\delta\|
_{\mathcal H_{\alpha,N}(\Omega)^*}
+|\Lambda_\delta(v)|\Bigr).
\end{equation}
By \eqref{eq:nonlinear-projected}, one has
\begin{equation*}
\begin{gathered}
\phi_{d,\varepsilon}
=\mathcal G_\alpha\bigl(
 a_{\delta,\varepsilon}\phi_{d,\varepsilon}
-E_{\delta,\varepsilon}
+N_{\delta,\varepsilon}(\phi_{d,\varepsilon})
+c_{d,\varepsilon}\chi_\delta\bigr),\\
 a_{\delta,\varepsilon}\phi_{d,\varepsilon}
-E_{\delta,\varepsilon}
+N_{\delta,\varepsilon}(\phi_{d,\varepsilon})
+c_{d,\varepsilon}\chi_\delta
\in Y_\delta.
\end{gathered}
\end{equation*}
Thus \eqref{eq:appendix-Y-dual} and
Proposition~\ref{prop:weak-formulation}  yield
$\phi_{d,\varepsilon}\in\mathcal H_{\alpha,N}(\Omega)$.
By \eqref{eq:range-estimate}, \eqref{eq:nonlinear-remainder},
\eqref{eq:V-W-comparison}, and
\eqref{eq:subcritical-potential-form},
\begin{equation*}
|N_{\delta,\varepsilon}(\phi_{d,\varepsilon})|
\leq C_I\|\phi_{d,\varepsilon}\|_{*,\delta}^{\vartheta}
|x|^{\alpha-4}|\phi_{d,\varepsilon}|.
\end{equation*}
Cauchy--Schwarz and \eqref{eq:weighted-rellich} yield
\begin{equation*}
\|N_{\delta,\varepsilon}(\phi_{d,\varepsilon})\|
_{\mathcal H_{\alpha,N}(\Omega)^*}
\leq C_I\|\phi_{d,\varepsilon}\|_{*,\delta}^{\vartheta}
\|\phi_{d,\varepsilon}\|_\alpha.
\end{equation*}
Applying \eqref{eq:energy-augmented-inverse} and
\eqref{eq:residual-energy-dual-1} to
\eqref{eq:nonlinear-projected} gives
\begin{equation*}
\|\phi_{d,\varepsilon}\|_\alpha+|c_{d,\varepsilon}|
\leq C_I\mathscr R_{\delta,\varepsilon}^{\frac12}
+C_I\|\phi_{d,\varepsilon}\|_{*,\delta}^{\vartheta}
\|\phi_{d,\varepsilon}\|_\alpha.
\end{equation*}
By \eqref{eq:range-estimate},
$C_I\|\phi_{d,\varepsilon}\|_{*,\delta}^{\vartheta}\leq\frac12$
for sufficiently small $\varepsilon$, uniformly for $d\in I$.
Hence
\begin{equation}\label{eq:appendix-correction-energy-bound}
\|\phi_{d,\varepsilon}\|_\alpha+|c_{d,\varepsilon}|
\leq C_I\mathscr R_{\delta,\varepsilon}^{\frac12}.
\end{equation}
Differentiating \eqref{eq:nonlinear-remainder} and using
\eqref{eq:subcritical-potential-form}, \eqref{eq:weighted-rellich},
\eqref{eq:parameter-coefficient-bounds}, and
$|\delta\partial_\delta(P_\Omega U_\delta)|\leq CP_\Omega U_\delta$,
we obtain, for $v\in\mathcal H_{\alpha,N}(\Omega)$,
\begin{equation}\label{eq:appendix-derivative-dual-bounds}
\begin{aligned}
\|D_\phi N_{\delta,\varepsilon}(\phi_{d,\varepsilon})[v]\|
_{\mathcal H_{\alpha,N}(\Omega)^*}
&\leq C_I\|\phi_{d,\varepsilon}\|_{*,\delta}^{\vartheta}\|v\|_\alpha,\\
\|\dot N_{\delta,\varepsilon}(\phi_{d,\varepsilon})\|
_{\mathcal H_{\alpha,N}(\Omega)^*}
+\|\dot a_{\delta,\varepsilon}\phi_{d,\varepsilon}\|
_{\mathcal H_{\alpha,N}(\Omega)^*}
&\leq C_I\|\phi_{d,\varepsilon}\|_\alpha,\\
\|\dot\chi_\delta\|_{\mathcal H_{\alpha,N}(\Omega)^*}
&\leq C_I.
\end{aligned}
\end{equation}
Here $\dot N_{\delta,\varepsilon}(\phi_{d,\varepsilon})$
denotes differentiation with $\phi_{d,\varepsilon}$ fixed.
By Proposition~\ref{prop:range-equation},
\eqref{eq:parameter-coefficient-bounds}, and
\eqref{eq:residual-derivative-starstar}, we have
\begin{equation*}
\dot\phi_{d,\varepsilon}
=\mathcal G_\alpha(L_\alpha\dot\phi_{d,\varepsilon}),
\qquad L_\alpha\dot\phi_{d,\varepsilon}\in Y_\delta.
\end{equation*}
Thus \eqref{eq:appendix-Y-dual} and
Proposition~\ref{prop:weak-formulation} imply
$\dot\phi_{d,\varepsilon}\in\mathcal H_{\alpha,N}(\Omega)$.
Moreover, \eqref{eq:linear-differentiated-constraint}  yields
\begin{equation*}
|\Lambda_\delta(\dot\phi_{d,\varepsilon})|
=\left|\int_\Omega\dot\chi_\delta\phi_{d,\varepsilon}\,dx\right|
\leq C_I\|\phi_{d,\varepsilon}\|_\alpha.
\end{equation*}
Applying \eqref{eq:energy-inverse-with-constraint} to the derivative
of \eqref{eq:nonlinear-projected}, and using
\eqref{eq:residual-energy-dual-1},
\eqref{eq:appendix-correction-energy-bound}, and
\eqref{eq:appendix-derivative-dual-bounds}, we obtain
\begin{equation*}
\begin{aligned}
\|\dot\phi_{d,\varepsilon}\|_\alpha+|\dot c_{d,\varepsilon}|
&\leq C_I\|\phi_{d,\varepsilon}\|_{*,\delta}^{\vartheta}
\|\dot\phi_{d,\varepsilon}\|_\alpha+C_I(1+|\log\delta|)
\mathscr R_{\delta,\varepsilon}^{\frac12}.
\end{aligned}
\end{equation*}
Since $C_I\|\phi_{d,\varepsilon}\|_{*,\delta}^{\vartheta}\leq\frac12$
and $\log\delta=\log d+\frac1{N-4+\alpha}\log\varepsilon$,
\begin{equation*}
\|\dot\phi_{d,\varepsilon}\|_\alpha
\leq C_I(1+|\log\varepsilon|)
\mathscr R_{\delta,\varepsilon}^{\frac12}.
\end{equation*}
Together with \eqref{eq:appendix-correction-energy-bound},
this proves \eqref{eq:appendix-energy-correction}.

Under the assumptions of Theorem~\ref{thm:symmetric-resonance},
the radial cutoff yields $
\xi(\delta_n\,\cdot)\widetilde v_n
\in(\mathcal D_\alpha^{2,2}(\mathbb R^N))^{\mathcal G}.$
By \eqref{eq:symmetry-kernel-condition} and
Proposition~\ref{prop:whole-space-profile-kernel},
\begin{equation*}
\ker_{(\mathcal D_\alpha^{2,2}(\mathbb R^N))^{\mathcal G}}
\mathcal L_0=\operatorname{span}\{Z_0\}.
\end{equation*}
We therefore obtain \eqref{eq:energy-augmented-inverse} and
\eqref{eq:energy-inverse-with-constraint} for
$v\in(\mathcal H_{\alpha,N}(\Omega))^{\mathcal G}$
and apply these estimates to
$\phi_{d,\varepsilon}$ and $\dot\phi_{d,\varepsilon}$
to prove \eqref{eq:appendix-energy-correction}
for the invariant correction.
\end{proof}

\subsection*{Acknowledgments}
The research has been supported by the National Natural Science Foundation of China [No.12371121].

\subsection*{Conflict of interest}

No potential conflict of interest was reported by the author(s).

\subsection*{Data Availability}

Data sharing is not applicable to this article as no new data
were created or analyzed in this study.

\end{document}